\documentclass[11pt,a4paper]{amsart}
\usepackage[left=27mm,right=27mm,top=25mm,bottom=26mm]{geometry}
\usepackage{amsmath,amssymb,mathtools,booktabs,array}
\usepackage[expansion=false]{microtype}
\usepackage[hidelinks]{hyperref}
\usepackage{enumitem}
\setlist[enumerate]{label=\textup{(\roman*)},leftmargin=*}
\numberwithin{equation}{section}
\newtheorem{theorem}{Theorem}[section]
\newtheorem{proposition}[theorem]{Proposition}
\newtheorem{lemma}[theorem]{Lemma}
\newtheorem{corollary}[theorem]{Corollary}
\theoremstyle{remark}
\newtheorem{example}[theorem]{Example}
\newcommand{\Z}{\mathbb Z}
\newcommand{\Q}{\mathbb Q}
\newcommand{\f}{{\mathbb F}_3}
\newcommand{\OO}{\mathcal O}
\DeclareFontFamily{U}{wncy}{}
\DeclareFontShape{U}{wncy}{m}{n}{<->wncyr10}{}
\DeclareSymbolFont{cyrsha}{U}{wncy}{m}{n}
\DeclareMathSymbol{\ShaGlyph}{\mathord}{cyrsha}{"58}
\ifdefined\XeTeXversion
  \DeclareRobustCommand{\Sha}{\mathord{%
    \ShaGlyph}}
\else
  \let\Sha\ShaGlyph
  \ifdefined\pdfglyphtounicode
    \pdfglyphtounicode{tfm:wncyr10/X}{0428}
  \fi
\fi
\newcommand{\Sel}{\operatorname{Sel}}
\newcommand{\rk}{\operatorname{rank}}
\newcommand{\rad}{\operatorname{rad}}
\newcommand{\im}{\operatorname{im}}
\newcommand{\Gal}{\operatorname{Gal}}
\newcommand{\Frob}{\operatorname{Frob}}
\newcommand{\Sym}{\operatorname{Sym}}
\newcommand{\Nm}{\mathrm{N}}
\newcommand{\tht}{\vartheta}
\newcommand{\calP}{\mathcal P}
\newcommand{\ind}{\mathbf 1}

\newcommand{\Rr}{R_{L+1}}

\newcommand{\pair}[2]{\langle #1,#2\rangle}
\DeclareMathOperator{\Hom}{Hom}
\allowdisplaybreaks[1]

\newcommand{\A}{\mathcal A}
\newcommand{\Alt}{\operatorname{Alt}}
\newcommand{\Cl}{\operatorname{Cl}}
\makeatletter
\renewcommand{\subsection}{\@startsection{subsection}{2}%
  \z@{.5\linespacing\@plus.7\linespacing}{.25\linespacing}%
  {\normalfont\bfseries}}
\makeatother
\hypersetup{bookmarksdepth=2,linktoc=all}
\newcommand{\mathscrD}{\mathcal D}
\title[Tate--Shafarevich groups in cyclic cubic extensions]{Tate--Shafarevich groups in cyclic cubic extensions\\
of equal discriminant}
\author{Shisong Xu}
\address{School of Mathematics, Nanjing University, Hankou Road 22, Nanjing, People's Republic of China}
\email{shsxu@smail.nju.edu.cn}
\date{}
\hypersetup{pdftitle={Tate--Shafarevich groups in cyclic cubic extensions of equal discriminant},pdfauthor={Shisong Xu}}
\begin{document}
\begin{abstract}
Fix $E\colon y^2+y=x^3$ over $K=\Q(\sqrt{-3})$ and write $X_D=\Sha(E/D)[3^\infty]$. For each $N\ge2$ we construct
$N(N+1)/2$ cyclic cubic extensions $D/K$ with the same relative
discriminant, isomorphic $3$-primary class groups and $\rk_\Z E(D)=0$.
The groups $X_D$ are finite and pairwise nonisomorphic.
They have the same order and $N$ distinct exponents. For $N$ of the extensions
the exponent is $27$ and the $3$-primary Tate--Shafarevich groups
of both associated cubic twists are fixed up to isomorphism.
Such discriminants have positive lower proportion among those with
a sufficiently large fixed number of prime divisors away from three.
The proof compares the higher Cassels--Tate pairings of the two
twists.
\end{abstract}
\maketitle

\section{Introduction}\label{sec:intro}

How much can the Tate--Shafarevich group of a fixed elliptic curve
vary among extensions of the same degree and discriminant?
Ouyang and Xie \cite{OX} proved that for an abelian variety of
positive dimension over a number field, the $p$-rank of its
Tate--Shafarevich group is unbounded in cyclic extensions of
degree $p$. For one elliptic curve and $p=3$, we obtain arbitrarily many
isomorphism types even when the order and $3$-rank of the
$3$-primary group are fixed within each set of extensions.

Let $\zeta$ be a primitive cube root of unity, $K=\Q(\zeta)$ and
$E\colon y^2+y=x^3$. For a cyclic cubic extension $D/K$ put
\[
 X_D=\Sha(E/D)[3^\infty],\qquad A_D=\Cl(D)[3^\infty].
\]
Write $D_c=K(\sqrt[3]c)$, $E_c\colon y^2+cy=x^3$ and
$\Sha_c=\Sha(E_c/K)[3^\infty]$. The two generators of the Kummer
line of $D=D_c$ give the \emph{reciprocal twists} $E_c,E_{c^{-1}}$.
Both are isomorphic to $E$ over $D$. Complex multiplication (CM)
by $[\zeta](x,y)=(\zeta x,y)$ makes $\Sha_c$ and $\Sha_{c^{-1}}$ modules over $R=\Z_3[\zeta]$.

Let $\mathscrD_r(Y)$ be the set of relative discriminant ideals
$\mathfrak d$ of cyclic cubic extensions of $K$ with absolute norm
$\Nm\mathfrak d\le Y$ and exactly $r$ distinct prime divisors away
from three. We say that $\mathfrak d$ supports $D/K$ if it is the
relative discriminant of $D/K$. We count each ideal once and take
the limit inferior of proportions in $\mathscrD_r(Y)$ as $Y\to\infty$
with $r$ fixed.

\begin{theorem}\label{thm:primary}
For each $N\ge2$ and every sufficiently large fixed $r$,
a positive lower proportion of the ideals in $\mathscrD_r(Y)$
support $N(N+1)/2$ distinct cyclic cubic extensions $D_{b,i}/K$,
\mbox{$0\le i\le b<N$}, with the following properties.
\begin{enumerate}
\item The groups $A_{D_{b,i}}$ are isomorphic and killed by nine.
Each $E(D_{b,i})$ has rank zero.
\item The groups $X_{D_{b,i}}$ are finite of the same order, have
isomorphic $3$-torsion and are pairwise nonisomorphic as abelian
groups. Their exponents are
\[
               \exp X_{D_{b,i}}=3^{2N+1-2b}.
\]
\item One can choose $c_{b,i}$ with $D_{b,i}=D_{c_{b,i}}$ so that
for each $b$ the ordered pair $(\Sha_{c_{b,i}},\Sha_{c_{b,i}^{-1}})$
is independent of $i$ up to $R$-module isomorphism.
\end{enumerate}
\end{theorem}

Taking $b=N-1$ gives $N$ groups of exponent $27$ with the same
two twist modules.

\noindent\begin{minipage}{\linewidth}
\hspace*{1.2em}For $N=2$ the construction works for $r\ge1147$.
The table gives the multiplicities of the cyclic factors of the
indicated orders in $X_{D_{b,i}}$.
\begin{center}
\begin{tabular}{@{}crrrr@{}}
\toprule
$(b,i)$ & $3$ & $9$ & $27$ & $243$\\
\midrule
$(0,0)$ & $2r$   & $8$  & $0$ & $2$\\
$(1,0)$ & $2r-4$ & $12$ & $2$ & $0$\\
$(1,1)$ & $2r-2$ & $8$  & $4$ & $0$\\
\bottomrule
\end{tabular}
\end{center}
\end{minipage}\par\medskip
\noindent All three groups have order $3^{2r+26}$ and $3$-rank $2r+10$.
In the last two rows the same twist modules give two and four
factors of order $27$, respectively. The difference comes from
the way the two twists map into $X_D$. In a separate construction
we keep even $X_D[9]$ fixed as an abelian group while obtaining
$N$ different exponents at the same order
(Corollary~\ref{cor:ninetorsion}).

A simpler construction shows that the exponent of $X_D$ is
unbounded even if $A_D$ is killed by three and $E(D)$ has rank zero.

\begin{theorem}\label{thm:elementary}
For $N\ge2$ and every fixed $r\ge2\cdot3^N$, a positive lower
proportion of the ideals in $\mathscrD_r(Y)$ support $N$
distinct cyclic cubic extensions $D_1,\ldots,D_N$ of $K$
with $\rk_\Z E(D_t)=0$ and
\[
 A_{D_t}\simeq(\Z/3\Z)^r,\qquad
 X_{D_t}\simeq(\Z/3\Z)^{2r}\oplus(\Z/3^{t+1}\Z)^2
 \qquad(1\le t\le N).
\]
\end{theorem}

For $N=2$ we may take $r=18$. The two groups $X_{D_t}$ then
have $3$-rank $38$ and exponents $9$ and $27$.
We have not tried to minimize the bounds on $r$.
Proposition~\ref{prop:count} gives
\[
 |\mathscrD_r(Y)|\asymp_r
        \frac{\sqrt Y(\log\log Y)^{r-1}}{\log Y}.
\]
Thus the lower proportions are relative to a fixed number of
tame primes. We make no density assertion for unrestricted ramification.

The last two rows of the table illustrate the role of restriction
from the twists to $D_c$.
Put $\tht=\zeta-\zeta^2$, so $\tht^2=-3$, and write $R_j=R/\tht^jR$.
As abelian groups,
\[
 R_{2a}\simeq(\Z/3^a\Z)^2,\qquad
 R_{2a+1}\simeq\Z/3^{a+1}\Z\oplus\Z/3^a\Z .
\]
In both rows the twist modules are $R_2^2\oplus R_3^2\oplus R_4$
and $R_2^3\oplus R_3^2$.

Yu \cite{Yu} relates the orders of Tate--Shafarevich groups in
cyclic extensions to those of a base abelian variety and a twist
of a power of that variety, under a finiteness assumption.
For the family in \eqref{eq:basic}--\eqref{eq:param}, suppose
that both reciprocal twists have rank zero over $K$ and that
$S=\Sha_c\oplus\Sha_{c^{-1}}$ is finite. Our descent gives
\[
                    |X_{D_c}|=3^{2r}|S|,
\]
where $r$ counts the ramified primes away from three. To recover
the individual elementary divisors, one needs to know which classes
on the two twists agree after restriction.

More precisely, the two reduced $\tht$-Selmer groups have a common
basis. The images $V_j^\pm$ of the higher Selmer groups in this space
carry pairings $B_j^\pm$ with radicals $V_{j+1}^\pm$. The forms
are alternating for odd $j$ and symmetric for even $j$. With
$H_k=V_{k+1}^+\cap V_{k+1}^-$ and $\ell_R$ denoting length over $R$,
Theorem~\ref{thm:formula} gives
\[
 \ell_R(\tht^k(3X_{D_c}))=\ell_R(\tht^k S)-2\dim_{\f}H_k
       +\rk\bigl((B_{k+1}^++B_{k+1}^-)|_{H_k\times H_k}\bigr).
\]
Successive differences give the elementary divisors of $3X_{D_c}$.
The $\tht$- and $3$-Selmer groups of $E$ over $D_c$ determine
the remaining short summands. In particular, even without the rank and finiteness
hypotheses, Theorem~\ref{thm:cm} gives
\[
 \dim_{\f}\Sel^3(E/D_c)=2\dim_{\f} A_{D_c}[3]+4 .
\]

The first pairings cancel. The second pairings differ by a form of rank at
most one, determined by the class of the prime above three
(Theorem~\ref{thm:jointfirst}). At the third level, the sum on
$V_3^+\cap V_3^-$ is, up to a fixed scalar, the restriction of the
alternating form $C'$ defined in \eqref{eq:thirdC} using the CM character
(Proposition~\ref{prop:third}). The local corrections to the two
pairings cancel in this sum. We vary the rank of this restriction by changing the common
subspace while fixing both twist modules and the $3$-primary
class group. Corollary~\ref{cor:ninestructure} shows how to read
this rank from $X_D[9]$ and the twist modules.

The construction begins with a single twist. Over $\Q$,
Koymans and Smith \cite{KS}
study the distribution of $3$-Selmer groups of cubic twists, and
Wu and Zhu \cite{WZ} construct twists of the Fermat cubic of rank
two with prescribed elementary abelian $3$-primary Tate--Shafarevich
groups. Over $K$, for every finite abelian $3$-group $A$ we obtain
infinitely many twists of rank zero with $\Sha_c\simeq A\oplus A$.
In fact we realize every finite $R$-module in which each odd
length occurs with even multiplicity (Theorem~\ref{thm:main}).

To distinguish higher powers of three we must control the diagonal
entries of the symmetric pairings, a difficulty discussed by Smith
\cite{SmithII}. Section~\ref{sec:selmer}
expresses the obstructions to lifting Selmer classes by Frobenius
evaluations. We vary the valuations of $c$ at auxiliary primes,
keeping its prime divisors fixed. In the terms of highest degree
in these choices, a nonzero path contribution to a diagonal entry
at an even level equals the contribution of the reversed path.
The two add to a unit modulo three. This gives the signed count in
Proposition~\ref{thm:signed}.

Theorem~\ref{thm:mixed} combines this count with the third pairing
comparison. In Section~\ref{sec:count} we use the descent formula
of Section~\ref{sec:bc} and count discriminants to prove
Theorem~\ref{thm:primary}.
Theorem~\ref{thm:elementary} needs only the first two comparisons.
Appendix~\ref{sec:growing} studies the distribution of the pairings
in a separate family in which the number of ramified primes grows.

\section{Selmer groups and Frobenius evaluations}\label{sec:selmer}
The two twists share a basis for the first Selmer group modulo
torsion. We construct a matrix $\mathsf F$ whose kernels modulo
$\tht^s$ describe the higher Selmer groups of $E_c$ in this basis
(Theorem~\ref{thm:kernel}).

Write $\OO=\Z[\zeta]$ and $\lambda=1-\zeta$, so $\tht=\zeta\lambda$.
We identify a prime ideal away from three with its unique
\emph{primary} generator $u\equiv1\bmod 3\OO$. For a unit $a$ at
$u$ define $\rho_u(a)\in\f$ by
\[
 a^{(\Nm u-1)/3}\equiv\zeta^{\rho_u(a)}\pmod u.
\]
We use arithmetic Frobenius and take natural densities of primes
of $K$ ordered by absolute norm $\Nm$.

Fix $m\ge1$. Choose disjoint finite sets $I=\{\pi_1,\ldots,\pi_m\}$
and $P$ of primes of degree one above distinct rational primes other
than three. Put $U=I\sqcup P$, $d=|P|$ and assume
\begin{equation}\label{eq:basic}
 \rho_u(\zeta)=\rho_u(\lambda)=0,\qquad
 \rho_u(v)=0\quad (u,v\in U,\ u\ne v),
\end{equation}
with the first two equalities for all $u\in U$.
Let $\calP=\calP(I,P)$ consist of the primes $q$ of degree one above
rational primes distinct from three and those below $U$, subject to
\begin{equation}\label{eq:q}
 \rho_q(\zeta)=1,\quad \rho_q(\lambda)=2,\quad
 \rho_q(\pi_i)=0\ (1\le i\le m),\quad \rho_q(p)=1\ (p\in P).
\end{equation}
For $\epsilon\in\{\pm1\}^P$ set $e(1)=1,\ e(-1)=2$ and
\begin{equation}\label{eq:param}
 c=c(q,\epsilon)=\lambda^2 q\prod_{i=1}^m \pi_i
                                  \prod_{p\in P}p^{e(\epsilon_p)} .
\end{equation}
For each choice of $q$ and $\epsilon$ write
\[
 E^+=E_c,\quad E^-=E_{c^{-1}},\qquad
 \Sha^+=\Sha_c,\quad\Sha^-=\Sha_{c^{-1}},\qquad
 \A=A_{D_c}.
\]
Let $\sigma$ generate $\Gal(D_c/K)$ with
$\sigma(\sqrt[3]c)=\zeta\sqrt[3]c$. Since $\Cl(K)=1$, the norm
$1+\sigma+\sigma^2$ kills $\A$. Thus $\A$ is an $R$-module with
$\zeta$ acting as $\sigma$. On the Tate--Shafarevich groups the
$R$-action always comes from complex multiplication.

Put $\Sigma=\{\lambda,q\}\cup U$. The $r=m+d+1$ tamely ramified
primes are $q$ and the primes of $U$. Varying the exponents at $P$
lets us vary the pairings while preserving the relative discriminant.
For the higher descent fix $n\ge1$ and put $L=2n$.
Unless otherwise indicated, dimensions and ranks of forms are
over $\f$, and isomorphisms of CM modules are over $R$.

\subsection{Kummer characters and triple symbols}\label{sec:triple}
Write $G_F$ for the absolute Galois group of a field $F$ and
$G_v=G_{K_v}$. Via $\zeta\mapsto1$ we identify $\mu_3$ with $\f$
and a cube class $[a]$ with its character $\chi_a$ defined by $g(\sqrt[3]a)/\sqrt[3]a=\zeta^{\chi_a(g)}$. We use inhomogeneous
cochains and write juxtaposition for pointwise multiplication of
scalar cochains. Normalize the local cup invariant $[x,y]_v$ by
$[x,\chi_{\varpi}]_v=x(\Frob_v)$ for $x$ unramified and $\varpi$
a uniformizer. For distinct primary primes $u,v$, cubic reciprocity
gives $\rho_u(v)=\rho_v(u)$ \cite{Reciprocity}.

For Theorem~\ref{thm:main} we strengthen \eqref{eq:basic} to
\begin{equation}\label{eq:fixed}
 \text{\eqref{eq:basic} holds and each } u\in U
   \text{ splits completely in }K(E[\tht^{L+2}]).
\end{equation}
The comparisons in Sections~\ref{sec:bridge} and~\ref{sec:third}
require only \eqref{eq:basic}--\eqref{eq:param}.

Put $U_j=1+\lambda^j\OO_{K_\lambda}$. Then
$U_1=\mu_3 U_2$ and $U_1^3=U_4$ by the $3$-adic logarithm on $U_2$.
A basis of $U_2/U_4$ is given by $4$ and $\varepsilon=1+\lambda^3$.
Their norms are $16$ and $28$, respectively. For a primary prime $v$, the $4$-coordinate
of $v$ is therefore $2\rho_v(\zeta)$, by reducing the norm modulo nine.
The other line is unramified since substituting $1+\lambda Y$ for a
cube root of $\varepsilon$ gives $Y^3-Y=1$ over the residue field. Its
character takes the value $2$ on Frobenius, as the ratio of the roots
is $1+\lambda\bmod\lambda^2$.
In fact every primary prime $v$ satisfies
\[
 v\equiv 4^{2\rho_v(\zeta)}
     \varepsilon^{2(\rho_v(\lambda)+\rho_v(\zeta))}
          \pmod{\lambda^4},
\]
where the exponents are read modulo three. Indeed, global reciprocity
gives $[\chi_v,\chi_\lambda]_\lambda=\rho_v(\lambda)$. Applying this
to the primary generator $-2$ and using
$\lambda\equiv\zeta^2\bmod 2$ gives
$[\chi_4,\chi_\lambda]_\lambda=2\rho_{-2}(\lambda)=1$.
As $[\chi_\varepsilon,\chi_\lambda]_\lambda=2$, the asserted
$\varepsilon$-coordinate follows from the $4$-coordinate above.
Thus every $u\in U$ is a local cube at $\lambda$ and satisfies
$u\equiv1\bmod\lambda^4$. Every allowed $q$ satisfies
$q\equiv4^2\equiv7\bmod9\OO$.

The division polynomial $3x(x^3+1)$ of $Y^2=x^3+1/4$ gives
$E[3]\subset E(K)$. By complex multiplication
\cite[Ch.~II]{Sil}, the $\tht$-adic Tate module is free of rank one
over $R$. Its character $\psi$ is trivial modulo $\tht^2$ and
unramified outside $\lambda$. At a prime $v\nmid3$, Frobenius commutes
with $\OO$ and hence lies in $K$, the centralizer of $K$ even in the
supersingular case. It lies in $\OO$ by integrality and generates
$v$ by its degree and vanishing differential. Its action on $E[3]$
selects the primary generator. Since $\Cl(K)=1$ and
$\OO^\times\to(\OO/3\OO)^\times$ is bijective, the Artin map for
the modulus $\lambda^j$ sends $v$ to this same generator modulo
$\lambda^j$. Thus $K(E[\tht^j])$ is the ray class field with
group $U_2/U_j$ for $j\ge2$. In particular, \eqref{eq:basic}
implies splitting through level four.

For a pair $u,v$ of distinct elements of $U$, or for one element of
$U$ paired with $\tht$ or $\zeta$, choose a continuous $\f$-valued cochain satisfying
\begin{equation}\label{eq:cochain}
 \partial h_{uv}=-\chi_u\smile\chi_v,\qquad
 \partial h(g,g')=h(g)+h(g')-h(gg').
\end{equation}
It can be chosen to factor through the Galois group unramified outside
$\lambda$ and the prime divisors of $u,v$. Indeed, the cup class vanishes at $u,v,\lambda$ by
\eqref{eq:basic} and the local cube property, and elsewhere by unramifiedness. The
Brauer--Hasse--Noether theorem \cite{NSW} gives global vanishing. The triple
$(\chi_u,\chi_v,h_{uv})$ defines a homomorphism to the upper unitriangular
group of degree three, with $h_{uv}$ in the top right corner. At an
extraneous tame prime its inertia image is central. Subtracting the
appropriate scalar multiple of the character of the prime generator
removes that image. This uses the fact that $K$ has class number one.

For three distinct primes of $U$ put
\begin{equation}\label{eq:T}
 T(u,v,w)=h_{uv}(\Frob_w).
\end{equation}
At $w$ the two Kummer characters vanish, so Frobenius has central
image. Two choices of $h_{uv}$ differ by a linear combination of
$\chi_\zeta,\chi_\lambda,\chi_u,\chi_v$, all zero at $w$. Hence
\eqref{eq:T} is well defined. For related triple cubic symbols see
Amano, Mizusawa and Morishita \cite{AMM} and Kim and Morishita
\cite{KM}. Here we allow the Heisenberg extensions to ramify above three.

\begin{lemma}\label{lem:prescribe}
The function $T$ is alternating. Given a finite ordered set of labels and
arbitrary alternating values in $\f$ on its triples, one can realize them
by a set $U$ of primes of degree one satisfying \eqref{eq:fixed} over distinct rational
primes. At the same time one may prescribe, for each earlier $u$ and
later $v$, both $h_{u,\tht}(\Frob_v)$ and $h_{u,\zeta}(\Frob_v)$.
For any $I,P$ satisfying \eqref{eq:basic}, the set $\calP$ in
\eqref{eq:q} has prime density $3^{-m-d-2}$.
\end{lemma}
\begin{proof}
The cochain $h_{uv}+h_{vu}-\chi_u\chi_v$ is a supported character, where
the last product is pointwise. Its value at $w$ is zero, proving
skew-symmetry in the first two variables. The global $2$-cocycle
\[
          h_{uv}\smile\chi_w+\chi_u\smile h_{vw}
\]
has local invariants $T(u,v,w)$ at $w$ and $-T(v,w,u)$ at $u$.
At $v$ and $\lambda$ both $\chi_u$ and $\chi_w$ vanish.
At every other place the cocycle is unramified. Reciprocity proves cyclic symmetry.

Proceed by induction on the labels. Adjoin the cube roots of
$\zeta,\lambda$ and the earlier primes to $K(E[\tht^{L+2}])$,
and call the resulting abelian extension $B$. Over $K$ form the
compositum of $B$ and the Heisenberg fields for the earlier pairs,
including those with $\tht$ or $\zeta$. The characters of the earlier
primes, $\tht$ and $\zeta$ are independent by valuations and the
unit class. Choose dual elements $g_u$ and orient each pair once.
Then $[g_u,g_v]$ fixes $B$ and has central coordinate one in the
$(u,v)$ factor and zero in every other factor. Thus products of
commutators prescribe all the required coordinates independently.
Chebotarev gives a prime with the chosen central Frobenius, of degree
one and avoiding the finitely many excluded rational primes. Splitting
in $B$ and cubic reciprocity give \eqref{eq:fixed}. Changes of the
cochains by supported characters vanish at the new prime.

Finally the $m+d+2$ classes $\zeta,\lambda,u$ for $u\in U$ are independent
modulo cubes by valuations and the nontrivial unit class. Conditions
\eqref{eq:q} specify one Frobenius element in their elementary abelian
Kummer extension. This gives the asserted density.
\end{proof}

\subsection{Local conditions and the Frobenius matrix}\label{sec:matrix}
Fix $q\in\calP$, put $c=c(q,\epsilon)$, and let $a=\chi_c$.
We identify $E_c[\tht^s]$ with $R_s$ by compatible generators, with
multiplication by $\tht$ from level $s+1$ to level $s$ represented
by reduction. Transport from $E$ by
$(x,y)\mapsto(\alpha^2x,cy)$ with $\alpha^3=c$ gives the action
\begin{equation}\label{eq:rho}
 \rho_\epsilon(g)=\psi(g)\zeta^{2a(g)},\qquad
 \rho_\epsilon(g)\equiv1+\tht a(g)\pmod{\tht^2}.
\end{equation}
We take the first generator on $E$ to be $(0,0)$ and
transport the same compatible system to both twists. The reduction
follows from $\zeta^2-1=\zeta\tht$. In particular this
character has pro-$3$ image. Inertia at $q$ acts through a primitive
cube root of unity. The rational $\tht$-power torsion has length one.

The function $y$ has divisor $3((0,0))-3(O)$, so the $\tht$-Kummer
coordinate is $[y]$ up to a common inversion. At $(0,0)$ its limiting
class is $[c^{-1}]$ by $y(y+c)=x^3$. We use characters with the
normalization in \eqref{eq:rho}, so the torsion line is
$\langle a\rangle$ for either sign convention. We express the local
images computed by Fisher \cite[Lemmas~3.2 and~3.3]{Fisher04} in
our coordinates. His model
$Y^2=X^3-432c^2$ is isomorphic to $E_c$ over $K$ since, after completing the square, the ratio of the constant terms is $-1728=(-2\tht)^6$.

At $v\nmid3$ with $3\nmid v(c)$ the Kummer image is $\langle[c]\rangle$.
Indeed the local index equals the kernel order and the torsion image
is nonzero. If $3\mid v(c)$, scale to a unit parameter. The discriminant
$-27c^4$ is then a unit, so reduction to the residue field gives the
unramified local condition at every level.

At $\lambda$ the Kummer image is the plane
\begin{equation}\label{eq:wildplane}
 \mathcal K_1=\langle[c],[A_c]\rangle,\qquad
 A_c^2-A_c=c,\qquad A_c\equiv1\bmod\lambda .
\end{equation}
The local index is $9$ by the kernel and the differential $\tht$.
Hensel lifting gives $A_c$, and $(A_c,A_c)$ is a point of $E_c$.
Since $v_\lambda(c)=2$, we have $v_\lambda(A_c-1)=2$. These classes
are independent by their valuations and $U_1^3=U_4$.
For $v_\lambda(s)\ge1$ the root of $A_s^2-A_s=s$ with $A_s\equiv1\bmod\lambda$ satisfies
\[
 A_s\equiv 1+s-s^2+2s^3\pmod{\lambda^4},\qquad
 A_s^2\equiv\frac{1+s}{1-s}\pmod{\lambda^4}.
\]
Thus $[A_s]=[(1-s)/(1+s)]$, in agreement with
\cite[Lemma~3.3]{Fisher04}.

\begin{lemma}\label{lem:wild}
The plane \eqref{eq:wildplane} is complementary to
$\langle[\zeta],[\lambda]\rangle$ in $K_\lambda^\times/K_\lambda^{\times3}$.
The local cube class of $c$ is independent of $q,\epsilon$.
\end{lemma}
\begin{proof}
The congruences for $u$ and $q$ give $[c]=[7\lambda^2]$ locally.
Every element of the plane after removing its uniformizer power has
unit class in $U_2/U_4$. A member of its intersection with
$\langle[\zeta],[\lambda]\rangle$ therefore has zero $\zeta$-coordinate.
The Hilbert symbol of $c$ and $\lambda$ at $\lambda$ is nontrivial by
reciprocity, since the only nonzero tame contribution comes from
$\rho_q(\lambda)=2$. The plane is isotropic, also seen from
$c=A_c(A_c-1)$ and the Steinberg relation. Thus $[\lambda]$ is outside
the plane. The two planes therefore span the four-dimensional space of local cube classes.
\end{proof}

\begin{proposition}\label{prop:first}
For all the parameters \eqref{eq:param},
\[
 \Sel^\tht(E^+/K)=\Sel^\tht(E^-/K)=\langle a,b_1,\ldots,b_m\rangle,\qquad
                  b_i=\chi_{\pi_i}.
\]
\end{proposition}
\begin{proof}
The good local conditions and class number one imply that a candidate,
after subtracting the unique multiple of $[c]$ that cancels its valuation at $\lambda$,
has the form
\[
   \zeta^z q^u\prod_i\pi_i^{x_i}\prod_{p\in P}p^{y_p}
   \quad\bmod K^{\times3}.
\]
For $E^+$ the unit line at $\lambda$ in \eqref{eq:wildplane} forces $z=0$.
At $p\in P$ the valuation and the unramified coordinate of the local
parameter are $(\epsilon_p,1)$, by reciprocity and the imposed residue
symbols. Those of the candidate are $(y_p,u)$. Thus $y_p=\epsilon_p u$.
At $q$ the condition is
\[
 z+\sum_p y_p=\Bigl(1+\sum_p\epsilon_p\Bigr)u,
\]
since $\rho_q(\lambda^2)=1$. Substitution gives $z=u$. For $E^-$ the tame lines are unchanged.
Use $c'=c^2/\lambda^3$ as parameter. The local Kummer plane is again
generated by $[c']$ and $[A_{c'}]$, by the same index calculation.
In the basis $\lambda,\zeta,4,\varepsilon$ the three local characters
have coordinates
\begin{equation}\label{eq:planes}
 a=(2,0,2,0),\quad \alpha^+=\chi_{A_c}=(0,0,2,2),\quad
 \alpha^-=\chi_{A_{c'}}=(0,2,2,1).
\end{equation}
Indeed $c\equiv7\lambda^2$ and $c'\equiv4\lambda$ modulo
$\lambda^4$. Substituting in the expansion of $A_s$ gives
\[
 A_c\equiv 1+\lambda^2\equiv 4^2\varepsilon^2,
 \qquad
 A_{c'}\equiv1+4\lambda-16\lambda^2+128\lambda^3
            \equiv\zeta^2 4^2\varepsilon
            \pmod{\lambda^4}.
\]
For the candidate to lie in the minus plane its $\zeta$ and $4$
coordinates must coincide,
giving $z=2u$. On either curve we obtain $u=z=0$ and all $y_p=0$.
The remaining characters satisfy every condition, and independence
follows from valuations.
\end{proof}

For the local conditions at higher levels, assume \eqref{eq:fixed}
and let $T_0$ generate $E_c[\tht]$ in the compatible system used
in \eqref{eq:rho}.
Its Kummer cocycle at level $s$ is the reduction of
\begin{equation}\label{eq:torsion}
                    \kappa_T(g)=\frac{\rho_\epsilon(g)-1}{\tht}.
\end{equation}
We divide in $R$ before reducing modulo $\tht^s$. Every coboundary at level
$s$ is a multiple of $\tht\kappa_T$. A cocycle is called locally
Kummer when its class belongs to the local point image.

At each bad place away from three the locally Kummer cocycles are exactly
the $R_s$-multiples of \eqref{eq:torsion}. Indeed inertia fixes just
$E_c[\tht]$ in the full $\tht$-power torsion, so the local $3$-adic
completion of the points has order three. The point $T_0$ therefore generates the local completion.
Adding coboundaries still gives multiples of \eqref{eq:torsion}.
For $u\in U$ take a tame inertia generator in the pro-$3$ quotient
with $\chi_u(\tau_u)=1$ and an arithmetic Frobenius lift $\phi_u$
with $\chi_u(\phi_u)=0$. These two elements topologically generate
the local pro-$3$ quotient. All the cocycles and actions in use factor
through pro-$3$ quotients since their affine images are $3$-groups
at finite levels. For $1\le s\le L+1$ a cocycle $f$ satisfies the local conditions at $U$ precisely when
\begin{align}
 f(\phi_{\pi_i})&=0 &&(1\le i\le m),\label{eq:pi}\\
 f(\tau_p)&=u_p(\epsilon_p) f(\phi_p) &&(p\in P),\label{eq:p}\\
 u_p(t)&=\frac{\zeta^{2t}-1}{\zeta^2-1}
       =\begin{cases}1&t=1,\\-\zeta&t=-1.\end{cases}\notag
\end{align}
Indeed $a(\phi_{\pi_i})=0$ and $a(\phi_p)=1$.
The splitting condition in \eqref{eq:fixed} makes the base character
trivial through level $L+2$, including the extra digit used in
\eqref{eq:torsion}. At $\pi_i$ the inertia value of $\kappa_T$ is
a unit, and at $p$ its Frobenius value is a unit. In particular
$u_p(t)\equiv t\bmod\tht$.

At $\lambda$, choose generators $\gamma_1,\ldots,\gamma_4$ of the
maximal local pro-$3$ group dual modulo the Frattini subgroup to a
basis of its characters. Write $\mathbf v(f)$ for the four values of
a local cocycle. There is a fixed linear map
\[
 \mathcal L\colon \Rr^4\longrightarrow \Rr^2
\]
whose reduction at each level tests local Kummer membership by
$\mathcal L\mathbf v(f)=0$. To construct it, take columns given by
$\kappa_T$, the compatible Kummer cocycle of $(A_c,A_c)$, and arbitrary
lifts of the value vectors of $\chi_\zeta,\chi_\lambda$. These four
columns form a basis over $\Rr$ by Lemma~\ref{lem:wild}. Take the last
two coordinates in this basis. The first two columns generate the
locally Kummer cocycles at every level. In fact the two points generate
the local $3$-adic completion over $R$ by Nakayama's lemma, since
their images generate modulo $\tht$, and all coboundaries are
multiples of $\kappa_T$. The completion is finitely generated by
the local formal group. One may use a single local curve and a single
choice of these columns for all signs, since the parameters differ
locally by cubes. The transport of compatible torsion bases can change
by a scalar unit, which preserves the locally Kummer submodule.
In particular the last two coordinates of $\chi_\zeta,\chi_\lambda$
modulo $\tht$ are the two standard vectors. These equations are used for $E^+$.
For $E^-$ the same description at the tame places holds with
$a$ replaced by $-a$. In particular, \eqref{eq:pi} holds for both
twists through level $s$ whenever $\psi(\phi_{\pi_i})\equiv
1\bmod\tht^{s+1}$.

We use these local conditions to construct the Frobenius matrix
for $E^+$ under \eqref{eq:fixed} and \eqref{eq:q}. Let $G$ be the
maximal pro-$3$ Galois group over $K$ unramified outside $\Sigma$.
Its character space has basis
\[
 \{\chi_u:u\in U\},\quad \chi_q,\quad\chi_\zeta,\ \chi_\lambda
\]
by Kummer theory and class number one. Use the inertia elements above,
an inertia element $\tau_q$ with $\chi_q(\tau_q)=1$, and two elements
$g_\zeta,g_\lambda$ completing the dual basis. By the pro-$3$ basis
theorem \cite[Proposition~3.9.1]{NSW} these elements generate $G$. Let $\mathcal F\twoheadrightarrow G$
be the free pro-$3$ group on lifts of these generators.
Choose words in $\mathcal F$ lifting $\phi_u$ for $u\in U$ and the
images of the four local elements $\gamma_\nu$. Fix these words
independently of $\epsilon$. Words may be limits of finite words.

Any assignment of values in $\Rr$ to the free generators defines
a unique crossed homomorphism on $\mathcal F$ for \eqref{eq:rho},
by the universal property applied to the finite affine $3$-group.
We can evaluate it on the chosen words before proving descent to $G$.

For column $j$ prescribe
\begin{equation}\label{eq:pins}
 f_j(\tau_{\pi_i})=\delta_{ij},\qquad f_j(\tau_q)=0 .
\end{equation}
Determine the remaining $d+2$ values by \eqref{eq:p} and
$\mathcal L\mathbf v(f_j)=0$ on the chosen words. These equations
are linear over $\Rr$ and invertible modulo $\tht$. Indeed, the
only basis character nonzero on $\phi_p$ is $\chi_q$, whose coefficient
in \eqref{eq:pins} is zero. All characters for $u\in U$ vanish at
$\lambda$, and $\mathcal L$ has the two standard columns there.
Consequently the equations have a unique solution, compatible with
reduction through every level. The reduction of $f_j$ modulo $\tht$
is $b_j$. Put
\begin{equation}\label{eq:F}
 \mathsf{F}_{ij}(\epsilon)=f_j(\phi_{\pi_i})\in\tht\Rr .
\end{equation}
Thus row $i$ tests at $\pi_i$ and column $j$ lifts $b_j$.

\subsection{Lifting pairings and descent from the free group}
We use the filtration by liftable Selmer classes as in
Fisher \cite[Sections~2 and~3]{FisherH}. Suppressing the sign of
the twist, put
\[
 V=\Sel^\tht(E_c/K)/\langle a\rangle,\qquad
 V_k=\im\big(\Sel^{\tht^k}(E_c/K)\xrightarrow{\ \tht^{k-1}\ }V\big).
\]
The arrow includes passage to the quotient by the torsion line. For $x,y\in V_k$
write $\bar x,\bar y$ for their images in $\Sha_c[\tht]$, and choose
$\widetilde x\in \Sha_c[\tht^k]$ with $\tht^{k-1}\widetilde x=\bar x$.
Identify $\tfrac13\Z/\Z$ with $\f$, and set
\begin{equation}\label{eq:B}
 B_k(x,y)=\pair{\widetilde x}{\bar y}_{\rm CT}.
\end{equation}

\begin{lemma}\label{lem:tower}
The form is well defined, $B_k(y,x)=(-1)^kB_k(x,y)$, and
$\rad B_k=V_{k+1}$. If $V_{L+1}=0$, then the rank over $K$ is zero,
$\Sha_c$ is finite and
\begin{equation}\label{eq:decomp}
              \Sha_c\simeq\bigoplus_{k=1}^{L}R_k^{\,\rk B_k}.
\end{equation}
\end{lemma}
\begin{proof}
The Cassels--Tate pairing is alternating on $\Sha_c$, with kernel its
maximal divisible subgroup \cite{PS}. The adjoint of $\tht$ is
$\overline\tht=-\tht$. Two lifts of $\bar x$ differ by a class killed
by $\tht^{k-1}$, whereas $\bar y$ is divisible by $\tht^{k-1}$.
Moving this power across the pairing proves independence of the lift
and gives the sign $-(-1)^{k-1}$.

By Kummer exactness $V_k$ maps onto
$\Sha_c[\tht]\cap\tht^{k-1}\Sha_c$. The kernel consists of the reduced
point classes, of dimension $\rk_\Z E_c(K)/2$, and persists at every
level. Since $\Sha_c[\tht]$ is finite, $\Sha_c$ is cofinitely generated
over $R$. Its divisible part also persists and splits off as an
$R$-module. On the finite quotient $A_0$ the pairing is perfect.
For $W_k=A_0[\tht]\cap\tht^{k-1}A_0$ this gives
\[
 W_k^\perp=\tht A_0+A_0[\tht^{k-1}].
\]
For $\tht^{k-1}z\in W_k$, the condition $z\in W_k^\perp$ is therefore
equivalent to $\tht^{k-1}z\in W_{k+1}$. This proves the radical
formula. If $V_{L+1}=0$, both persistent parts vanish and the
multiplicity of $R_k$ is $\dim W_k-\dim W_{k+1}=\rk B_k$.
\end{proof}

More generally let $h=\rk_\Z E_c(K)/2$ and let $e$ be the $R$-corank of
the divisible part of $\Sha_c$. Write $m_j=\rk B_j$ and $r_j=\dim V_j$.
Then $r_j=h+e+\sum_{t\ge j}m_t$. At any finite level we have a
noncanonical splitting
\begin{equation}\label{eq:fin}
 \Sel^{\tht^s}(E_c/K)\simeq R_1\oplus R_s^{h+e}\oplus
                           \bigoplus_{j\ge1} R_{\min(s,j)}^{m_j}.
\end{equation}
In fact the point image $J$ in this group $S_s$ is pure. If
$\delta_{\tht^s}(P)\in\tht^i S_s$ for $i\le s$, reduction to level $i$
gives $\delta_{\tht^i}(P)=0$, hence $P\in\tht^i E_c(K)$. Thus
$J\cap\tht^i S_s=\tht^iJ$. For each cyclic summand of the quotient of length $i$, lift a
generator to $z\in S_s$. Since $\tht^iz\in\tht^iJ$, subtracting
an element of $J$ gives a lift killed by $\tht^i$. These lifts
split the Kummer sequence and give \eqref{eq:fin}. In particular $\dim\Sel^3=1+m+\dim V_2$.

Descent from $\mathcal F$ to $G$ uses the following lifting
lemma, which imposes no local Kummer conditions at the new level.

\begin{lemma}\label{lem:lift}
On either twist, a global $R_k$-valued cocycle representing a Selmer
class and unramified outside $\Sigma$ has an $R_{k+1}$-valued cocycle lift,
unramified outside $\Sigma$, reducing to the prescribed cocycle.
\end{lemma}
\begin{proof}
The obstruction for the sequence
\[
 0\longrightarrow E_c[\tht]\longrightarrow E_c[\tht^{k+1}]
 \xrightarrow{\tht}E_c[\tht^k]\longrightarrow0
\]
is locally zero by lifting local point Kummer classes. Since
$E_c[\tht]\simeq\mu_3$, Brauer--Hasse--Noether kills the global
obstruction. A coboundary adjustment gives exact reduction of cocycles.
At a new tame prime outside $\Sigma$ the inertia values lie in the rational
kernel. A multiple of the character of its prime generator in that kernel
removes the inertia, without introducing new tame ramification elsewhere.
Performing this at the finitely many new primes gives the result. The
cocycle together with its action has finite $3$-group image, so it
factors through $G$.
\end{proof}

\begin{proposition}\label{prop:actual}
For $t\in\Rr^m$ put $x=t\bmod\tht$ and $f_t=\sum_j t_j f_j$.
Identify $x$ with $b_x=\sum_j x_j b_j\in V$.
If $\mathsf{F}t\equiv0\bmod\tht^k$ with $1\le k\le L$, then $f_t\bmod\tht^k$
is a global Selmer cocycle for $E^+$, and $f_t\bmod\tht^{k+1}$ is
a global cocycle lifting it. For every $y\in V_k^+$ we have
\begin{equation}\label{eq:comparison}
 B_k^+(x,y)=\eta_k\,y^t(\tht^{-k}\mathsf{F}t\bmod\tht),
 \qquad \eta_k\in\f^\times .
\end{equation}
The scalar depends only on the level and the pairing conventions.
The lift is Selmer if and only if $\mathsf{F}t\equiv0\bmod\tht^{k+1}$.
\end{proposition}
\begin{proof}
We argue by induction on $k$. The reduction of $f_t$ modulo $\tht$
is $b_x$, which is Selmer by Proposition~\ref{prop:first}. Suppose
$f_k=f_t\bmod\tht^k$ is a global Selmer cocycle and write
$f_{k+1}=f_t\bmod\tht^{k+1}$ on $\mathcal F$.
By Lemma~\ref{lem:lift} there is a global cocycle $F'$ on $G$
lifting $f_k$. The difference between $f_{k+1}$ and the pullback of
$F'$ takes values in $\tht^kR_{k+1}\simeq\f$ with trivial action, so it
is a character. The map
\[
 H^1(G,\f)\longrightarrow H^1(\mathcal F,\f)
\]
is an isomorphism by the choice of generators. Thus $f_{k+1}$
descends to $G$ before any local test on the new digit.

At $\lambda$ and $P$ the new cocycle is locally Kummer by construction,
and the same holds outside $\Sigma$ by unramifiedness. At $\pi_i$ take
$g_i$ to be the multiple of \eqref{eq:torsion} matching its inertia
value. Since $f_k$ is locally Kummer and the inertia value of
\eqref{eq:torsion} is a unit, $g_i$ reduces to $f_k$ locally.
Moreover $g_i(\phi_{\pi_i})=0$. Hence
$\tht^{-k}(f_{k+1}-g_i)$ is an unramified character at $\pi_i$ with
Frobenius value
\[
 z_i=\tht^{-k}(\mathsf F t)_i\bmod\tht .
\]
At $q$ the normalization $f_k(\tau_q)=0$ forces $f_k|_{G_q}=0$,
again by the unit inertia value of \eqref{eq:torsion}.
Since also $f_{k+1}(\tau_q)=0$, the character
$\tht^{-k}f_{k+1}|_{G_q}$ is unramified. Write $z_q$ for its
Frobenius value.

Let $X$ be the image of $f_k$ in $\Sha^+[\tht^k]$, so that
$\tht^{k-1}X=\bar x$. For any $b\in\Sel^{-\tht}(E^+/K)$,
let $Y_b$ be its image in $\Sha^+[\tht]$. We identify the dual
kernel $E^+[-\tht]$ with $E^+[\tht]$ by the identity on points.
The two first local point images coincide, since changing the
isogeny by a sign negates the connecting map.
The local formula of Morgan and Smith
\cite[Definition~3.2 and Section~6.1]{MS}, with the dual local
conditions of \cite[Proposition~6.1]{MS}, applied to $\tht^k\circ\tht$ gives
\[
 \pair{X}{Y_b}_{\rm CT}=
 \eta_k \left(z_q b(\tau_q)+\sum_i z_i b(\tau_{\pi_i})\right).
\]
Indeed, the sequence in Lemma~\ref{lem:lift} is exact with the
local Kummer conditions. Reduction maps the point image onto the
point image, and the preimage of the middle point condition under
inclusion of the kernel is the first point condition, by the maps
to $H^1(K_v,E^+)$. The global correction cochain may be taken to
be zero since $f_{k+1}$ is a cocycle. For the local point lifts take
$g_i$ at $\pi_i$, zero at $q$, and $f_{k+1}$ itself elsewhere.
The remaining cups have the unramified difference, global minus local,
as first factor. The scalar $\eta_k\in\f^\times$ accounts for the
pairing conventions. The isogeny Weil pairing on the two
kernels of order three is perfect and is preserved by transport from
$E$, so this scalar is the same on both twists.

Taking $b=b_y$ gives \eqref{eq:comparison}. Taking instead $b=a$
gives
\[
                         z_q+\sum_i z_i=0,
\]
since $Y_a=0$. Indeed $a$ is a multiple of the dual Kummer class of the rational
torsion point and has inertia value one at $q$ and each $\pi_i$.
Thus the local tests $z_i=0$ at all $\pi_i$ force $z_q=0$ as well.
Conversely those tests are necessary by \eqref{eq:pi}.
This proves the equivalence with $\mathsf F t\equiv0\bmod\tht^{k+1}$
and completes the induction.
\end{proof}

\begin{theorem}\label{thm:kernel}
For the plus twist and $1\le s\le L+1$, the map $t\mapsto[f_t]$
induces compatible $R_s$-linear isomorphisms
\begin{equation}\label{eq:kernels}
 \ker(\mathsf{F}\bmod\tht^s\colon R_s^m\longrightarrow R_s^m)
 \ \simeq\
 \frac{\Sel^{\tht^s}(E^+/K)}
 {\delta_{\tht^s}(E^+(K)[\tht])}.
\end{equation}
Write the Smith diagonal of $\mathsf{F}$ over $\Rr$ as $\tht^{h_i}$, with
$h_i=L+1$ for a zero entry. Then
\begin{equation}\label{eq:smithcounts}
 \dim V_s^+=\#\{i:h_i\ge s\},\qquad
 \rk B_k^+=\#\{i:h_i=k\}\quad(1\le k\le L).
\end{equation}
\end{theorem}
\begin{proof}
Proposition~\ref{prop:actual} gives the map, using the last assertion
with $k=s-1$ for $s>1$. The normalizing equations commute with
reduction. Conversely, every Selmer cocycle factors through $G$.
Indeed the action is unramified outside $\Sigma$, coboundaries vanish on
inertia there, and the local point classes are unramified. The affine
image is a $3$-group. On such cocycles the equivalence relation on
the right of \eqref{eq:kernels} is precisely addition of
$R_s\kappa_T$. This follows from \eqref{eq:torsion}, since the
coboundaries are $\tht R_s\kappa_T$ and the remaining multiples
represent the point classes of $E^+(K)[\tht]$.

Each coset has a unique representative vanishing on $\tau_q$, by the
unit inertia value of $\kappa_T$. Its values $t_i$ on $\tau_{\pi_i}$
determine its pullback to $\mathcal F$ uniquely by the invertible
system following \eqref{eq:pins}. This pullback is $f_t$, and the
remaining local tests \eqref{eq:pi} say precisely that $\mathsf{F}t=0$ in $R_s^m$.
This gives the inverse, compatibly with reduction.

Thus $V_s^+$ is the image of the kernel at level $s$ in $\f^m$.
A Smith coordinate can reduce to a nonzero residue precisely when
$h_i\ge s$. The rank assertion follows by Lemma~\ref{lem:tower}.
\end{proof}

The exponent $L+1$ means that a class survives the truncation.
By \eqref{eq:smithcounts} the truncated Smith exponents are
independent of the words lifting Frobenius.

\begin{corollary}\label{cor:eval}
Assume \eqref{eq:basic}--\eqref{eq:param}. On either curve take a
global cocycle $f$ of level $k+1$ supported on $\Sigma$, whose reduction
at level $k$ is Selmer and whose first reduction is $b_x$.
Use the torsion cocycle $\kappa_T$ for that curve and put
\[
 g_i=\frac{f(\tau_{\pi_i})}{\kappa_T(\tau_{\pi_i})}\,\kappa_T
       \quad\text{on }G_{\pi_i}.
\]
For $y\in V_k$ write $b_y=\sum_i y_i b_i$ and
$\beta_k=\eta_k^{-1}B_k$. Then
\begin{equation}\label{eq:corrected}
 \beta_k(x,y)=\sum_i y_i\,\tht^{-k}
            (f-g_i)(\phi_{\pi_i})\bmod\tht .
\end{equation}
If the base Frobenius at every $\pi_i$ is $1\bmod\tht^{k+2}$, then
\begin{equation}\label{eq:any}
 \beta_k(x,y)=\sum_i y_i\,\tht^{-k}f(\phi_{\pi_i})\bmod\tht .
\end{equation}
\end{corollary}
\begin{proof}
Apply the local pairing formula in the proof of
Proposition~\ref{prop:actual} with $b=b_y$. It only requires a
global cocycle lift and local point lifts of its reduction.
At $\pi_i$ the denominator defining $g_i$ is a unit. The tame
torsion description shows that $g_i$ and $f$ agree modulo $\tht^k$
on the whole decomposition group, since they match on inertia.
Their difference divided by $\tht^k$ is therefore an unramified
character. At $\lambda,q$ and $P$ any local point lift suffices
since $b_y$ is locally zero. Such lifts exist by Kummer exactness,
adjusting by coboundaries to match the prescribed reduction.
Outside $\Sigma$ take $f$ itself. This proves \eqref{eq:corrected}, with
the same order of cup factors and the same scalar for both curves.
Finally $a(\phi_{\pi_i})=0$, so the value of either torsion cocycle
there is $(\psi(\phi_{\pi_i})-1)/\tht$. The extra Frobenius congruence
makes this zero at level $k+1$, giving \eqref{eq:any}.
\end{proof}

\section{Reciprocal twists and ramified ideal classes}\label{sec:bridge}
Schaefer \cite{Schaefer} compares ideal class groups with Selmer groups
attached to isogenies. For the cube sum problem, see Jha, Majumdar
and Shingavekar \cite{JMS} and Das and Jha \cite{DJ}.
De, Majumdar and Mondal \cite{DMM} use relative class groups to
study Selmer groups of CM twists at primes of good reduction.
Here the prime above three ramifies in $D_c/K$. Its ideal class
determines the difference between the two second pairings.

\subsection{The first two pairings}
Assume \eqref{eq:basic}--\eqref{eq:param} and put
\[
 \omega=1-\sigma,\qquad d_j=\dim_{\f}(\omega^{j-1}\A/\omega^j\A),
 \qquad M=(\beta_1^+(b_i,b_j))_{ij}.
\]
We identify $V$ with $\f^m$ using the basis $b_i$ of
Proposition~\ref{prop:first}, and use the normalization
$\beta_j^\pm=\eta_j^{-1}B_j^\pm$ of Corollary~\ref{cor:eval}.
For $j\le2$ we may use \eqref{eq:any} and the matrix \eqref{eq:F}
with $L=2$, since \eqref{eq:basic} implies splitting through level four.

\begin{theorem}\label{thm:jointfirst}
For \eqref{eq:basic}--\eqref{eq:param} there is a vector $w\in\f^m$
defined by the evaluation of unramified character lifts at the prime above
$\lambda$ in \eqref{eq:mw}. Put $W=\ker M$ and define
$\ell\colon W\to\f$ by $\ell(x)=x^tw$. Then
\begin{gather}
 d_1=m+d,\qquad d_2=m,\qquad d_3=m-\rk[M\mid w],\label{eq:classmain}\\
 \beta_1^-=-\beta_1^+,\quad V_2^\pm=W,\qquad
 (\beta_2^--\beta_2^+)(x,y)=2\ell(x)\ell(y)\quad(x,y\in W).\label{eq:recipmain}
\end{gather}
For each fixed vector $\epsilon$, the pair $(M,w)$ is uniform on
$\Alt_m(\f)\times\f^m$ as $q$ runs through $\calP$.
A governing field for $(M,w)$ and the residue conditions on $q$ has degree
$3^{2m+d+2+\binom m2}$ over $K$.
\end{theorem}

\begin{proof}
Put $Q=q\prod_{p\in P}p^{e(\epsilon_p)}$, so $a=2\chi_\lambda+\chi_Q+\sum b_i$.
Write $P_v$ for the ideal class of the unique prime of $D_c$ above a
ramified prime $v$. The dual $\A^\vee=\Hom(\A,\Q_3/\Z_3)$ has
contragredient action. We use the same symbol for a character of $G_K$ and its restriction to $G_{D_c}$.

Since $1+\sigma+\sigma^2$ kills $\A$, we have $\omega^2=-3\sigma$
on $\A$. All $m+d+2$ ramified primes are totally ramified.
The unit $\zeta$ fails to be a local norm at $q$ by \eqref{eq:q}.
The units of $K$ that are global norms are exactly $\{\pm1\}$, and
both are norms of units. The ambiguous and strongly ambiguous class
number formulas \cite{Gerth,Lemmermeyer} therefore give the same order
$3^{m+d+1}/3=3^{m+d}$. Hence $d_1=m+d$ and $\A[\omega]$ is generated
by the $P_v$. The principal ideal of $\sqrt[3]c$ gives
\begin{equation}\label{eq:principal}
 2P_\lambda+\sum_iP_{\pi_i}+\sum_{p\in P}\epsilon_p P_p+P_q=0.
\end{equation}
Here $3P_v=0$ since the base ideal is principal.

The $m+d$ characters $\chi_u$ for $u\in U$ restrict to a basis of
$\A^\vee[\omega]$. Indeed they are unramified over $D_c$ at every
tame place, by total ramification at the primes dividing their
radicands, and trivial at $\lambda$. They are independent since the
kernel of restriction on cubic classes is $\langle[c]\rangle$.
Each $b_i$ annihilates all $P_v$. At its own prime $\pi_i$
the local character $b_i$ equals $a$ because every other factor
of $c$ is a local cube there. At the other ramified places
$b_i$ is already zero over the base field. For the other characters we have
\begin{equation}\label{eq:auxeval}
 \chi_p(P_{p'})=-\epsilon_p\ind_{p=p'},\quad
 \chi_p(P_q)=1,\qquad \chi_p(P_{\pi_j})=\chi_p(P_\lambda)=0.
\end{equation}
At $p$ subtract $\epsilon_p a$ from $\chi_p$. This gives an
unramified character of Frobenius value $-\epsilon_p$ since the unit
part of $c$ has logarithm one there. This proves the diagonal formula.
All remaining evaluations follow from the residue conditions.

Consequently
\[
 \A^\vee[\omega]\cap\omega\A^\vee=\langle b_i|_{G_{D_c}}\rangle_i,
 \quad d_2=m,\quad
 J_1:=\A[\omega]\cap\omega\A=\langle P_{\pi_j},P_\lambda\rangle_j .
\]
For the last equality first eliminate $P_q$ using \eqref{eq:principal},
then test with \eqref{eq:auxeval}. The annihilator equalities use that
the adjoint of $\omega$ is associated to $\omega$.
Choose lifts $\omega\psi_i=b_i|_{G_{D_c}}$ and normalize them by
$\psi_i(P_p)=0$ for every $p\in P$, possible by \eqref{eq:auxeval}.
These unramified characters are killed by three since $\omega^2\psi_i=0$.
Their ambiguity now consists of linear combinations of the $b_j$.
Set
\begin{equation}\label{eq:mw}
 M'_{ij}=\psi_i(P_{\pi_j}),\qquad w_i=\psi_i(P_\lambda).
\end{equation}
The $b_j$ annihilate every $P_v$, so both $M'$ and $w$ are
independent of the lifts. The pairing
$(b_x,P)\mapsto\psi_x(P)$ on
$(\A^\vee[\omega]\cap\omega\A^\vee)\times J_1$, where
$\psi_x=\sum x_i\psi_i$, has left radical
$\A^\vee[\omega]\cap\omega^2\A^\vee$ and right radical
$\A[\omega]\cap\omega^2\A$. Indeed on a summand of length one neither
side contributes, on length two the pairing is perfect, and on a
longer summand it is zero. This proves $d_3=m-\rk[M'\mid w]$.

For $g\in G_{D_c}$ the vector $b_i(g)+\tht\psi_i(g)$ in $R_2$
is equivariant for the quotient action $1+\tht a$.
In fact $\psi_i(sgs^{-1})=\psi_i(g)+b_i(g)$ if $s$ maps to $\sigma$.
Take such an $s$ in inertia at $\lambda$. The vector vanishes
at $s^3$ by unramifiedness over $D_c$, and $b_i(s)=0$. Define
the value on $gs^j$ for $g\in G_{D_c}$ and $0\le j<3$ to be the
value on $g$. Equivariance and the vanishing at $s^3$ give a global
cocycle $b_i+\tht h_i$ supported on $\Sigma$, with
\[
 \partial h_i=-a\smile b_i,\qquad h_i|_{G_{D_c}}=\psi_i.
\]
The reciprocal cocycle is $b_i-\tht h_i$. Since
$\chi_{\pi_j}(\phi_{\pi_j})=a(\phi_{\pi_j})=0$,
$\phi_{\pi_j}$ is a residue Frobenius also over the totally ramified
local extension. Corollary~\ref{cor:eval} gives
$\beta_1^+(b_i,b_j)=h_i(\phi_{\pi_j})=M'_{ij}$, where $i$ indexes
the source. In the matrix \eqref{eq:F} this is the entry
$\tht^{-1}\mathsf{F}_{ji}\bmod\tht$. Thus $M=M'$ and $\beta_1^-=-\beta_1^+$.
In particular $M$ is alternating.

To determine how $(M,w)$ varies with $q$ and $\epsilon$, write
$d_*=\chi_\tht$. It is zero locally at $U$ and $q$, and
$[a,d_*]_\lambda=0$ by reciprocity. For $v=\pi_j$ with $i<j$, or
$v=\tht$, let $L_{iv}$ stand for $M_{ij}$ or $w_i$, respectively.
With the supported cochains of Section~\ref{sec:triple}, we have
\begin{equation}\label{eq:variation}
 L_{iv}(q,\epsilon)=c_{iv}+h_{\pi_i,v}(\Frob_q)
            +\sum_{p\in P}\epsilon_p h_{\pi_i,v}(\Frob_p).
\end{equation}
The constant $c_{iv}$ depends only on $I,P$ and the chosen cochains.
To see this, take the difference between two parameters, put
$a_0=a-a'$ and $h=h_i-h_i'$, and sum local invariants of
\[
             h\smile\chi_v+a_0\smile h_{\pi_i,v}.
\]
This is closed by the two cochain equations. At the base primes
and at $\lambda$, $a_0=0$. For $v=\pi_j$ only $\pi_j$ contributes
among these places, with invariant
$M_{ij}(q,\epsilon)-M_{ij}(q',\epsilon')$. For $v=\tht$ only $\lambda$
contributes, with invariant $w_i-w_i'$. Indeed $h_i$ there is unramified
modulo $a$ with Frobenius value $w_i$, since its restriction over the
totally ramified extension is unramified. Subtracting multiples of $a$
does not affect the cup with $d_*$. At the auxiliary and moving primes
$b_i=\chi_v=0$, and the second term contributes the negative of the
valuation difference times the indicated unramified value. Other places
have zero invariant by unramifiedness. This proves \eqref{eq:variation}.

Adjoin to $K(\sqrt[3]\zeta,\sqrt[3]\lambda,\sqrt[3]u:u\in U)$
the Heisenberg fields for $(\pi_i,\pi_j)$, $i<j$, and $(\pi_i,\tht)$.
The Kummer field has degree $3^{m+d+2}$. The commutators used in
Lemma~\ref{lem:prescribe} give all $\binom m2+m$ independent central
directions, and the kernel embeds into their product. The Frobenius
elements above the stipulated abelian element are central because
all $b_i$ and $d_*$ vanish on them. Thus the total degree is
$3^{m+d+2+\binom m2+m}$. Chebotarev and \eqref{eq:variation}
give the asserted uniform distribution for fixed $\epsilon$.

It remains to compare the second pairings on $W$. For $x\in W$
put $h_x=\sum x_i h_i$, $\kappa=\chi_\zeta$ and $b_x=\sum x_i b_i$.
We lift $b_x$ to the two $3$-Selmer groups by the cocycles
$b_x+\tht H^\pm_x$ in $R_2$, where
\begin{equation}\label{S:H}
 H^+_x=h_x+\ell(x)\chi_Q,\qquad
 H^-_x=-h_x+\ell(x)(\chi_Q+2\kappa).
\end{equation}
At each $\pi_j$ their Frobenius values vanish since $x^tM=0$.
At $p\in P$ we have $b_x=0$, the lift $\psi_x$ evaluates to
zero by normalization, and $\chi_Q=a$ locally. Thus $H_x^\pm$ is a multiple of $a$, giving a coboundary. At $q$ and $\lambda$,
$h_x$ modulo $a$ is unramified with Frobenius value $\ell(x)$
by \eqref{eq:principal}. At $q$, $\chi_Q$ modulo $a$ has unramified
value $-1$, and $\kappa$ has value $1$, so $H_x^\pm$ vanish modulo $a$. At $\lambda$ the unramified character
of value one is $2\chi_\varepsilon$, so the corrected characters
modulo $a$ are $\ell(x)\alpha^\pm$ by \eqref{eq:planes}.
Hence the lifts are locally Kummer at $\lambda$ as well, by
the preimage property in Proposition~\ref{prop:actual}.

Transport the compatible generators of $E[\tht^s]$ to both twists
by cubic scaling. In $R_3$ the actions are
\begin{equation}\label{S:rho}
 1\pm a(g)\tht+\bigl(\kappa(g)+2a(g)^2\bigr)\tht^2,\qquad \kappa=\chi_\zeta.
\end{equation}
Indeed $\psi\equiv1+t\tht^2\bmod\tht^3$. Taking norms modulo nine
gives $1-6t\equiv1+3\chi_\zeta$, since the determinant is cyclotomic
and the terms in $\tht^3$ cancel. Hence $t=\kappa$. Multiplication by
$\zeta^{\pm2a}\equiv1\pm a\tht+2a^2\tht^2\bmod\tht^3$ gives \eqref{S:rho}.

Put $\xi_0=\chi_Q+\kappa$. Choose a supported global lift $f^+$ to $R_3$
of $b_x+\tht H_x^+$ by Lemma~\ref{lem:lift}. Write a bar for the
involution $\tht\mapsto-\tht$ on $R_3$. By \eqref{S:rho}, the
conjugate $\overline{f^+}$ is a cocycle for the minus action.
Its coefficient of $\tht$ in $R_2$ is $-H_x^+$, whereas
\eqref{S:H} gives $H_x^-=-H_x^++2\ell(x)\xi_0$.

The local cups of $a$ and $d_*$ vanish. As in \eqref{eq:cochain},
choose $h_*$ supported on $\Sigma$ with $\partial h_*=-a\smile d_*$.
Put $\tau=a^2-h_*+\sum_i h_i$.
Since $\partial(a^2)=a\smile a$ in characteristic three and
$a+d_*-\sum_i b_i=\xi_0$, we have $\partial\tau=a\smile\xi_0$.
Thus a supported global lift of $b_x+\tht H_x^-$ is
\[
 f^-=\overline{f^+}+2\ell(x)(\tht\xi_0+\tht^2\tau).
\]
Indeed $3\tht=0$ in $R_3$, so the displayed correction is
independent of digit lifts. Its ordinary coboundary is
$2\ell(x)\tht^2 a\smile\xi_0$, as required for the minus action.
At $\phi_{\pi_j}$ the character $\xi_0$ vanishes and $f^+$ takes
values in $\tht^2R_3$, on which conjugation is trivial. Hence
\eqref{eq:any} gives
\[
 (\beta_2^--\beta_2^+)(x,y)
   =2\ell(x)\sum_j y_j\tau(\phi_{\pi_j}).
\]

Set $h_*'=-h_*+ad_*$, with $ad_*$ denoting pointwise multiplication. Then $\partial h_*'=-d_*\smile a$ and
\[
 Z_j=h_*'\smile b_j+d_*\smile h_j
\]
is a global $2$-cocycle. At $\pi_j$ its invariant is $-h_*(\phi_{\pi_j})$. At
$\lambda$ it is $-w_j$. Indeed $b_j=0$ there, $h_j$ is unramified modulo $a$,
$a\smile d_*$ has invariant zero and $v_\lambda(\tht)=1$. All other ramified places
have $b_j=d_*=0$, and the remaining places are unramified. Thus global reciprocity
gives $h_*(\phi_{\pi_j})=-w_j$. Consequently
\begin{equation}\label{eq:taueval}
 \tau(\phi_{\pi_j})=w_j+\sum_i M_{ij}.
\end{equation}
Since $My=0$, the sum against $y$ is $\ell(y)$. This proves
\eqref{eq:recipmain}.
\end{proof}

The radicals $V_3^\pm$ are nested and their dimensions differ by at
most one. Indeed, for a symmetric matrix $A$ and $A'=A+\kappa vv^t$,
if $v\in\im A=(\ker A)^\perp$ then $\ker A\subseteq\ker A'$.
Otherwise $A'x=0$ implies $Ax=0$. The dimension bound follows from
$\rk(A'-A)\le1$.

Given $M$ with $\dim W=t$, the restriction of $w$ to $W$ is uniform.
Thus $d_3=t$ with probability $3^{-t}$ and $d_3=t-1$ otherwise.
Both $3$-Selmer dimensions equal $1+m+t$ by \eqref{eq:fin}, and both
ranks are at most $2t$. For even $m$, $d_3=0$ is equivalent to $t=0$
by parity. If $t=0$, both curves have rank zero and
$\Sha^+\simeq\Sha^-\simeq R_1^m$ by Lemma~\ref{lem:tower}.
Conversely, rank zero and this module structure on either curve
imply $t=0$. On this locus $\A$ has $d$ summands of length one
and $m$ of length two. For even $m$ the probability is $\prod_{j=1}^{m/2}(1-3^{-(2j-1)})$ by
the alternating matrix count in Appendix~\ref{sec:groupcounts}.
For odd $m$, $d_3=0$ requires $t=1$ and $\ell\ne0$.

For fixed $I,P,\epsilon$ the same densities hold in order of
discriminant norm, since this norm is a constant times $(\Nm q)^2$
by \eqref{eq:discs}.

\subsection{The fourth class group quotient}\label{sec:classfour}
Write $W_0=\ker(\ell\colon W\to\f)$ and $\chi_x=b_x|_{G_{D_c}}$.
Since $M^t=-M$, the condition $\ell=0$ is equivalent to
$w\in W^\perp=\im M$. This can hold even for $w\ne0$.
Put $J=\A[\omega]\cap\omega^2\A$ and
$\mathcal X_2=\A^\vee[\omega]\cap\omega^2\A^\vee$. The pairing
\begin{equation}\label{S:R2}
\mathcal R^{(2)}:\mathcal X_2\times J\longrightarrow\f,\qquad
(\chi,P)\longmapsto\phi(P),\quad\omega^2\phi=\chi
\end{equation}
is well defined since the difference of two lifts is killed by $\omega^2$ and
annihilates $\omega^2\A$. Its rank is $d_3-d_4$ by elementary divisors (only the
factors of length three contribute). The map $x\mapsto\chi_x$ identifies $W_0$ with
$\mathcal X_2$, by the first lifting pairing above. For all $y\in V$
write $P_y=\sum_j y_jP_{\pi_j}$. When $y\in W$ this element belongs
to $J$, since it annihilates all characters in
$\A^\vee[\omega^2]$, spanned by the $\psi_i$ and all the invariant characters
$\chi_u$, $u\in I\sqcup P$.

Choose $\nu_i$ supported on $\{\lambda,\pi_i\}$ with
$\partial\nu_i=-\kappa\smile b_i$, as in \eqref{eq:cochain}. The matrix
\begin{equation}\label{S:C}
 C_{ij}=\nu_i(\Frob_{K_{\pi_j}(\sqrt[3]{\pi_j})})
\end{equation}
is well defined with these choices since $\kappa$ vanishes locally at $\pi_j$, and a tame
cubic inertia character becomes unramified after adjoining the cube root of $\pi_j$.
Both the local fields and the choice of cochains can be fixed
independently of $q$ and $\epsilon$.

\begin{lemma}\label{H:alternating}
The matrix $C$ is alternating and independent of the choice of
supported cochains $\nu_i$.
In particular, $C=0$ for $m=1$.
\end{lemma}
\begin{proof}
The difference of two supported choices is a Kummer character generated by
$\zeta,\lambda,\pi_i$, since $\Cl(K)=1$. These characters vanish at every other fixed
prime and on $K_{\pi_i}(\sqrt[3]{\pi_i})$, proving independence.

For the diagonal, pointwise squaring of an $\f$-valued character gives
$\partial(b_i^2)=b_i\smile b_i$. Therefore
\[
 Z_i=\nu_i\smile b_i-\kappa\smile b_i^2
\]
is a global $2$-cocycle. At $\lambda$ the character $b_i$ vanishes. Away from the
support the class is unramified. At $\pi_i$ the character $\nu_i$ is unramified modulo $b_i$.
Since $[b_i,b_i]_{\pi_i}=0$ and $\kappa$ vanishes there, the invariant
is $C_{ii}$ by our normalization. Reciprocity gives $C_{ii}=0$.

For $i\ne j$, use the pointwise product identity
\[
 \partial(b_ib_j)=-b_i\smile b_j-b_j\smile b_i.
\]
It shows that
\[
 Z_{ij}=\nu_i\smile b_j+\nu_j\smile b_i+\kappa\smile(b_ib_j)
\]
is a $2$-cocycle. Its only possible nonzero invariants are at $\pi_i$ and $\pi_j$,
where they equal $C_{ji}$ and $C_{ij}$, respectively.
Reciprocity gives $C_{ji}=-C_{ij}$.
\end{proof}

\begin{proposition}\label{S:fourth}
For $x\in W_0$ and $y\in W$,
\begin{equation}\label{S:fourthB}
\beta_2^+(x,y)=\beta_2^-(x,y)
=\mathcal R^{(2)}(\chi_x,P_y)+x^tCy.
\end{equation}
Consequently, if $\ell\ne0$, then
\begin{equation}\label{S:d4}
d_4=d_3-\rk\bigl((\beta_2^+-C)|_{W_0\times W}\bigr).
\end{equation}
If $\ell=0$, the right side of \eqref{S:d4} is between $d_4$ and $d_4+1$. Example~\ref{ex:column} attains the upper bound.
\end{proposition}
\begin{proof}
Choose $\phi\in\A^\vee$ with $\omega^2\phi=\chi_x$ and put
$\psi^\circ=\omega\phi$. Since $\omega^2=-3\sigma$ and $\chi_x$
is invariant, $3\phi=-\chi_x$.
Represent a character killed by $3^a$ by sending $r/3^a\bmod\Z_3$
to $r\bmod3^a$. In these coordinates the $\Z/9\Z$-valued character
$\widehat\phi$ representing $\phi$ reduces modulo $3$ to
$-b_x|_{G_{D_c}}$. First use the auxiliary module $R_3$ with
action $\zeta^{2a}$, omitting the base curve character $1+\kappa\tht^2$. On $G_{D_c}$
define the homomorphism
\[
 \mathfrak f(g)=-\widehat\phi(g)+\tht(\psi^\circ(g)-b_x(g)).
\]
For $s$ mapping to $\sigma$, contragredience gives
$\psi^\circ(sgs^{-1})=\psi^\circ(g)+b_x(g)$ and
$\widehat\phi(sgs^{-1})=\widehat\phi(g)+3\psi^\circ(g)+3b_x(g)$.
Indeed $\sigma^{-1}=1+\omega+\omega^2$ on this character since
$\omega^3\phi=0$, and a character killed by three is embedded
in $\Z/9\Z$ by multiplication by three. Hence
\[
 \mathfrak f(sgs^{-1})-\mathfrak f(g)
   =\tht b_x(g)-3(\psi^\circ(g)+b_x(g))
   =(\zeta^2-1)\mathfrak f(g)
\]
in $R_3$, using $\zeta^2-1=\tht+2\tht^2\bmod\tht^3$. Choose $s$ in inertia at $\lambda$ and
extend by $\mathfrak f(s)=0$. All three characters are unramified on $G_{D_c}$, so $\mathfrak f(s^3)=0$.
The reduction of this cocycle gives the class group lift $\psi^\circ-\chi_x$ of
$\chi_x$. It is normalized at the auxiliary primes since
$\psi^\circ\in\omega\A^\vee$ annihilates $\A[\omega]$ and
$\chi_x(P_p)=0$. Thus $\psi^\circ-\chi_x$ differs from $\psi_x$
by a linear combination of the $b_i|_{G_{D_c}}$. Extending by
zero at the same $s$ shows that the discrepancy at level two is
the image of a $\tht$-Selmer class. As $x\in W_0$, the correction in
\eqref{S:H} vanishes. The reduction of $\mathfrak f$ is therefore Selmer.

Add $\tht^2\sum_i x_i\nu_i$ to $\mathfrak f$. This is a cocycle for the actual action
\eqref{S:rho}, since replacing the auxiliary action by the actual one changes
the right side of $\partial f=(1-\rho_+)\smile f$ by
$-\tht^2 \kappa\smile b_x$, and $\partial\sum_i x_i\nu_i=-\kappa\smile b_x$. On $\phi_{\pi_j}$ the lower coordinates
vanish. Since $3P_{\pi_j}=0$, write
$\widehat\phi(P_{\pi_j})=3t_j\bmod9$. In $R_3$ the term $-3t_j$
is $\tht^2t_j$, so the coefficient of $\tht^2$ in $\mathfrak f(\phi_{\pi_j})$ is
$t_j=\phi(P_{\pi_j})$ in $\f$. Corollary~\ref{cor:eval} yields the plus equality
in \eqref{S:fourthB}. The minus equality is \eqref{eq:recipmain}.

The first lifting pairing evaluated on the spanning set $P_{\pi_j},P_\lambda$ has
matrix $[M\mid w]$. Its right radical is $J$. Thus $J$ is the image of all pairs
$(y,t)$ with $My+tw=0$ under $(y,t)\mapsto P_y+tP_\lambda$. When $\ell\ne0$,
$w\notin\im M$, so necessarily $t=0$ and $P_y$ for $y\in W$ span $J$. Equation
\eqref{S:fourthB} and the rank of \eqref{S:R2} prove \eqref{S:d4}. When $\ell=0$, the
span of the $P_y$ has codimension at most one in $J$, proving the remaining bound.
\end{proof}

When $\ell=0$ take $y_0$ with $My_0=-w$ and put
$P_*=P_\lambda+P_{y_0}$, $w^{(2)}(x)=\mathcal R^{(2)}(\chi_x,P_*)$.
The same spanning argument gives
\[
 d_4=d_3-\rk\left[(\beta_2^+-C)|_{W_0\times W}\ \middle|\ w^{(2)}\right].
\]
A different solution adds a combination of the preceding columns.
When choosing the base primes we may arrange $C=0$, by imposing
vanishing of the coordinates for $(\pi_i,\zeta)$ in
Lemma~\ref{lem:prescribe} and using the skew-symmetry in the two
arguments of the supported cochain at the later prime.

\begin{example}\label{ex:column}
Take $m=1$, $P=\varnothing$, $\pi=-17-18\zeta$ and $q=7+9\zeta$.
Their norms are $307$ and $67$, and $\zeta$ reduces to $289$ and
$29$, respectively. Direct exponentiation gives
\eqref{eq:basic} and \eqref{eq:q}. Put $u=7+12\zeta$ of norm $109$,
$\alpha^3=c=\lambda^2\pi q$ and $\gamma=\alpha^2/\lambda$.
The element $\gamma$ is integral since $\gamma^3=\lambda\pi^2 q^2$.
We use the relative norm
\[
 F(X,Y,Z)=\Nm_{D_c/K}(X+Y\alpha+Z\gamma)
    =X^3+\lambda^2\pi qY^3+\lambda\pi^2q^2Z^3-3\lambda\pi qXYZ.
\]
First $F(5+4\zeta,-2-2\zeta,0)=(1+\zeta)\lambda^2u^3$.
Modulo $u$, $\zeta=63$ and the possible residues of $\alpha$ are
$25,35,49$. These are distinct roots, so $u$ splits completely.
The residues of $5+4\zeta-(2+2\zeta)\alpha$ are $0,28,89$ in this
order. Let $T$ be the projection to $\A$ of the class of the prime
with $\alpha\equiv25$. The norm therefore gives valuation three at
this prime and two at the unique prime above $\lambda$, with no other
prime divisors. Hence $2P_\lambda+3T=0$, so $P_\lambda=3T$ since
$3P_\lambda=0$. Also $\pi^{36}\equiv63\pmod u$, hence
$b_1|_{G_{D_c}}(T)=1$. Since $d_1=1$, Nakayama's lemma gives $\A=RT$.
Thus $\omega^3\A=0$ because $\omega P_\lambda=0$. Moreover
$w=0$ since $\psi_1$ is killed by three, and $M=0$ by alternation.
Thus \eqref{eq:classmain} gives $d_3=1$, while $d_4=0$.
In particular $\A\simeq R_3$.

For a second norm identity, take
\[
\begin{aligned}
 X&=7340706507288-5916791495080\zeta,\\
 Y&=-261036944994+1376377835922\zeta,\\
 Z&=-292744250223-387086974080\zeta.
\end{aligned}
\]
Direct substitution gives $F(X,Y,Z)=-\pi$. Thus $P_\pi=0$.
Here $W_0=W=V$ and $C=0$, so \eqref{S:fourthB} gives
$\beta_2^+=\beta_2^-=0$.
Omitting $w^{(2)}$ would therefore give $1$ in place of $d_4=0$.
\end{example}

\section{Prescribing the groups of the twists}\label{sec:support}
A finite $\Sha_c$ is a direct sum of two copies of an abelian
$3$-group by the Cassels--Tate pairing \cite{PS}. Over $R$ every
odd length has even multiplicity, since $B_k$ is alternating
for odd $k$ and $\rk B_k$ counts the summands of length $k$
by the proof of Lemma~\ref{lem:tower}.
We realize all the allowed types using a common set of primes.
For $n\ge1$ let
\begin{equation}\label{eq:d}
 d_0=3(3^n-1)\binom{m+1}{2}+(5\cdot3^{n-1}-3)\binom m2.
\end{equation}

\begin{theorem}\label{thm:main}
For each $m,n\ge1$ there are $I,P$ satisfying \eqref{eq:fixed} with
$|I|=m$ and $|P|=d_0$ such that the following holds for every
$q\in\calP$. Given $1\le \ell_1\le\cdots\le \ell_m\le 2n$ in which each
odd length occurs with even multiplicity, some sign vector $\epsilon$
gives $\rk_\Z E_c(K)=0$ and $\Sha_c\simeq\bigoplus_i R_{\ell_i}$.
In particular, for $\ell_i=2n_i$ we obtain
\begin{equation}\label{eq:result}
 \Sha_c\simeq\bigoplus_i R_{2n_i}
       \simeq\bigoplus_i(\Z/3^{n_i}\Z)^2
\end{equation}
as an $R$-module and as an abelian group, respectively.
The set $\calP$ has density $3^{-m-d_0-2}$ among the primes of $K$.
\end{theorem}

For instance, when $m=n=2$, the same $q$ gives
$(\Z/3\Z)^4$, $(\Z/3\Z)^2\oplus(\Z/9\Z)^2$ and $(\Z/9\Z)^4$.
For the zero group, take $I=P=\varnothing$ in the proof of
Proposition~\ref{prop:first}. The reduced Selmer group vanishes,
so the rank and $\Sha_c$ both vanish. To treat positive $m$ we
first bound the degree of the entries of $\mathsf F$ as functions
of the signs and then count the solutions of the resulting congruences.

\subsection{Leading terms and the choice of primes}\label{sub:blocks}
For functions of the signs with values in $\Rr$, write
\[
 g=\sum_{A\subseteq P}g_A\epsilon_A,\qquad
 \epsilon_A=\prod_{p\in A}\epsilon_p,\qquad
 g_A=2^{-d}\sum_{\epsilon}g(\epsilon)\epsilon_A .
\]
Since $2$ is a unit, this expansion is unique. Multiplication of
monomials corresponds to symmetric difference of supports. We call
$|A|$ the degree of $\epsilon_A$ and use the convention $v_\tht(0)=\infty$.

For a word $\mathfrak w$ let $\mathsf{C}_{\mathfrak w,x}$ be the value at $\mathfrak w$ of the crossed
homomorphism taking generator $x$ to $1$ and all others to zero. Thus evaluation at
$\mathfrak w$ is a linear row in the generator values.
We omit the column $\tau_q$ because \eqref{eq:pins} sets its value to zero.
For $u\in U$ the row $\mathsf{C}_{\phi_u,*}$ will be indexed simply by $u$.
Put $J=\{g_\zeta,g_\lambda\}$ and $\mathcal D=P\sqcup J$. Denote by $Y$ the matrix of unknown values on $\mathcal D$
for all $m$ columns. Identify a tame generator with its prime label.
If $\mathsf{C}_\gamma$ is the matrix of the four local rows, define the matrix $\mathsf{B}$ with columns indexed by $I\sqcup\mathcal D$ as follows.
\[
 \mathsf{B}_{P,*}=\mathsf{C}_{P,*},\qquad
 \mathsf{B}_{J,*}=\operatorname{pr}_J-\mathcal L \mathsf{C}_\gamma .
\]
Here $\operatorname{pr}_J$ extracts the two coordinates indexed by $J$. Set
$D_*=\operatorname{diag}((u_p(\epsilon_p))_{p\in P},1,1)$.
The normalization conditions give
\[
 Y=D_*(\mathsf{B}_{\mathcal D,I}+\mathsf{B}_{\mathcal D,\mathcal D}Y),\qquad \mathsf{F}=\mathsf{C}_{I,I}+\mathsf{C}_{I,\mathcal D}Y.
\]
The calculation in Section~\ref{sec:matrix} shows that the entries of
$\mathsf{C}_{I,*}$ and $\mathsf{B}_{\mathcal D,*}$ vanish modulo $\tht$. Hence in $\Rr$
\begin{equation}\label{eq:series}
 \mathsf{F}=\mathsf{C}_{I,I}+\mathsf{C}_{I,\mathcal D}\sum_{a=0}^{L-2}(D_* \mathsf{B}_{\mathcal D,\mathcal D})^a D_* \mathsf{B}_{\mathcal D,I}.
\end{equation}

\begin{lemma}\label{lem:weight}
For every word $\mathfrak w$ and generator $x$, the coefficient
$(\mathsf{C}_{\mathfrak w,x})_A$ belongs to $\tht^{|A|}\Rr$. For the rows $\mathsf{C}_{I,*}$
and $\mathsf{B}_{\mathcal D,*}$ its valuation is at least $\max(1,|A|)$.
If $x,y,z\in U$ are distinct and $z\in P$, then
\begin{equation}\label{eq:firstterm}
 \tht^{-1}(\mathsf{C}_{y,x})_{\{z\}}\bmod\tht = T(z,x,y).
\end{equation}
\end{lemma}
\begin{proof}
For any fixed group element $g$ the character \eqref{eq:rho} has the
form
\[
 \rho_0(g)\prod_{p\in P}\zeta^{2\epsilon_p\chi_p(g)}
\]
with $\rho_0$ independent of $\epsilon$. Each factor is constant
modulo $\tht$, so the coefficient of $\epsilon_p$ is divisible by
$\tht$. The resulting bound is stable under sums and products since
$|A\mathbin{\triangle}A'|\le |A|+|A'|$.
For finite words the cocycle identity expresses evaluation
as a sum of signed character values on subwords. Continuity extends the bound to all words since there are finitely many sign vectors and the target ring is finite.
The bound is preserved by fixed linear combinations of the local
rows. The extra factor of $\tht$ in the constant terms follows
from the vanishing modulo $\tht$ above.

Work next in $R_2=\f[\tht]/(\tht^2)$. The column for $\tau_x$ reduces to $\chi_x$ modulo $\tht$. In the next coefficient, the term
linear in $\epsilon_z$ is a cochain $h$ with
$\partial h=-\chi_z\smile\chi_x$, zero on the chosen free generators.
Take the supported $h_{zx}$ from \eqref{eq:cochain}. It can be normalized
to vanish on all these generators by subtracting a combination of
$\chi_z,\chi_x,\chi_\zeta,\chi_\lambda$. Indeed its other tame inertia
values are zero. This change has value zero at $\phi_y$. The pullback of
the normalized cochain and $h$ differ by a character zero on all free
generators. This proves \eqref{eq:firstterm}, even though the full
column with arbitrary generator values need not descend.
\end{proof}

\begin{proposition}\label{prop:top}
Let $1\le k\le L$. If $(\mathsf{F}_{ij})_A$ is nonzero modulo $\tht^{k+1}$, then $|A|\le2k-1$.
For $|A|=2k-1$ the coefficient $\tht^{-k}(\mathsf{F}_{ij})_A\bmod\tht$ is
\begin{equation}\label{eq:path}
  \sum \ \prod_{\nu=1}^{k}T(z_\nu,x_{\nu-1},x_\nu),
   \qquad x_0=\pi_j,\quad x_k=\pi_i.
\end{equation}
The sum runs over orderings of $A$ into the $k$ labels
$z_1,\ldots,z_k$ and the $k-1$ intermediate labels $x_1,\ldots,x_{k-1}$.
At $k=1$ set $T(z,\pi_i,\pi_i)=0$.
\end{proposition}
\begin{proof}
For $k=1$ the diagonal vanishes modulo $\tht^2$ by
\eqref{eq:comparison} and alternation of $B_1^+$. In all other cases
a term with $\ell$ evaluation factors from $\mathsf{C}$ and $\mathsf{B}$ in
\eqref{eq:series} has $\ell-1$ intervening diagonal factors.
If the chosen evaluation coefficients have valuations
$v_1,\ldots,v_\ell$, their supports have total size at most
$\sum v_\nu$, and $v_\nu\ge1$. Each diagonal factor introduces at
most one variable. For survival modulo $\tht^{k+1}$ we must have
$\sum v_\nu\le k$. The total support is at most
$k+\ell-1\le2k-1$.

Equality requires $\ell=k$, every evaluation coefficient to have
valuation one and support one, and each intervening index to be an
auxiliary prime. All labels must be distinct. Thus neither index at $\lambda$ contributes. The nonconstant part of the diagonal
factor at $p$ reduces to $\epsilon_p$. Lemma~\ref{lem:weight} gives
each of the remaining factors. Adjacent vertices are distinct, since
the intermediate labels are distinct and lie in $P$. This proves
\eqref{eq:path}.
\end{proof}

To isolate the contributions in \eqref{eq:path}, we partition $P$
into disjoint blocks. Set $M_0=3^n-1$, $M_1=3^{n-1}-1$ and $d=d_0$
as in \eqref{eq:d}. The table specifies the blocks for each entry.
Use distinct labels in every copy and prescribe $T=1$ on the
listed triples. In the table $i,j$ stand for $\pi_i,\pi_j$.
\begin{center}
\begin{tabular}{@{}clllc@{}}
\toprule
Length & Entry & Labels & Ordered triples & Copies per entry\\
\midrule
$1$ & $i<j$ & $r$ & $(r,j,i)$ & $2$\\
$2$ & $i\le j$ & $r,s,b$ & $(r,j,b),(s,b,i)$ & $M_0$\\
$3$ & $i<j$ & $r,s,t,b,b'$ & $(r,j,b),(s,b,b'),(t,b',i)$ & $M_1$\\
\bottomrule
\end{tabular}
\end{center}
Extend by alternation and set all remaining triples to zero. The
number of labels is $3M_0\binom{m+1}2+(2+5M_1)\binom m2=d_0$.
Lemma~\ref{lem:prescribe} realizes these data under \eqref{eq:fixed}.

\begin{lemma}\label{lem:blocks}
Every nonzero summand in \eqref{eq:path} uses all the labels of a
single block of length $k$. Its full support has coefficient $1$
in the indicated off-diagonal entry and $(-1)^k$ in the transpose.
For an even diagonal block the coefficient is $2$. The same statements
hold for blocks of arbitrary length constructed as in
Appendix~\ref{sec:growing}.
\end{lemma}
\begin{proof}
For $k=1$ the triple must contain two base primes. For $k\ge2$,
successive triples share an auxiliary label, so the entire path
lies in one block. Each triple used has at least two auxiliary labels. Two distinct
steps in \eqref{eq:path} share at most one auxiliary label, their
common vertex if adjacent. Thus no triple can occur twice.
Within a block, adjacency through auxiliary labels gives a chain,
and only its ends meet $I$.
Thus the path traverses the chain in one of two directions, with
each intermediate vertex forced by the intersection of its adjacent
triples. The indicated direction contributes $1$. Reversal interchanges
two arguments of every triple and contributes $(-1)^k$. On the
diagonal $k$ is even, so the contributions add to $2$.
\end{proof}

Appendix~\ref{sec:arithmetic} computes a diagonal example with three
auxiliary primes.

\subsection{A signed count for prescribed groups}
The characteristic of $\Rr$ is $3^{n+1}$. To handle carries in
\eqref{eq:series} we separate the two additive projections.
Using $R=\Z_3\oplus\tht\Z_3$ and $\tht^2=-3$, write uniquely
\begin{equation}\label{eq:OD}
   \mathsf{F}_{ij}=\tht O_{ij}+\tht^2 D_{ij}\pmod{\tht^{2n+1}},\qquad
   O_{ij},D_{ij}\in\Z/3^n\Z .
\end{equation}
Only $O_{ij}$ for $i<j$ and $D_{ij}$ for $i\le j$ will be prescribed.
Let $\Phi(\epsilon)$ denote the tuple of these $m^2$ coordinates.

\begin{proposition}\label{thm:signed}
With the primes chosen using Section~\ref{sub:blocks}, for every
$q\in\calP$ and every $b\in(\Z/3^n\Z)^{m^2}$,
\begin{equation}\label{eq:signed}
       \sum_{\epsilon:\ \Phi(\epsilon)=b}
                   \prod_{p\in P}\epsilon_p\equiv1\pmod3 .
\end{equation}
In particular $\Phi$ is surjective. The assertion is uniform over
the word choices and local normalizations allowed above, fixed
independently of the signs.
\end{proposition}

To prove the proposition, fix a coordinate $G$ of $\Phi$ and write
$G=\sum_A g_A\epsilon_A$ over $\Z/3^n\Z$. If
$v_3(g_A)=v<n$, Proposition~\ref{prop:top} implies
\begin{equation}\label{eq:cost}
 |A|\le
 \begin{cases}
   4v+3& (G=D_{ij}),\\
   4v+1& (G=O_{ij}).
 \end{cases}
\end{equation}
Indeed the corresponding summand in the coefficient of $\mathsf{F}_{ij}$
has $\tht$-valuation $2v+2$ or $2v+1$, respectively. The two parts
have different valuation parity, so the valuation of the whole
coefficient is at most that of the indicated summand. At equality in \eqref{eq:cost} this summand
must be the leading term. A smaller valuation $k'$ from the other
parity would force $|A|\le 2k'-1$ by Proposition~\ref{prop:top}.
Thus \eqref{eq:path} applies in either case of equality.

For a target $b_G$, regard the indicator as a function taking values
in $\f$. In the sign algebra $\f[\epsilon_p:p\in P]/(\epsilon_p^2-1)$
we have
\begin{equation}\label{eq:generate}
  \ind_{G=b_G}
   =[Z^{M_0}](1+Z)^{-b_G-1}\prod_{A\subseteq P}(1+Z)^{g_A\epsilon_A},
                 \qquad M_0=3^n-1 .
\end{equation}
Work modulo $Z^{3^n}$ with any integer representatives of the exponents. Since $(1+Z)^{3^n}=1$ in this quotient, the total exponent reduces
to the interval $[0,3^n-1]$. The coefficient of $Z^{M_0}$ is one
exactly when the reduced exponent is $M_0$, that is, when $G=b_G$.
The identity holds in the algebra of functions on the sign vectors.

If $v_3(g_A)=v$, every positive exponent of $Z$ in the corresponding
factor is a multiple of $3^v$, since $(1+Z)^{3^v}=1+Z^{3^v}$.
Its coefficient is a function of $\epsilon_A$ alone, hence has
degree at most $|A|$ in the signs. In particular
\begin{equation}\label{eq:least}
      [Z^{3^v}](1+Z)^{g_A\epsilon_A}
                =(g_A/3^v\bmod3)\epsilon_A .
\end{equation}

\begin{lemma}\label{lem:cost}
For $G=D_{ij}$ the indicator has degree at most $3M_0$ in
the signs. Equality requires $M_0$ disjoint triples with $v=0$,
each contributing $Z^1$. For $G=O_{ij}$ the bound is $2+5M_1$.
Equality requires two singletons with $v=0$ contributing $Z^1$ and
$M_1$ sets of size five with $v=1$ contributing $Z^3$, all disjoint.
\end{lemma}
\begin{proof}
For $D$, \eqref{eq:cost} gives $|A|\le4v+3\le3\cdot3^v$,
with strict inequality in the second bound for $v\ge1$. Thus the
degree in the signs is at most three times the degree in $Z$.
Equality requires a triple for each power of $Z$, with no overlap
because $\epsilon_p^2=1$.

For $O$, let $h$ be the total degree in $Z$ contributed by factors
with $v=0$ and by $(1+Z)^{-b_G-1}$. They contribute at most $h$ signs.
Every other exponent is divisible by three, so
$h\equiv M_0\equiv2\bmod3$ and $h\ge2$. For $v\ge1$,
$|A|\le4v+1\le(5/3)3^v$, with equality in the latter inequality
only at $v=1$. Hence
\[
 \deg\le h+\frac53(M_0-h)\le 2+\frac53(M_0-2)=2+5M_1.
\]
Equality forces $h=2$ and the indicated disjoint supports, including
when $n=1$ and $M_1=0$.
\end{proof}

\begin{proof}[Proof of Proposition~\ref{thm:signed}]
Multiply the coordinate indicators \eqref{eq:generate}. The sum of
their degree bounds is exactly $d$. To contribute to the full
monomial $\epsilon_P$, equality must hold in every bound, with no
overlap between any two chosen supports.

By \eqref{eq:cost} and Lemma~\ref{lem:blocks}, the two singleton
terms of $O_{ij}$ with unit coefficients come from the blocks of
length one and have residue $1$. Its terms on five labels of valuation
one come from the $M_1$ blocks of length three. Division by $3$ gives
residue $-1$ since $\tht^3=-3\tht$. For $D_{ij}$ the unit coefficients
on triples come from the $M_0$ blocks of length two. Their residues
are $1$ off the diagonal and $2$ on it. Lemma~\ref{lem:cost} forces
every one of these terms. Each support occurs in a separate factor
of \eqref{eq:generate}, so this selection occurs exactly once.
By \eqref{eq:least} the coefficient is
\[
              (-1)^{M_1\binom m2}2^{M_0m}=1\quad\text{in }\f
\]
since $M_1,M_0$ are even. On the other hand the coefficient is
$2^{-d}\sum_{\Phi(\epsilon)=b}\epsilon_P$. The integer $d$ is even as
well, proving \eqref{eq:signed}.
\end{proof}

For example, when $n=2$ the degree bounds are $24$ for $D$ and
$12$ for $O$. In the first case eight disjoint triples attain the
bound. A term of order four on seven signs costs at least three
powers of $Z$, whereas equality would require nine signs for that
cost. Thus it contributes nothing to the signed count in $\f$
for targets modulo nine.

\begin{proposition}\label{prop:signbasis}
For a matrix $Y$ with entries in $\tht\Rr$, let $\Phi(Y)$ denote
the projections in \eqref{eq:OD} used to define $\Phi$.
For the primes in Proposition~\ref{thm:signed} and any
$T\in\operatorname{GL}_m(\Rr)$ fixed independently of the signs,
\[
 \sum_{\epsilon:\,\Phi(T^t\mathsf F T)=b}\epsilon_P=1
 \quad\text{in }\f
\]
for every $b$ and every $q\in\calP$.
\end{proposition}
\begin{proof}
The support bound in Proposition~\ref{prop:top} is preserved by
congruence. On a support of size $2k-1$, the coefficient at order $k$
is transformed by congruence with $T\bmod\tht$, since all lower
coefficients on that support vanish. Thus Lemma~\ref{lem:cost} still
applies. To attain full support, every block must be used once.
The three kinds of blocks in Section~\ref{sub:blocks} are assigned
separately to the singleton terms of $O$, the triple terms of $D$,
and the terms of $O$ on five labels, respectively.

For any one kind, let $b'$ be the number of positions and $h$ the
number of copies per position, so $h=2,M_0,M_1$, respectively.
Let $A_{ji}$ be the coefficient from \eqref{eq:least} for a block
at position $i$ assigned to position $j$ after congruence.
By Lemma~\ref{lem:blocks}, $A$ is invertible. Indeed the coefficient
matrices before congruence form a basis of alternating matrices for
lengths one and three, and of symmetric matrices for length two.
The factors $-1$ at length three and $2$ on the even diagonal
are units. Omit any kind with $h=0$ or $b'=0$.

Each labelled copy is assigned to just one position and each
position must receive $h$ copies. Hence this kind contributes
\[
 [X_1^h\cdots X_{b'}^h]\,
       \prod_{i=1}^{b'}\left(\sum_{j=1}^{b'}A_{ji}X_j\right)^h .
\]
This coefficient is one. Indeed $h+1$ is a power of three, so
linear substitutions act on $\f[X_1,\ldots,X_{b'}]/(X_j^{h+1}:1\le j\le b')$.
Permutations and shears fix the top monomial, and diagonal scalings
fix it since $h$ is even. These generate the full linear group.
Multiplying the three contributions and using $2^d=1$ in $\f$
proves the assertion.
\end{proof}

We first apply the signed count when every class survives to
level $L$.

\begin{proposition}\label{thm:last}
For each $q\in\calP$ and each $S_0\in\Sym_m(\f)$, the set of signs
satisfying
\begin{equation}\label{eq:allforms}
       B_1=\cdots=B_{L-1}=0,\qquad \eta_L^{-1}B_L=S_0
\end{equation}
has signed count $1$ modulo $3$ with the weight in \eqref{eq:signed}.
If $S_0$ is nonsingular, every such twist has rank zero and
$\Sha_c\simeq(\Z/3^n\Z)^{2m}$.
\end{proposition}
\begin{proof}
In Proposition~\ref{thm:signed} take
\begin{equation}\label{eq:targets}
 O_{ij}=0\ (i<j),\qquad
 D_{ij}=(-3)^{n-1}(S_0)_{ij}\ (i\le j)\pmod{3^n}.
\end{equation}
Suppose $\mathsf{F}\equiv0\bmod\tht^k$, initially true for $k=1$. Then
$V_k=V$ by \eqref{eq:kernels}, and $\tht^{-k}\mathsf{F}\bmod\tht$ represents
the transpose of $\beta_k^+$ by \eqref{eq:comparison}. Its strict
upper triangle and, for even $k$, its diagonal determine the entire
form. By \eqref{eq:targets} these entries vanish for $k<L$, giving
the next congruence. At $k=L$ they give $S_0$ since
$\tht^{2n}=\tht^2(-3)^{n-1}$. Conversely \eqref{eq:allforms} gives
the same congruences successively by \eqref{eq:comparison}. This
proves equivalence with \eqref{eq:targets}. Proposition~\ref{thm:signed}
gives the count, and Lemma~\ref{lem:tower} gives the group when
$S_0$ is nonsingular.
\end{proof}

\begin{proof}[Proof of Theorem~\ref{thm:main}]
Choose the primes as in Section~\ref{sub:blocks}. The density
follows from Lemma~\ref{lem:prescribe}. For each odd $t$ pair
consecutive indices of length $t$. Prescribe the entries above the
diagonal by $\mathsf F_{ij}=\tht^t$ for such a pair $i<j$ and
$\mathsf F_{ij}=0$ otherwise. On the diagonal prescribe
\begin{equation}\label{eq:mixed}
 D_{ii}=
 \begin{cases}
  (-3)^{n_i-1}&\text{if }\ell_i=2n_i,\\
  0&\text{if }\ell_i\text{ is odd}
 \end{cases}
 \pmod{3^n}.
\end{equation}
These conditions specify $\Phi$ and hence have a solution by
Proposition~\ref{thm:signed}.

We prove by induction on $k$ that
\[
 V_k^+=\langle b_j:\ell_j\ge k\rangle,\qquad
 \mathsf F_{ij}\equiv0\bmod\tht^k\quad
          \text{for all }i\text{ if }\ell_j\ge k .
\]
For $k=1$ use Proposition~\ref{prop:first} and \eqref{eq:F}.
On the surviving indices, $\tht^{-k}\mathsf F\bmod\tht$
represents the transpose of $\beta_k^+$ by \eqref{eq:comparison}.
At even $k$ the matrix is diagonal with entries $\ind_{\ell_j=k}$
by \eqref{eq:mixed} and symmetry. At odd $k$ it is alternating,
with one nonsingular block of size two for each pair of length
$k$ and all other entries zero. In both cases the radical is
$\langle b_j:\ell_j>k\rangle$. For such a column $j$, the remaining
rows have $\ell_i<k<\ell_j$, so $i<j$ and $\mathsf F_{ij}=0$ by construction.
This proves the next column congruence. Since $V_{L+1}^+=0$ and
$\rk B_k^+=\#\{i:\ell_i=k\}$, the rank is zero and \eqref{eq:decomp}
gives the required module.
\end{proof}

Let $s_m$ be the number of nonsingular symmetric matrices of size
$m$ over $\f$, with $s_0=1$. When $n=2$, Proposition~\ref{thm:last}
gives $s_m$ disjoint nonempty sets of signs for each $q$ with
rank zero and $\Sha_c\simeq(\Z/9\Z)^{2m}$. Their combined
proportion is at least $s_m/2^{d_0}$, where $d_0=18m^2+6m$.
For example, $s_2=27-1-2\cdot4=18$, since the nonzero singular
matrices are the two nonzero multiples of $vv^t$ for each of
the four lines $\langle v\rangle$. Thus at least $18$ of the
$2^{84}$ choices give $(\Z/9\Z)^4$.

For fixed $I,P$ the conductor norm equals $C_{I,P}(\Nm q)^2$.
The local class at $\lambda$ is fixed, and the conductor exponent
at each tame bad prime is two since inertia has no invariants and
wild inertia acts trivially. Distinct pairs give distinct cube
classes by valuations, hence distinct $K$-isomorphism classes by
the model $Y^2=x^3+c^2/4$. Lemma~\ref{lem:prescribe} and
Theorem~\ref{thm:main} now give $\gg_{I,P}\sqrt X/\log X$ classes
of each prescribed type up to conductor norm $X$.

\subsection{The reciprocal twist and the number of auxiliary primes}
To control the second twist we specify the functional $\ell$
in \eqref{eq:recipmain} along with the first twist.

\begin{corollary}\label{cor:jointtarget}
With $d_0+2m$ auxiliary primes one can prescribe $w$ simultaneously
with any target in Proposition~\ref{thm:signed}, for each allowed $q$.
In particular one can realize every group in Theorem~\ref{thm:main}
while imposing either $w=0$ or a specified nonzero $w$.
\end{corollary}
\begin{proof}
Use two additional labels per $i$ with
$h_{\pi_i,\tht}(\Frob_p)=1$ and all other new evaluations zero.
Make all the old evaluations of this kind zero and all prime triples
involving a new label zero. Lemma~\ref{lem:prescribe} realizes these
conditions. By \eqref{eq:variation} the two new signs for $i$ add to
an arbitrary prescribed residue after translation. Fix all the new
signs. For any support $A$ of the old labels, its new coefficient
is a signed sum of coefficients on $A\cup B$ with $B$ a subset of
the added labels. If $|A|=2k-1$, each $B\ne\varnothing$ gives zero
modulo $\tht^{k+1}$ by Proposition~\ref{prop:top}. Hence every leading
coefficient used in the signed count is unchanged. The same proof
applies to the remaining $d_0$ signs.
\end{proof}

\begin{theorem}\label{thm:pair}
Assume \eqref{eq:basic}--\eqref{eq:param}. Suppose that both curves
have rank zero, $\Sha^+$ is finite and $\Sha^-\simeq(\Z/3\Z)^{2m}$.
Then either $\Sha^+\simeq \Sha^-$ or, for some $n\ge2$,
\begin{equation}\label{eq:twofull}
 \Sha^+\simeq(\Z/3\Z)^{2m-2}\oplus(\Z/3^n\Z)^2,\qquad
 \Sha^-\simeq(\Z/3\Z)^{2m}.
\end{equation}
Both alternatives occur. For each $m\ge1$ and $n\ge2$ one can
choose $I,P$ with $d=d_0+1$ so that for every $q\in\calP$ some
$\epsilon$ gives rank zero on both curves, \eqref{eq:twofull} and
\begin{equation}\label{eq:pairclass}
 \A\simeq R_1^{d}\oplus R_2\oplus R_3^{m-1}
\end{equation}
as an $R$-module.
\end{theorem}
\begin{proof}
Proposition~\ref{prop:first} and rank zero give $m$ cyclic $R$-summands for the
minus curve. Since $3$ kills them and their lengths sum to $2m$, each
has length two. Thus $M=0$ and $\beta_2^-$ is nonsingular.
By \eqref{eq:recipmain} the radical of $A=\beta_2^+$ has dimension
at most one. The plus curve has no summands of length one.
If $A$ is nonsingular all lengths are two. Otherwise exactly one
summand has length greater than two. It has even length by
Lemma~\ref{lem:tower}, since an alternating form has even rank.
Thus in \eqref{eq:twofull} the plus $R$-module must be
$R_2^{m-1}\oplus R_{2n}$. The case of two elementary groups
is realized by Corollary~\ref{cor:jointtarget} with $w=0$ and the
list $n_1=\cdots=n_m=1$ in \eqref{eq:result}, since the two second forms then coincide.

When $M=0$ and $\rad A$ is a line $D$, the form $A+2\ell\otimes\ell$
is nonsingular precisely when $\ell|_D\ne0$.
Indeed testing a kernel vector against $D$ then puts it in
$\ker\ell$, hence in $D\cap\ker\ell=0$. In the opposite case $D$
remains in the radical. If $C=0$ and $\ell|_D\ne0$, then
$\ker\ell$ is a complement to $D$. Consequently
$d_3=m-1$ and the restriction of $A$ to $\ker\ell\times V$ has
rank $m-1$. Proposition~\ref{S:fourth} gives $d_4=0$, proving
\eqref{eq:pairclass} by \eqref{eq:classmain}.

For the construction take $C=0$ and put
$h_{\pi_i,\tht}(\Frob_p)=0$ on the blocks of
Section~\ref{sub:blocks}. Add one new auxiliary label $p_*$ with
$h_{\pi_m,\tht}(\Frob_{p_*})=1$, all the other new coordinates zero
and all prime triples through $p_*$ zero. These prescriptions are
available by Lemma~\ref{lem:prescribe}. For every allowed $q$ the two
choices of $\epsilon_{p_*}$ give distinct values of $w_m$ by
\eqref{eq:variation}. Fix a choice for which $w_m\ne0$. The other
signs no longer affect $w$. The specialization argument of
Corollary~\ref{cor:jointtarget} leaves the signed count on the
original labels unchanged. Use the prescriptions in the proof of
Theorem~\ref{thm:main} with $(n_1,\ldots,n_m)=(1,\ldots,1,n)$. The resulting plus curve has the prescribed type,
$M=0$ and $A=\operatorname{diag}(1,\ldots,1,0)$ in the fixed basis.
Now $D=\langle b_m\rangle$ and $\ell(b_m)=w_m\ne0$, so the minus
curve has zero rank and $\Sha^-\simeq R_2^m$ by Lemma~\ref{lem:tower}.
\end{proof}

For $m=2$ the hypothesis $\Sha^-\simeq(\Z/3\Z)^4$ thus rules out
$\Sha^+\simeq(\Z/9\Z)^4$, but allows
$\Sha^+\simeq(\Z/3\Z)^2\oplus(\Z/3^n\Z)^2$ for every $n\ge2$.

Requiring only a nonzero determinant for the last pairing saves
$3^nm^2$ auxiliary primes in Theorem~\ref{thm:main}.

\begin{proposition}\label{prop:short}
Put $a=3^{n-1}$ and
\begin{equation}\label{eq:short}
 d_{\rm red} = 3(a-1)\binom{m+1}{2}+3am+(5a-3)\binom m2 .
\end{equation}
For $m,n\ge1$ one can realize every module in
Theorem~\ref{thm:main} with the same $d_{\rm red}$ auxiliary primes
for every $q\in\calP$. The prime density is $3^{-m-d_{\rm red}-2}$.
For $n\ge2$ the unequal pair and class group in
Theorem~\ref{thm:pair} can be realized with $d=d_{\rm red}+1$.
\end{proposition}
\begin{proof}
Use the blocks of lengths one and three from Section~\ref{sub:blocks}.
For length two take $a-1$ copies per upper triangular position and
$a$ additional copies per diagonal position. For a subset
$H\subseteq\{1,\ldots,m\}$, fix arbitrarily the signs on the
additional copies for $i\notin H$. Write $P'$ for the unfixed labels.
As in Corollary~\ref{cor:jointtarget}, specializing the other labels
preserves all leading coefficients on $P'$.

Prescribe arbitrary $O_{ij}$ modulo $3^n$ and $D_{ij}$ modulo $a$
in the usual positions. Denote the indicator of these conditions by
$J$. Let $B_H$ be the symmetric matrix on $H$ whose upper triangle
is given by the digits
\[
 b_{ij}=[Z^a](1+Z)^{D_{ij}}\in\f,\qquad i,j\in H,\quad i\le j.
\]
Indeed $(1+Z)^{3^v}=1+Z^{3^v}$ in characteristic three, so this
extracts the coefficient of $a$ in the ternary expansion.
The same degree estimate as for $D$ in Lemma~\ref{lem:cost}
bounds the degree of $b_{ij}$ in the signs by $3a$.
Equality requires $a$ disjoint unit triples, each contributing $Z$.

We show that $[\epsilon_{P'}]J\det B_H\ne0$, with the empty
determinant equal to one. The degree
bound for each $D$ indicator in $J$ is $3(a-1)$, by using
\eqref{eq:generate} at precision $a$. For $a=1$ this indicator
is constant. Together with the $O$ bounds and $3a|H|$ for the
determinant, the sum of bounds equals $|P'|$. Thus all must be
attained with disjoint supports. The off-diagonal triples are
exhausted by $J$, so only the identity permutation contributes
to the determinant. For each $i\in H$ we choose $a-1$ of the
$2a-1$ diagonal triples for $J$, leaving $a$ for $b_{ii}$.
All choices give the same nonzero product of coefficients, and
\[
 \binom{2a-1}{a-1}=[Z^{a-1}](1+Z)^a(1+Z)^{a-1}=1\quad\text{in }\f.
\]
Every other assignment is forced as in Proposition~\ref{thm:signed}.
This proves the claim and gives signs satisfying $J=1$ and
$\det B_H\ne0$.

For the desired ordered lengths $\ell_i$, take $H=\{i:\ell_i=2n\}$.
Use the prescriptions in the proof of Theorem~\ref{thm:main} at the
precisions in $J$. The induction through order $2n-1$ is unchanged,
since these tests determine the strict upper triangle modulo
$\tht^{2n}$ and the even diagonal below order $2n$. The last
surviving space has basis $(b_i)_{i\in H}$, and its normalized
last form is $(-1)^{n-1}B_H$ by \eqref{eq:OD}. This gives the
required lengths. Lemma~\ref{lem:prescribe} gives the density.
For the unequal pair, take $H=\{m\}$ and lengths
$2,\ldots,2,2n$. Choose $C=0$ and one extra label as in the
proof of Theorem~\ref{thm:pair}. Fix its sign to make $w_m\ne0$.
Since $n\ge2$, the prescribed second form is unchanged and the
same argument gives both the minus group and the class group.
\end{proof}

\begin{corollary}\label{cor:shortline}
For $m=1$, $N\ge2$ and any $d\ge 2\cdot3^N-2$ one can choose
$I,P$ with $|P|=d$ so that for each $q\in\calP$ there exists
$w(q)\in\f^\times$, independent of $t$, for which varying the
signs realizes all pairs
\[
  (\Sha^+,\Sha^-)\simeq (R_{2t},R_2),\qquad 1\le t\le N,
\]
with both curves of rank zero. In each case
$\A\simeq R_1^d\oplus R_2$.
\end{corollary}
\begin{proof}
Take $n=N$, so $d_{\rm red}=2\cdot3^N-3$. Use the extra label
for $w$ as above, and if necessary add further labels with
all new triples and all new coefficients of $w$ zero.
Fix the signs on these further labels and choose the sign
on the extra label once for each $q$ so that $w\ne0$.
The argument of Proposition~\ref{prop:short} still applies.
For $t=N$ take $H=\{1\}$ and $D_{11}=0\bmod 3^{N-1}$.
For $t<N$ take $H=\varnothing$ and prescribe modulo $3^{N-1}$
the value $D_{11}=2$ for $t=1$ and $D_{11}=(-3)^{t-1}$
for $2\le t<N$. Thus the first nonzero plus pairing occurs
at level $2t$. The entries of $(\beta_2^+,\beta_2^-)$ are
$(2,1)$ for $t=1$ and $(0,2)$ otherwise by \eqref{eq:recipmain}. Apply Lemma~\ref{lem:tower}
and \eqref{eq:classmain}, using $M=0$ and $w\ne0$.
\end{proof}

\subsection{Variation of the class group}
Even with both twist groups fixed, $d_4$ can vary. We allow the
first pairing to have positive rank and put $s=\dim W$,
so $m-s$ is even. Recall that $d_i$ counts the cyclic $R$-summands
of $\A$ of length at least $i$.

\begin{theorem}\label{thm:grid}
Assume \eqref{eq:basic}--\eqref{eq:param}. Suppose both twists have
rank zero, $\Sha^+$ is finite, $3\Sha^-=0$ and $3\Sha^+\ne0$.
Then $s\ge1$ and, for some $t\ge2$,
\begin{equation}\label{eq:gridtypes}
 \Sha^+\simeq R_1^{m-s}\oplus R_2^{s-1}\oplus R_{2t},
 \qquad \Sha^-\simeq R_1^{m-s}\oplus R_2^s .
\end{equation}
Moreover,
\begin{equation}\label{eq:gridrange}
 (d_1,d_2,d_3)=(m+d,m,s-1),\qquad
 0\le d_4\le \lfloor(s-1)/2\rfloor .
\end{equation}

Conversely, fix $m\ge1$ and $n\ge2$. One can choose $I,P$ as in
\eqref{eq:fixed} with $d=d_0+1$ so that, for every $q\in\calP$,
all triples
\[
 1\le s\le m,\quad s\equiv m\pmod2,\qquad
 2\le t\le n,\qquad 0\le j\le \lfloor(s-1)/2\rfloor
\]
occur for distinct extensions of the same relative discriminant,
by varying only the signs. Both ranks are zero, \eqref{eq:gridtypes}
holds and $d_4=j$. In particular, when $j=0$,
\begin{equation}\label{eq:gridclass}
 \A\simeq R_1^d\oplus R_2^{m-s+1}\oplus R_3^{s-1}.
\end{equation}
\end{theorem}

\begin{proof}
By Lemma~\ref{lem:tower} the two groups have $m-s$ summands of
length one and $s$ of length at least two. Here $\Sha^-$ is finite
by finiteness of the $3$-Selmer group. The assumption $3\Sha^-=0$
makes $\beta_2^-$ nonsingular on $W$, whereas $A=\beta_2^+$ is
singular there. By \eqref{eq:recipmain}, $D=\rad A$ is a line and
$\ell|_D\ne0$. Thus exactly one plus summand has length greater than
two, necessarily even by alternation at odd levels. This proves
\eqref{eq:gridtypes}. We have $W=W_0\oplus D$, so $A|_{W_0}$ is
nonsingular and $d_3=\dim W_0=s-1$ by \eqref{eq:classmain}.

By Proposition~\ref{S:fourth}, $d_4$ is the dimension of the left
kernel $H$ of $(A-C)|_{W_0\times W}$. For $x,y\in H$ we have
\[
 A(x,y)=C(x,y)=-C(y,x)=-A(y,x)=-A(x,y).
\]
Thus $H$ is totally isotropic for $A|_{W_0}$. Since this form is
nonsingular, $2\dim H\le\dim W_0$, proving \eqref{eq:gridrange}.

For the converse, use the blocks of Section~\ref{sub:blocks}, taking
the base labels first. Arrange that $C$ has the block
$\left(\begin{smallmatrix}0&1\\-1&0\end{smallmatrix}\right)$ on each
of the disjoint coordinate pairs
\[
 (m-2a,m-2a+1),\qquad 1\le a\le\lfloor(m-1)/2\rfloor ,
\]
with all other entries zero. Indeed for $i<k$ the supported cochains
give $C_{ik}=-h_{\pi_i,\zeta}(\Frob_{\pi_k})$ by
\eqref{S:C} and the pointwise product identity in the proof of
Lemma~\ref{lem:prescribe}. These evaluations can be prescribed
independently of all prime triples. Set
$h_{\pi_i,\tht}(\Frob_p)=0$ on all original auxiliary labels.
Add one label $p_*$ with $h_{\pi_m,\tht}(\Frob_{p_*})=1$, all other
new coordinates zero and all prime triples involving $p_*$ zero.
For each $q$ fix a sign at $p_*$ giving $w_m\ne0$ by
\eqref{eq:variation}. The vector $w$ is independent of the remaining
signs. As in the proof of Corollary~\ref{cor:jointtarget}, this
specialization preserves the surjectivity of Proposition~\ref{thm:signed}.

Fix $(s,t,j)$ and put $h=m-s$. Set the strict upper triangle of
$\mathsf F$ equal to zero except for
$\mathsf F_{2i-1,2i}=\tht$ for $1\le i\le h/2$. Prescribe
\[
 D_{kk}=0\ (k\le h),\qquad D_{kk}=\delta_k\ (h<k<m),
 \qquad D_{mm}=(-3)^{t-1}\pmod{3^n},
\]
where $\delta_k=1$ except that $\delta_{m-2a+1}=-1$ for $1\le a\le j$.
The first form is nonsingular on the first $h$ coordinates and has
radical $W=\langle b_{h+1},\ldots,b_m\rangle$. On $W$ the second
plus form has diagonal $(\delta_{h+1},\ldots,\delta_{m-1},0)$ and
all other entries zero. Indeed the surviving columns vanish in the
first $h$ rows by the upper triangular prescriptions. Thereafter
only the last column survives, and its first nonzero pairing occurs
at level $2t$ by \eqref{eq:OD} and \eqref{eq:comparison}, as in the
proof of Theorem~\ref{thm:main}. Since $\ell(b_m)\ne0$ the second
minus form is nonsingular. Lemma~\ref{lem:tower} proves the rank and
group assertions.

The last row and column of $(A-C)|_{W\times W}$ vanish. Projection
along $b_m$ identifies $W_0$ with the coordinates $h+1,\ldots,m-1$.
On these coordinates there are $\lfloor(s-1)/2\rfloor$ complete
blocks of $C$ and at most one unpaired coordinate. On a pair $(k,k+1)$
the determinant of $A-C$ is $\delta_k\delta_{k+1}+1$. The first $j$
pairs in the displayed order have rank one and every other pair has
rank two. An unpaired coordinate contributes full rank. Thus $\dim H=j$.
For $j=0$, successive differences of the $d_i$ give \eqref{eq:gridclass}.

The discriminant is independent of the signs by \eqref{eq:discs}.
The two twist modules and $d_4$ recover $(s,t,j)$, so different
triples require different signs. If two choices gave the same
field, valuation one at $q$ would identify their generators on
the common Kummer line. The valuations at $P$ would then give the
same signs.
\end{proof}

For fixed $s,t$, the two twist modules and the $3$-rank of the
class group are constant, whereas $j$ can be read off from
\[
 |\A[9]|=3^{d_1+d_2+d_3+d_4}=3^{2m+d+s-1+j},
\]
since $9$ generates the ideal $(\omega^4)$ in the class group action.

\newpage
\section{Reciprocity at the third level}\label{sec:third}

The third pairings may have different domains by
\eqref{eq:recipmain}. Their sum on the common domain is the
restriction of a fixed alternating form. Write
$H_2=V_3^+\cap V_3^-$ as in the introduction and assume \eqref{eq:basic}--\eqref{eq:param}.
Put $d_*=\chi_{\tht}$ as in Section~\ref{sec:bridge}.
Choose cochains $\nu_i'$ supported on $\{\lambda,\pi_i\}$ with
$\partial\nu_i'=-d_*\smile b_i$ and set
\begin{equation}\label{eq:thirdC}
 C'_{ij}=\nu_i'(\phi_{\pi_j}).
\end{equation}
The construction of \eqref{eq:cochain} and the proof of
Lemma~\ref{H:alternating}, with $d_*$ in place of $\kappa=\chi_\zeta$,
give existence, independence of the supported choice and alternation.
Indeed $d_*$ vanishes locally at $I$ and the $b_i$ vanish at $\lambda$.
For the diagonal, $\phi_{\pi_i}$ is a Frobenius lift over the local
extension in \eqref{S:C}.

\begin{proposition}\label{prop:third}
For $x,y\in H_2$ one has
\begin{equation}\label{eq:third}
 \beta_3^+(x,y)+\beta_3^-(x,y)=x^t C'y.
\end{equation}
For any fixed even $L\ge2$ one can choose primes satisfying
\eqref{eq:fixed} with $C$ and $C'$ prescribed independently in
$\Alt_m(\f)$, while leaving the prime triples and the coordinates
$h_{\pi_i,\tht}(\Frob_p)$ for $p\in P$ free.
\end{proposition}

\begin{proof}
\emph{The conjugate action.}
Conjugation sends $\tht$ to $-\tht$. Since $\psi\equiv1\bmod\tht^2$,
we have $\psi-\bar\psi\in\tht^3R$. Expanding
$\psi(gh)-\bar\psi(gh)$ modulo $\tht^4$ shows that
$\delta=(\psi-\bar\psi)/\tht^3\bmod\tht$ is an additive character.
It is unramified outside $\lambda$, so it lies in
$\langle d_*,\kappa\rangle$ by Kummer theory.
Since $q\equiv7\bmod9\OO$, we have $q-\bar q\in\tht^4\OO$,
so $\delta(\Frob_q)=0$. Here $d_*(\Frob_q)=0$ and $\kappa(\Frob_q)=1$.
At the primary prime $v=1+3\zeta$ of norm seven we have
$(v-\bar v)/\tht^3=-1$ and $\rho_v(\tht)=2$, since $\zeta$
reduces to $2$ and $\tht$ to $5$ modulo $v$. Thus $\delta=d_*$.
Writing $\rho_\pm=\psi\zeta^{\pm2a}$ gives
\begin{equation}\label{eq:thirdchar}
 \rho_- -\overline{\rho_+}=(\psi-\bar\psi)\zeta^{-2a}
 \equiv\tht^3d_*\pmod{\tht^4}.
\end{equation}

\emph{The local conditions.}
For $x\in H_2$ both second forms vanish on $\{x\}\times W$.
Taking $y=x$ in \eqref{eq:recipmain} gives $2\ell(x)^2=0$,
so $x\in W_0$.
Choose a Selmer cocycle for $E^+$ at level three, subtracting
a multiple of the torsion cocycle so that its reduction is $b_x$.
Lift it to a global cocycle $f$ of level four supported on $\Sigma$
by Lemma~\ref{lem:lift}.
Modulo $\tht^3$, $\bar f$ is a minus cocycle. At each bad place away from three $d_*$ vanishes, so \eqref{eq:thirdchar}
holds there with right side zero. In particular the two torsion
cocycles satisfy
\[
 \overline{\kappa_T^+}+\kappa_T^-
  =(\rho_--\overline{\rho_+})/\tht\equiv0\bmod\tht^3 .
\]
Thus $\bar f\bmod\tht^3$ is locally Kummer at those places.

At $\lambda$ the local class of $f\bmod\tht^2$ is zero.
Indeed the lift $b_x+\tht H_x^+$ in \eqref{S:H} has this property,
since $b_x$ vanishes locally, $h_x$ is a local multiple of $a$
when $\ell(x)=0$, and $\tht a$ is a coboundary at level two.
By exactness the difference of two such lifts comes from
$H^1(K,E^+[\tht])$. Its preimage is Selmer, since inclusion of
torsion preserves the maps to $H^1(K_v,E^+)$ at every $v$.
By Proposition~\ref{prop:first} it is locally a multiple of $a$
at $\lambda$, and hence has zero image at level two there.

We may now write, on $G_\lambda$,
\[
 f=(\rho_+-1)u+\tht^2(Aa+B\alpha^+)\pmod{\tht^3}
\]
for $u\in R_3$ and $A,B\in\f$. In fact, after lifting and subtracting
the coboundary at level two, the remaining cocycle takes values in
$E^+[\tht]$ and is locally Kummer by the same preimage argument.
Conjugation carries the coboundary to $(\rho_--1)\bar u$ by
\eqref{eq:thirdchar}. Recall $\xi_0=\chi_Q+\chi_\zeta$. Its coordinates
at $\lambda$ are $(0,1,2,0)$ in \eqref{eq:planes}, so
$\alpha^++\xi_0=(0,1,1,2)=2\alpha^-$. Thus the local class of
$\bar f+\tht^2 B\xi_0\bmod\tht^3$ is represented by
$\tht^2(Aa+2B\alpha^-)$ and is Kummer for $E^-$.
At $I$ the correction is zero. At $P$ and $q$ we have $\xi_0=a$
by \eqref{eq:basic} and \eqref{eq:q}, so the correction is a
multiple of the coboundary
$(\rho_--1)\tht\equiv-\tht^2a\bmod\tht^3$.
The remaining finite places are unramified. This proves the minus
Selmer condition.

\emph{The lift to level four.}
Take $\tau$ as in \eqref{eq:taueval}, so $\partial\tau=a\smile\xi_0$,
and put $\nu'_x=\sum_i x_i\nu_i'$. A global lift for $E^-$ is
\begin{equation}\label{eq:thirdlift}
 f^-=\bar f+\tht^2 B\xi_0+\tht^3(B\tau+\nu'_x).
\end{equation}
All corrections are well defined in $R_4$ since $3\tht^2=0$ there.
Indeed, by \eqref{eq:thirdchar},
\[
 (1-\rho_-)\smile(\bar f+\tht^2 B\xi_0)-\partial\bar f
   =\tht^3(Ba\smile\xi_0-d_*\smile b_x)
   =\tht^3\partial(B\tau+\nu'_x).
\]
This is the cocycle identity for $f^-$.

\emph{Cancellation at the base primes.}
Put $f^+=f$ and let $g_i^\pm=\mu_i^\pm\kappa_T^\pm$ be the local
point lifts in \eqref{eq:corrected} for $k=3$. At $\pi_i$ one has
$a(\tau_{\pi_i})=1$ and $a(\phi_{\pi_i})=0$. Hence
\[
 \mu_i^\pm\equiv\pm x_i\pmod{\tht},\qquad
 \kappa_T^\pm(\phi_{\pi_i})
    =\frac{\psi(\phi_{\pi_i})-1}{\tht}\in\tht^3R_4 ,
\]
since $\kappa_T^\pm(\tau_{\pi_i})\equiv\pm1\bmod\tht$ and
\eqref{eq:basic} gives splitting through level four.
The remaining digit need not vanish. Divide in $R$ before reducing
and put $c_i^\circ=(\psi(\phi_{\pi_i})-1)/\tht^4\bmod\tht$.
Then
\[
 \tht^{-3} g_i^\pm(\phi_{\pi_i})\bmod\tht=\pm x_i c_i^\circ,
 \qquad (g_i^++g_i^-)(\phi_{\pi_i})=0\quad\text{in }R_4 .
\]
Since $f^\pm$ agree with $g_i^\pm$ locally modulo $\tht^3$,
both $f^\pm(\phi_{\pi_i})$ belong to $\tht^3R_4$.
On $\tht^3R_4$ conjugation acts by $-1$, and $\xi_0$ vanishes
at $I$. For $y\in H_2$ we obtain from \eqref{eq:corrected},
\eqref{eq:thirdlift} and \eqref{eq:taueval}
\[
 \beta_3^+(x,y)+\beta_3^-(x,y)
 =x^t C'y+B\sum_j y_j\Bigl(w_j+\sum_i M_{ij}\Bigr)
 =x^tC'y,
\]
since $My=0$ and $\ell(y)=0$.

Finally order the base primes first in Lemma~\ref{lem:prescribe}.
For $i<j$ the entries $C_{ij}$ and $C'_{ij}$ equal
$-h_{\pi_i,\zeta}(\Frob_{\pi_j})$ and
$-h_{\pi_i,\tht}(\Frob_{\pi_j})$, respectively, by the pointwise
product identity for the two characters. Hence the two alternating
forms can be prescribed as asserted.
\end{proof}

In Example~\ref{ex:column} we have $H_2=V$ and
$\pi-1=18\zeta^2=2\tht^4\zeta^2$. For $x=y=1$ the two values
$\tht^{-3}g_1^\pm(\phi_\pi)\bmod\tht$ are $2$ and $1$,
respectively. Here neither correction in \eqref{eq:corrected}
vanishes separately.

We use Proposition~\ref{prop:third} to construct pairs of twists
with summands of length three on both sides. By choosing $C$ and
$C'$ independently we can vary the rank of the sum of the third
pairings on $H_2$ while keeping the class group fixed. Only the last
column of $\mathsf F$ needs the full precision of the signed count.

For even $b$ let $J_b$ be the block diagonal matrix with $b/2$
blocks $J_2=\left(\begin{smallmatrix}0&1\\-1&0\end{smallmatrix}\right)$,
with the empty matrix for $b=0$.
For $n\ge2$ put $A=3^{n-1}$ and set
\begin{equation}\label{eq:mixcost}
 d_{\rm mix}=6\binom m2+12\binom{m-1}2+
     3(A-1)m+3A+(5A-3)(m-1).
\end{equation}

\begin{theorem}\label{thm:mixed}
Fix $a_0\ge1$, $m=4a_0+1$, $n\ge2$ and $d\ge d_{\rm mix}+2m$.
There are sets $I,P$ of sizes $m,d$ satisfying \eqref{eq:fixed}
with $L=2n$ such that for each $q\in\calP$ and each triple
\[
  0\le j\le h\le 2a_0,\quad h,j\text{ even},\qquad 2\le t\le n
\]
there is a sign vector $\epsilon$ for which both ranks are zero
and, with $v=m-1-h$,
\begin{align}
 \Sha^+&\simeq R_2^v\oplus R_3^h\oplus R_{2t},&
 \Sha^-&\simeq R_2^{v+1}\oplus R_3^h,\label{eq:mixedpair}\\
 \A&\simeq R_1^d\oplus R_2\oplus R_3^{m-1}.\label{eq:mixedclass}
\end{align}
In addition $M=0$, $w=e_m$, and
\begin{gather}
 \rk(\beta_2^++\beta_2^-)=m-h,\quad
 \dim(V_3^+\cap V_3^-)=h,\label{eq:mixsecond}\\
 \rk\big((\beta_3^++\beta_3^-)|_{V_3^+\cap V_3^-}\big)=j,
 \qquad V_4^-=0.\label{eq:mixthird}
\end{gather}
\end{theorem}

\begin{proof}
Take $C=J_{m-1}\oplus0$ and $C'=2J_{2a_0}\oplus0_{2a_0+1}$
by Proposition~\ref{prop:third}. For each position with both indices less than $m$ we prescribe
$D_{ik}$ modulo three for $i\le k$, and $O_{ik}$ modulo nine for
$i<k$. Use two blocks of length two for each $D_{ik}$ and two of
each of lengths one and three for each $O_{ik}$. In the last column prescribe $D_{im}$
modulo $A$ and $O_{im}$ modulo $3^n$ in the usual positions.
Each $D_{im}$ uses $A-1$ blocks of length two. Each $O_{im}$
uses two blocks of length one and $A-1$ of length three.
Reserve $A$ further blocks of length two at $(m,m)$ for the last digit. This gives \eqref{eq:mixcost}.
Include the $2m$ extra labels of Corollary~\ref{cor:jointtarget}.
Give further labels zero triples and zero coefficients in $w$.
For fixed $q$ specialize these additional signs to give $w=e_m$,
keeping the original blocks free.

Fix an admissible triple $(h,j,t)$. If $t<n$, fix the signs on
the $A$ reserved blocks arbitrarily. Let $P'$ be the set of free
labels and let $J$ be the product of the residue indicators.
Specializing signs preserves the leading coefficients on $P'$.
Indeed any term with the same free support and an additional
fixed label has strictly higher valuation by \eqref{eq:cost}
when the free support attains that bound.

Apply Lemma~\ref{lem:cost} at the indicated precisions. The bounds
per entry for $D_{ik},O_{ik}$ with $i,k<m$ are $6,12$, respectively,
and those for $D_{im},O_{im}$ are $3(A-1),5A-3$. Their sum is
$d_{\rm mix}-3A$. For $t<n$ this equals $|P'|$. To obtain
$\epsilon_{P'}$ every bound must be attained on disjoint supports.
Lemma~\ref{lem:blocks} forces the choice of blocks, as in
Proposition~\ref{thm:signed}. The coefficient is $1$ in $\f$,
since the diagonal triples and the blocks of length three each
occur with even multiplicity at every position.

For $t=n$ we have $|P'|=d_{\rm mix}$. The digit
$[Z^A](1+Z)^{D_{mm}}$ has degree at most $3A$, with equality
requiring $A$ disjoint unit triples as in Proposition~\ref{prop:short}.
Only the $2A-1$ diagonal triples at $(m,m)$ can contribute to this
digit and to the indicator for $D_{mm}$. Choosing $A-1$ for the
indicator leaves $A$ for the digit. Since each has coefficient $2$,
\[
 [\epsilon_{P'}]\bigl(J\,[Z^A](1+Z)^{D_{mm}}\bigr)
    =2^{2A-1}\binom{2A-1}{A-1}=2\quad\text{in }\f ,
\]
where the last equality follows from $(1+Z)^A=1+Z^A$.
In either case a nonzero coefficient gives signs satisfying all
the prescribed residues and, for $t=n$, a nonzero digit at $A$.

Select $j/2$ of the first $a_0$ coordinate pairs and $(h-j)/2$
of the remaining $a_0$ pairs. Write $H$ for their span and $L_*$
for the last coordinate line. The unselected pairs span a space $U_*$
of dimension $v$. We prescribe the plus forms in the original basis.
For $i<k<m$ prescribe $\mathsf F_{ik}$ modulo $\tht^4$
to be zero except for $-\tht^3$ on each selected pair.
For $i<m$ set $\mathsf F_{im}=0\bmod\tht^{2n}$.
Prescribe $D_{ii}$ modulo three to be $1$ on $U_*$ and $0$ on $H$,
and prescribe $D_{mm}=(-3)^{t-1}\bmod 3^{n-1}$. For $t=n$ also
require a nonzero last ternary digit of $D_{mm}$.

The first form is zero. In the decomposition $U_*\oplus H\oplus L_*$
the second forms are
\[
 \beta_2^+=\operatorname{diag}(I_v,0_h,0),\qquad
 \beta_2^-=\operatorname{diag}(I_v,0_h,2)
\]
by \eqref{eq:recipmain}. At the third step the plus form on
$H\oplus L_*$ is $J_h\oplus0$ by the transpose in
\eqref{eq:comparison}, ordering the selected pairs by their original
indices. Indeed $\mathsf F$ vanishes modulo $\tht^2$ because
the entire first form vanishes. Thus at the second step symmetry
determines $\tht^{-2}\mathsf F\bmod\tht$ on all of $V$,
including the rows outside the selected pairs. The columns in
$H\oplus L_*$ therefore vanish modulo $\tht^3$ in every row. Hence $V_4^+=L_*$.
For $4\le k\le2t$ we test the last column inductively.
All its off-diagonal entries vanish modulo $\tht^{2n}$.
Its diagonal entry also vanishes modulo $\tht^4$ by alternation
at level three. Whenever the column vanishes modulo $\tht^k$,
\eqref{eq:comparison} gives the normalized pairing on $L_*$
by dividing the diagonal entry by $\tht^k$ and reducing modulo
$\tht$. The result is zero for odd $k$ and equals
$D_{mm}/(-3)^{k/2-1}\bmod3$ for even $k$ by \eqref{eq:OD}.
It vanishes for $k<2t$, giving the next divisibility.
At $k=2t$ it is $1$ if $t<n$ and a nonzero signed digit if $t=n$.
Thus $V_{2t+1}^+=0$, also when $t=n=2$.

The minus third form on $H$ is $J_2$ on the selected
pairs of the first kind and $-J_2$ on those of the second kind, by
\eqref{eq:third}. It is nonsingular and the sum has rank $j$.
Lemma~\ref{lem:tower} proves \eqref{eq:mixedpair} and the rank claims.

Finally $d_1=m+d$, $d_2=m$, $d_3=m-1$ by \eqref{eq:classmain}.
On $W_0=U_*\oplus H$, the blocks of $\beta_2^+-C$ are
$I_2-J_2$ and $-J_2$. Their determinants are $2$ and $1$ respectively. Thus
the restriction to $W_0\times W$ has rank $m-1$, giving $d_4=0$
by \eqref{S:d4}. This proves \eqref{eq:mixedclass}.
\end{proof}

\section{Descent in the cubic extension}\label{sec:bc}
Throughout this section assume only \eqref{eq:basic}--\eqref{eq:param}.
Put $D=D_c$, $X=X_D$, $r=m+d+1$ and
$g=\dim_{\f}\Cl(D)[3]=d+2m=r+m-1$. The formula for $g$ follows from
\eqref{eq:classmain} since $\omega^2=-3\sigma$. We first compute
$X[3]$ without a rank assumption. We then recover $3X$ from the
two twists when both have rank zero and finite primary groups.

\subsection{The first two Selmer groups}
At the prime $\mathfrak q$ of $D$ above $q$ the curve $E$ has
good reduction, and the residue field does not change. Frobenius
on the CM Tate module acts by $q$ with
$v_\tht(q-1)=2$ since $q\equiv7\bmod 9\OO$. Consequently
\begin{equation}\label{eq:qtorsion}
 E(D)[3^\infty]=E(D_{\mathfrak q})[3^\infty]=E[3]\simeq R_2.
\end{equation}

At three, let $k=K_\lambda$ and let $F/k$ be the completion of
$D/K$ at the unique prime above $\lambda$. Identify Kummer classes
with characters and put
\[
 \mathcal H=F^\times/F^{\times3},\qquad
 H=\im(k^\times/k^{\times3}\longrightarrow\mathcal H),\qquad
 \Delta=\sigma-1 .
\]
We use additive notation on $\mathcal H$. The action on characters
is $(\sigma b)(\gamma)=b(s^{-1}\gamma s)$ for a lift $s$ of $\sigma$.
Write $\mathcal K_F$ for the $\tht$-Kummer space of $E/F$,
and $\xi=h_*|_{G_F}$, where $\partial h_*=-a\smile d_*$ in
Section~\ref{sec:bridge}, $a=\chi_c$ and $d_*=\chi_\tht$.

\begin{lemma}\label{lem:localbase}
One has $\mathcal K_F=H\oplus\langle\xi\rangle$ and
$\Delta\xi=-[\tht]$. In particular $H$ is a hyperplane in the
local Kummer space.
\end{lemma}
\begin{proof}
Since $[F:\Q_3]=6$ and $\mu_3\subset F$, we have $\dim\mathcal H=8$.
The kernel of restriction from $k$ is $\langle[c]\rangle$, so
$\dim H=3$. To prove $H=\ker\Delta$, note that $\zeta$ fails to
be a norm at $q$ by \eqref{eq:q}. It is a local cube at every
$u\in U$ and a norm at all unramified places. Reciprocity therefore
excludes it from $\Nm_{F/k}F^\times$.
If $\sigma b/b=e^3$ in $F^\times$, the norm of $e$ belongs to $\mu_3$.
Thus $\Nm_{F/k}e=1$. Hilbert's Theorem~90 gives $e=\sigma f/f$,
whence $b/f^3\in k^\times$. This proves $H=\ker\Delta$. For $\gamma\in G_F$, using $a(s)=1$ and
$a(\gamma)=0$ in the cochain identity gives
$h_*(s\gamma s^{-1})-h_*(\gamma)=d_*(\gamma)$, proving the assertion
on $\Delta\xi$ by contragredience.

Write $a_\pm$ for the restrictions of $\alpha^\pm$ from
\eqref{eq:planes}. The classes $[\zeta],a_+,a_-$ form a basis of
$H$. They come from local points on $E,E^+,E^-$ over $k$, respectively,
with $[\zeta]$ represented on $E$ by $(-1,\zeta)$ up to inversion.
They all lie in $\mathcal K_F$, since the cubic scaling divides
the $y$-coordinate by a cube in $F$. Here the parameter
$c'=c^2/\lambda^3$ used for the minus plane differs from $c^{-1}$
by the cube $(c/\lambda)^3$. In $H$ the relation $[c]=0$ gives
$[4]=-[\lambda]$, and $[\lambda],[\zeta],[\varepsilon]$
are independent. The relations
\begin{equation}\label{eq:localbasis}
 a_++a_-=-[\tht],\qquad a_+-a_-=[\zeta]+[\varepsilon]
\end{equation}
follow by reducing \eqref{eq:planes} modulo $[c]$.
These identities give the asserted basis since
$[\tht]=[\lambda]+[\zeta]$.
The class $[\varepsilon]$ comes from $E(k)$, as is seen by taking
$x=\lambda$ and solving $y(y+1)=\lambda^3$ with $y\equiv0\bmod\lambda$.
Indeed $[y]=-[1+y]$ and $1+y\equiv\varepsilon\bmod\lambda^4$.

Use $E[3]=R_2$ with coordinates $(p,b)$ for $b+\tht p$.
Both coordinates are rational over $k$. For a class coming from
the first descent on $E/k$, its lift by the same point to the
$\tht^2$-Kummer image has first coordinate in $H$ after restriction.
Since $(H,0)$ lies in the local $\tht^2$-Kummer image over $F$,
we obtain the two local classes
\[
 (0,[\zeta]),\qquad (0,a_+-a_-).
\]
Here and below the image of a pair with second coordinate zero
is locally Kummer precisely when its first coordinate belongs to
$\mathcal K_F$. Indeed $E[\tht]\hookrightarrow E[\tht^2]$ sends
$p$ to $(p,0)$, and both Kummer conditions are kernels of the
maps to $H^1(F,E)$.

Take local point lifts on the two twists of $a_\pm$ over $k$ and
restrict to $F$. Denote the resulting pairs by $(p_\pm,a_\pm)$
after identifying with $E$ by the compatible scalings. The actions
$1\pm\tht a$ on $R_2$ give
\begin{equation}\label{eq:deltap}
                  \Delta p_+=-a_+,\qquad\Delta p_-=a_-.
\end{equation}
Indeed, a cocycle over $k$ on restriction to $G_F$ is equivariant
for conjugation on its argument and the twisted action on its values,
whereas the character action uses conjugation by $s^{-1}$.
Taking the difference of the two pairs and subtracting $(0,a_+-a_-)$
shows $p_+-p_-\in\mathcal K_F$. Its image under $\Delta$ is $[\tht]$
by \eqref{eq:localbasis}, so $p_+-p_-+\xi\in H$ and $\xi\notin H$.
Thus $H\oplus\langle\xi\rangle\subseteq\mathcal K_F$.
For equality, the formal logarithm identifies a sufficiently small
open subgroup of $E(F)$ with a lattice in $F$ on which $[\tht]$
acts by multiplication by $\tht$. Its index under this map is
$3^{v_F(\tht)}=3^3$. On the finite quotient the kernel and cokernel
have equal order. Hence
$|E(F)/\tht E(F)|=3^3|E(F)[\tht]|=3^4$,
as required.
\end{proof}

We apply Lemma~\ref{lem:localbase} to the virtual units of $D$. Put
\[
 \mathcal V(D)=\{[b]\in D^\times/D^{\times3}:3\mid v(b)
                      \text{ at every finite place }v\},\qquad
 \mathcal U(D)=\Hom(\Cl(D),\f).
\]
We identify $\mathcal U(D)$ with the everywhere unramified characters.

\begin{theorem}\label{thm:cm}
One has $\Sel^\tht(E/D)=\mathcal V(D)$ of dimension $g+3$.
The first Cassels--Tate pairing, pulled back to the full
$\tht$-Selmer group, has rank two, with
\begin{equation}\label{eq:cmrad}
 \rad B_1=\mathcal U(D)\oplus\langle[\zeta]\rangle.
\end{equation}
If $h_D=\rk_\Z E(D)/2$, then as CM modules
\begin{equation}\label{eq:cmfull}
 \Sel^3(E/D)\simeq R_1^2\oplus R_2^{g+1},\qquad
 X[3]\simeq R_1^2\oplus R_2^{g-h_D}.
\end{equation}
In particular $\dim_{\f}\Sel^3(E/D)=2\dim_{\f}\Cl(D)[3]+4$.
\end{theorem}
\begin{proof}
Away from three the local Kummer condition is unramified. At three
the equation $y(y+1)=x^3$ forces $3\mid v_F(y)$ for $y\ne0$,
and the special values at $(0,0)$ and infinity are trivial. Thus
$\Sel^\tht(E/D)\subseteq\mathcal V(D)$. The exact sequence
\[
 0\longrightarrow\OO_D^\times/\OO_D^{\times3}
 \longrightarrow\mathcal V(D)\longrightarrow\Cl(D)[3]\longrightarrow0
\]
gives $\dim\mathcal V(D)=g+3$, since $D$ is totally imaginary
of degree six and contains $\mu_3$.

To prove the reverse inclusion, observe that the localization
of $\mathcal U(D)$ at three lies in $\langle[\varepsilon]\rangle$,
the unramified line since $F/k$ is totally ramified.
The two classes $[\zeta],[\tht]$ are unramified away from three.
The same is true of the character $\widetilde\xi=h_*|_{G_D}$.
Indeed, at a tame ramified prime of $D/K$ we have $d_*=0$ locally,
so $h_*$ is a local character. Its restriction to inertia factors
through the quotient of tame inertia of order three and becomes trivial
over the totally ramified cubic extension. At the other primes away
from three the assertion follows from the support of $h_*$.

All these classes are locally Kummer at three by
Lemma~\ref{lem:localbase}. In $\mathcal H$, the classes
$[\zeta],[\tht],\xi$ are independent modulo
$\langle[\varepsilon]\rangle$, by \eqref{eq:localbasis} and
$\Delta\xi=-[\tht]\ne0$. As $\dim\mathcal U(D)=g$, this proves
\begin{equation}\label{eq:virtualsplit}
 \Sel^\tht(E/D)=\mathcal V(D)
  =\mathcal U(D)\oplus\langle[\zeta]\rangle
       \oplus\langle[\tht],\widetilde\xi\rangle .
\end{equation}
The last plane is Galois stable since the same cochain calculation
over $D$ gives $\Delta\widetilde\xi=-[\tht]$.

Applying Lemma~\ref{lem:tower} over $D$ with the full point image
retained gives
\[
 \rad B_1=\im\bigl(\Sel^{\tht^2}(E/D)
                 \xrightarrow{\tht}\Sel^\tht(E/D)\bigr).
\]
Indeed the image in $X[\tht]$ of either side is $\tht X[3]$,
and every point class lifts by the same point. In our coordinates
the displayed map sends $(p,b)$ to $b$.

Every $b\in\mathcal U(D)+\langle[\zeta]\rangle$ lifts as $(0,b)$.
This is a global cocycle because $E[3]$ is rational, and the
unramified condition holds away from three. At three, $b_F$ lies in
$\langle[\zeta],[\varepsilon]\rangle
 =\langle[\zeta],a_+-a_-\rangle$.
Thus $(0,b_F)$ is locally Kummer by the two local classes in the
proof of Lemma~\ref{lem:localbase}. This gives a subspace of the
radical of dimension $g+1$.

To rule out a larger radical, we show that $-[\tht]$ does
not lift. Adding the two local lifts in
Lemma~\ref{lem:localbase} gives $(p,-[\tht]_F)$, with
$p=p_++p_-$. By \eqref{eq:deltap},
\[
 \Delta p=-a_++a_-\in H,\qquad
 \Delta p\notin\Delta\mathcal K_F=\langle a_++a_-\rangle.
\]
In particular $p\notin\mathcal K_F$.

Suppose that $-[\tht]$ had a global Selmer lift $(p',-[\tht])$.
Then $p'$ is a global character unramified away from three, and
$p'_F-p\in\mathcal K_F$ by subtraction of the local lifts. Thus
$\Delta p'_F\in H=\ker\Delta$, so in $\mathcal H$
\[
 \operatorname{res}_{F/k}\bigl(\Nm_{D/K}p'\bigr)_\lambda
     =(1+\sigma+\sigma^2)p'_F=\Delta^2p'_F=0.
\]
Here we take the norm on cube classes and use
$1+\sigma+\sigma^2=(\sigma-1)^2$ over $\f$.
All valuations of $p'$ away from three are multiples of three.
The same holds for its norm, so $\Cl(K)=1$ puts
$\Nm_{D/K}p'$ in the span of $[\zeta]$ and $[\lambda]$.
This span maps injectively to $H$ because $[c]$ has nonzero
$[4]$-coordinate in \eqref{eq:planes}. Consequently
$\Nm_{D/K}p'=0$ modulo cubes. The unique prime over $\lambda$ has
residue degree one, so $v_F(p')=v_\lambda(\Nm_{D/K}p')\equiv0\bmod3$.
We deduce $p'\in\mathcal V(D)$ and hence $p'_F\in\mathcal K_F$.
This would give $p\in\mathcal K_F$, a contradiction.

The rank of $B_1$ is therefore positive, even and at most two.
This proves \eqref{eq:cmrad}.

Finally $X[\tht]$ has dimension $g+2-h_D$ by \eqref{eq:qtorsion}
and Kummer exactness. The image of the radical in $X[\tht]$ is
$\tht X[3]$ by the argument of Lemma~\ref{lem:tower}. It has dimension $(g+1)-(h_D+1)=g-h_D$, subtracting the full
point image. Thus $X[3]$ has $g-h_D$ summands of length two
and exactly two of length one. This proves the second formula
in \eqref{eq:cmfull}.
The point image in $\Sel^3(E/D)$ is free of rank $h_D+1$ over
$R_2$ and splits by purity as after Lemma~\ref{lem:tower}, proving
the first formula.
\end{proof}

The field in Example~\ref{ex:column} has $g=2$,
so $\dim_{\f}\Sel^3(E/D)=8$.

In rank zero the point line in \eqref{eq:virtualsplit} is
$\langle[\zeta]\rangle$, represented up to sign by $(-1,\zeta)$.
Quotienting gives an isomorphism of $\f[\Gal(D/K)]$-modules
\[
 X[\tht]\simeq\mathcal U(D)\oplus\f[\Gal(D/K)]/(\Delta^2).
\]

\subsection{Elementary divisors under restriction}
We first determine the contribution of the untwisted curve. At
$\lambda$ the equation $y(y+1)=x^3$ implies $3\mid v_\lambda(y)$
for $y\ne0$. The special Kummer values at $y=0$ and infinity are
trivial. Good reduction elsewhere and $\Cl(K)=1$ leave only the
unit line, represented by the torsion point $(-1,\zeta)$. Hence
$\Sel^\tht(E/K)$ is the torsion image. Kummer exactness gives
$\rk_\Z E(K)=0$ and $\Sha(E/K)[3^\infty]=0$. The two nontrivial
eigenspaces of $\sigma$ on the $K$-vector space $E(D)\otimes_\Z\Q$
are identified by cubic scaling with $E^\pm(K)\otimes_\Z\Q$.
Consequently
\begin{equation}\label{eq:baserank}
 \rk_\Z E(D)=\rk_\Z E^+(K)+\rk_\Z E^-(K).
\end{equation}

Write $\ell_R$ for module length. The choice of compatible
generators identifies the two reduced first Selmer groups with $V$.
For each $k\ge0$ set
\[
 H_k=V_{k+1}^+\cap V_{k+1}^-,\qquad
 \varrho_k=\rk\left((B_{k+1}^++B_{k+1}^-)|_{H_k\times H_k}\right).
\]
We use $B_{k+1}^\pm$ with their Cassels--Tate normalization.
The formula below requires no additional splitting at $U$.

\begin{theorem}\label{thm:formula}
Suppose both twists have rank zero and $S_+=\Sha^+$ and $S_-=\Sha^-$
are finite. Write $S=S_+\oplus S_-$. Then $\rk_\Z E(D)=0$,
$X$ is finite, and
\begin{equation}\label{eq:length}
 \ell_R(\tht^k(3X))=\ell_R(\tht^k S)-2\dim_{\f}H_k+\varrho_k
 \qquad(k\ge0).
\end{equation}
In particular $|X|=3^{2r}|S|$. More precisely, if
$3X\simeq\bigoplus_{\nu=1}^{b}R_{u_\nu}$ with $u_\nu\ge1$, then
\begin{equation}\label{eq:restore}
 X\simeq R_1^2\oplus R_2^{g-b}\oplus
             \bigoplus_{\nu=1}^b R_{u_\nu+2}.
\end{equation}
\end{theorem}
\begin{proof}
\emph{Restriction and trace.}
For $\alpha^3=c$ write $\iota_\pm:E\to E^\pm$ for the isomorphisms
$(x,y)\mapsto(\alpha^{\pm2}x,c^{\pm1}y)$ over $D$. Use them to define
\[
 i_\pm=(\iota_\pm^{-1})_*\,\operatorname{res}:S_\pm\to X,\qquad
 j_\pm=\operatorname{cor}\,(\iota_\pm)_*:X\to S_\pm .
\]
Equation~\eqref{eq:baserank} gives $\rk_\Z E(D)=0$. Since
$\sigma(\iota_\pm)=[\zeta^{\pm2}]\iota_\pm$,
restriction after corestriction gives
\[
 i_\pm j_\pm=\sum_{a=0}^2[\zeta^{\pm2a}]\sigma^a,\qquad
 \sum_{a=0}^2\sigma^a=0\quad\text{on }X .
\]
The untwisted trace vanishes because it factors through the
primary group over $K$. Adding the three traces gives
\begin{equation}\label{eq:trace}
  3\,\mathrm{id}_X=i_+j_++i_-j_-.
\end{equation}
Thus $3X$ is finite, and so is $X$ by finiteness of $X[3]$.

Both $i_\pm$ are injective. To see this, set $B=E^\pm$ and
$G=\Gal(D/K)=\Gal(D_{\mathfrak q}/K_q)$. By \eqref{eq:qtorsion}
and scaling, the groups $B(D)$ and $B(D_{\mathfrak q})$ have
the same $3$-primary torsion $C_0$. Both quotients by $C_0$ are
uniquely $3$-divisible. Globally this follows from rank zero.
Locally $B$ has good reduction over $D_{\mathfrak q}$, and
multiplication by three is invertible on the formal group, so
$C_0$ maps isomorphically onto the $3$-primary part of the reduction.

For either quotient, the positive degree cohomology of $G$ vanishes
by averaging and the invariants are $3$-divisible. The connecting
map from these invariants to $H^1(G,C_0)$ is therefore zero.
Localization thus identifies
\[
 H^1(G,B(D))\simeq H^1(G,C_0)\simeq H^1(G,B(D_{\mathfrak q})).
\]
By inflation--restriction, a locally trivial class killed by
restriction lies in the kernel of this isomorphism, proving injectivity.

\emph{The common image.}

Equip $S$ with the orthogonal sum of the Cassels--Tate pairings.
Since the scalings preserve the canonical polarizations, Fisher
\cite[Proposition~2.16]{Fisher} identifies the adjoint of
$i=(i_+,i_-)\colon S\to X$ with $j=(j_+,j_-)^t$. See also
Morgan and Smith \cite[Corollary~4.9]{MSField} for the version
with local conditions.
Since both twists have rank zero, Kummer exactness induces
isomorphisms $s_\pm:V\to S_\pm[\tht]$ after quotienting by the
point lines. We claim
\begin{equation}\label{eq:graph}
 T:=\ker i=\{(s_+(v),-s_-(v)):v\in V\}.
\end{equation}
Indeed $\sigma i_\pm=[\zeta^{\mp2}]i_\pm$, since the restricted
classes before scaling are invariant. Subtracting the two actions
on the intersection shows that it is killed by $\zeta-\zeta^2=\tht$. By injectivity the
preimages of this intersection lie in $S_\pm[\tht]$. Conversely the character
$b_v$ restricts to the same cocycle $g'\mapsto b_v(g')(0,0)$ for
both signs, and $\chi_c$ restricts to zero. Thus the two injections
from $V$ to $X$ agree, proving \eqref{eq:graph}. The first pairing identity in \eqref{eq:recipmain}
makes $T$ isotropic. Adjointness and perfectness give
$(\im j)^\perp=\ker i=T$, hence $\im j=T^\perp$.
By \eqref{eq:trace},
\[
                   3X=i(T^\perp)\simeq T^\perp/T .
\]

\emph{The length at each level.}
Put $T_k=T\cap\tht^kS$. Kummer exactness identifies
$V_{k+1}^\pm$ with $S_\pm[\tht]\cap\tht^kS_\pm$ via $s_\pm$,
so \eqref{eq:graph} identifies $T_k$ with $H_k$.
Pairing against $T$ maps $S$ onto $T^\vee=\Hom(T,\f)$ with
kernel $T^\perp$. The image of $S[\tht^k]$ is the annihilator of
$T_k$ in $T^\vee$, since its annihilator in $T$ is
$T\cap(S[\tht^k])^\perp=T\cap\tht^k S$ by perfectness and
$\tht^\vee=-\tht$. Restricting the functionals to $T_k$ therefore
identifies $S/(T^\perp+S[\tht^k])$ with $T_k^\vee$. Hence
\[
 \ell_R(\tht^kS)-\ell_R(\tht^k T^\perp)
   =\ell_R\big(S/(T^\perp+S[\tht^k])\big)=\dim H_k .
\]
For $z,z'\in T_k$ choose $y\in S$ with $\tht^k y=z$ and define
\[
             L_k(z,z')=\pair{y}{z'}_{\rm CT}.
\]
Here $\tht^{k+1}y=0$ and changing $y$ by an element of $S[\tht^k]$
does not affect the pairing with $T_k$. By the annihilator calculation,
$L_k(z,T_k)=0$ precisely when a change of this kind puts $y$ in
$T^\perp$. Thus the left radical is $T\cap\tht^k T^\perp$.
Under \eqref{eq:graph} the pairing $L_k$ on $H_k$ is
$B_{k+1}^++B_{k+1}^-$ by \eqref{eq:B}, since the two minus signs in
the second summand cancel. We obtain
\[
 \ell_R(T\cap\tht^k T^\perp)=\dim H_k-\varrho_k .
\]
The exact sequence
\[
 0\longrightarrow T\cap\tht^kT^\perp\longrightarrow
 \tht^kT^\perp\xrightarrow{\ i\ }\tht^k(3X)\longrightarrow0
\]
gives \eqref{eq:length}. Since $H_0=V$ and $\varrho_0=0$ by
\eqref{eq:recipmain}, we have $|3X|=|S|/3^{2m}$. Using
\eqref{eq:cmfull}, we obtain $|X|=3^{2g+2-2m}|S|=3^{2r}|S|$.
Finally multiplication by three shortens every cyclic summand of
length greater than two by two. Equation~\eqref{eq:cmfull} supplies
the missing short summands, giving \eqref{eq:restore}.
\end{proof}

Under the hypotheses of Theorem~\ref{thm:grid}, \eqref{eq:length} gives
\begin{equation}\label{eq:gridX}
 3X\simeq R_2^{s-1}\oplus R_{2t},\qquad
 X\simeq R_1^2\oplus R_2^{g-s}\oplus R_4^{s-1}\oplus R_{2t+2}.
\end{equation}
Indeed $H_1=W$, and $B_2^++B_2^-$ is nonsingular there.
Up to a nonzero factor this is $A+\ell\otimes\ell$ in the notation
of that proof. Testing against $\rad A$ gives the assertion since
$\ell$ is nonzero on that line. All $H_k$ with $k\ge2$ vanish.
Thus \eqref{eq:length} at $k=0,1$ gives $2t+2s-2,2t+s-2$, respectively,
and thereafter $\max(2t-k,0)$. This proves \eqref{eq:gridX}.
In particular the fourth class group layer can vary with the full
CM module $X$ fixed.

\begin{corollary}\label{cor:mixedX}
For the twists constructed in Theorem~\ref{thm:mixed}, with
pairing ranks as in \eqref{eq:mixsecond} and \eqref{eq:mixthird}, we have
\begin{align}
 3X&\simeq R_1^j\oplus R_2^{m+h-1-2j}\oplus R_3^j\oplus R_{2t},
                                                      \label{eq:threeX}\\
 X&\simeq R_1^2\oplus R_2^{g-m-h}\oplus R_3^j
 \oplus R_4^{m+h-1-2j}\oplus R_5^j\oplus R_{2t+2}.\label{eq:allX}
\end{align}
In particular
\begin{equation}\label{eq:abstractX}
 X\simeq(\Z/3\Z)^{2r-2h+j}\oplus(\Z/9\Z)^{2(m+h-1-j)}
        \oplus(\Z/27\Z)^j\oplus(\Z/3^{t+1}\Z)^2
\end{equation}
as an abelian group.
\end{corollary}
\begin{proof}
The values of $(\dim H_k,\varrho_k)$ for $k=0,1,2$ are
$(m,0),(m,m-h),(h,j)$ by \eqref{eq:mixsecond}--\eqref{eq:mixthird}
and the common normalizations of Corollary~\ref{cor:eval}.
For $k\ge3$, $H_k=0$. The lengths in \eqref{eq:length} are therefore
\[
 2t+2m+2h-2,\quad 2t+m+h-2,\quad 2t-2+j,\quad
 \max(2t-k,0)\quad(k\ge3).
\]
Successive differences count summands of length greater than $k$.
This gives \eqref{eq:threeX}, and \eqref{eq:restore} gives
\eqref{eq:allX}. Passing to the underlying abelian group gives \eqref{eq:abstractX}.
\end{proof}

Under the rank and finiteness hypotheses of Theorem~\ref{thm:formula},
the two twist modules and the abelian group $X[9]$ determine the
rank of the sum of the third pairings on $H_2$.

\begin{corollary}\label{cor:ninestructure}
Under the hypotheses of Theorem~\ref{thm:formula}, put
\[
 s=\dim W,\qquad e=\dim H_2,\qquad
 u=\rk(C'|_{H_2\times H_2}),\qquad z=2s+2e-u .
\]
Then
\begin{equation}\label{eq:abnine}
 X[9]\simeq(\Z/3\Z)^{2g+2-z}\oplus(\Z/9\Z)^z
\end{equation}
as an abelian group. More precisely, if
$b=\rk((B_2^++B_2^-)|_{W\times W})$, then as an $R$-module
\begin{equation}\label{eq:cmnine}
 X[9]\simeq R_1^2\oplus R_2^{g-2s+b}
    \oplus R_3^{2(s-e-b)+u}\oplus R_4^{2e-u+b}.
\end{equation}
\end{corollary}
\begin{proof}
Put $Y=3X$ and $n_i=\dim_{\f}(\tht^{i-1}Y/\tht^iY)$ for $i=1,2$.
For $k=0,1,2$ the pairs $(\dim H_k,\varrho_k)$ in \eqref{eq:length}
are $(m,0),(s,b),(e,u)$ by Theorem~\ref{thm:jointfirst} and
Proposition~\ref{prop:third}. The first two graded pieces of $S$ have dimensions $2m$ and
$2s$ by Kummer exactness and rank zero. Subtracting successive
lengths gives
\[
 n_1=2s-b,\qquad n_2=2e-u+b .
\]
By \eqref{eq:restore}, the multiplicities of $R_2,R_3,R_4$ in
$X[\tht^4]$ are $g-n_1,n_1-n_2,n_2$, respectively.
This proves \eqref{eq:cmnine}. Finally
$3(X[9])=Y[3]$ has dimension $n_1+n_2=z$, whereas
$\dim X[3]=2g+2$ by \eqref{eq:cmfull}. This proves \eqref{eq:abnine}.
\end{proof}

The two twist modules determine $s$ and $e$. Here $s$ counts
the summands of length at least two on either twist, and the nesting
of $V_3^\pm$ makes $e$ the smaller of the two counts of summands
of length at least three. Since $z=\dim_{\f}\bigl(3(X[9])\bigr)$, we recover
$u=2s+2e-z$. The abelian group $X[9]$ alone does not determine $u$,
even at fixed $|X|$, as the construction in
Corollary~\ref{cor:ninetorsion} shows.

\section{Counting discriminants and proof of the main theorems}\label{sec:count}
For each choice of the primes, varying the signs gives several fields
with one discriminant. To count the discriminants we now vary the
primes of $I$ and $P$ as well as $q$. For fixed $r\ge1$ put
\[
                 L_r(Z)=Z(\log\log Z)^{r-1}/\log Z .
\]

\begin{proposition}\label{prop:count}
Fix $m,d\ge0$ and $L=2n\ge2$, and put $r=m+d+1$.
Allow the empty set of base labels for this count.
Prescribe any of the data allowed
in Lemma~\ref{lem:prescribe} on the ordered labels of $I\sqcup P$,
and impose \eqref{eq:q} on the final prime.
The number of distinct ideals
\begin{equation}\label{eq:discs}
  (\lambda)^8\left((q)\prod_{u\in I\sqcup P}(u)\right)^2
\end{equation}
of norm at most $Y$ so obtained is $\asymp L_r(\sqrt Y)$.
Moreover $|\mathscrD_r(Y)|\asymp_r L_r(\sqrt Y)$.
The constants in the first estimate may depend on all fixed data.
\end{proposition}
\begin{proof}
For $c$ as in \eqref{eq:param}, the element
$z=(\sqrt[3]{c})^2/\lambda$ has Eisenstein equation
$z^3=c^2/\lambda^3$ at $\lambda$. Its derivative $3z^2$ has
valuation eight in the extension. This proves \eqref{eq:discs}
at $\lambda$, also for an empty list of labels. In any cyclic cubic extension every tame
ramified prime contributes exponent two. At $\lambda$ there are
only finitely many possibilities by local Kummer theory. Thus for the
upper bound it suffices to count squarefree products of $r$ prime
ideals of norm product at most $Z=\sqrt Y$. Products of norm at
most $\sqrt Z$ contribute $O_K(\sqrt Z)$ by the ideal counting
bound. In the others the largest prime has norm at least
$Z^{1/(2r)}$. If the product of the other norms is $B$, the prime
ideal theorem bounds its choices by $O_r(Z/(B\log Z))$.
Partial summation of the prime ideal theorem gives
$\sum_{\Nm v\le Z}1/\Nm v\ll\log\log Z$. Summing the preceding
bound over the other $r-1$ primes proves the upper estimate.

For the lower bound the fixed factor $(\lambda)^8$ in \eqref{eq:discs}
leaves $Z=\sqrt Y/3^4$ for the product of the tame norms.
Order the $r-1$ labels
as in Lemma~\ref{lem:prescribe}. At any stage the next prime is
specified by one central Frobenius in a Galois extension $M/K$ of
bounded degree, a power of three. This holds also at the last stage
for $q$. All ramification is confined to $\lambda$ and earlier
primes. If $B$ is the product of the norms chosen so far, then
\[
                      \log |\operatorname{disc} M|\ll 1+\log B .
\]
Indeed the ramification away from three is tame, and bounded local
degree at three bounds the different exponent by finiteness of
extensions of bounded degree of $K_\lambda$.

The field $M$ varies with the earlier primes. To obtain a uniform
estimate, write $\Delta_M=|\operatorname{disc}M|$.
The possible exceptional zero in the effective Chebotarev theorem
of Lagarias and Odlyzko \cite[Theorem~1.3]{LO} is real and simple.
To exclude such a zero, take a composition series of $\Gal(M/K)$.
The corresponding tower has cyclic cubic steps. At each
step the quotient of Dedekind zeta functions is the product of
the entire Hecke $L$-functions of two nontrivial conjugate characters,
so every real zero of the quotient has even order. Also
$\zeta_K(s)=\zeta(s)L(s,\chi_{-3})<0$ for $0<s<1$. The alternating
eta series gives $\zeta(s)<0$, and
\[
 L(s,\chi_{-3})=\sum_{a\ge0}
       \big((3a+1)^{-s}-(3a+2)^{-s}\big)>0 .
\]
For a specified central element $g$, write $\pi_g(x)$ for the number
of unramified primes of $K$ up to norm $x$ with Frobenius $g$.
For $\log x\ge10[M:\Q](\log\Delta_M)^2$ we therefore have
\[
 \pi_g(2x)-\pi_g(x)
   =\frac1{[M:K]}\int_x^{2x}\frac{dt}{\log t}
       +O\big(x\exp(-c\sqrt{\log x})\big)
\]
with $c>0$ uniform since the degree is bounded. This gives
$\gg x/\log x$ choices whenever $x$ is sufficiently large and
$\log x\ge C(1+\log B)^2$ for a sufficiently large fixed $C$.
Removing primes of degree greater than one costs $O(\sqrt x)$
choices, and the excluded rational primes cost $O_r(1)$.

For $r=1$ choose $Z/2<\Nm q\le Z$. For $r\ge2$ fix
\[
 0<\alpha_i<\beta_i\ (1\le i<r),\quad
 2\beta_i<\alpha_{i+1}\ (1\le i<r-1),\quad 2\beta_{r-1}<1 .
\]
For the $i$th prime, $1\le i\le r-1$, take all dyadic intervals contained in
\[
 \exp((\log Z)^{\alpha_i})<\Nm u_i\le
                         \exp((\log Z)^{\beta_i}) .
\]
The preceding estimate applies uniformly, since $(1+\log B)^2$
is $o(\log x)$ at each new stage. The sum of $1/\Nm u_i$ over
the allowed choices is $\gg\log\log Z$ uniformly in the earlier
choices, by summing $1/\log x$ over these dyadic intervals.
Finally take $Z/(2B)<\Nm q\le Z/B$, with $B$ now the product of
all $r-1$ earlier norms. This gives $\gg Z/(B\log Z)$ choices.
Summing over the earlier choices gives $\gg L_r(Z)$ tuples.
The disjoint norm ranges and the uniqueness of primary generators
recover each tuple from its discriminant ideal.
\end{proof}

\begin{proof}[Proof of Theorem~\ref{thm:primary}]
Take $a_0=N-1$, $m=4a_0+1$, $n=2a_0+2$ and any
$r\ge d_{\rm mix}(m,n)+3m+1$. Set $d=r-m-1$.
Apply Proposition~\ref{prop:count} to the data of Theorem~\ref{thm:mixed}.
This gives a positive lower proportion of ideals. For each,
the class module is \eqref{eq:mixedclass}, $E$ has rank zero over
each field, and \eqref{eq:abstractX} gives
\[
 \log_3|X|=2r+4m+2(h+t)-2,\qquad \exp X=3^{t+1}.
\]
Orient each Kummer line by the class with valuation one modulo
three at the common prime $q$. Take $h=2b$, $t=n-2b$ and $j=2i$
for $0\le i\le b<N$.
Then $h+t=n$, so the orders agree, and $X[3]$ is fixed by
Theorem~\ref{thm:cm}. The exponent determines $b$. For each fixed
$b$ the two groups in \eqref{eq:mixedpair} stay fixed, while the
multiplicity of $\Z/27\Z$ in $X$ is $2i+2$ if $t=2$ and $2i$
otherwise. Hence the groups are pairwise nonisomorphic, which
also distinguishes the fields.
\end{proof}

For $N=2$ we have $(m,n)=(5,4)$ and $d_{\rm mix}+3m+1=1147$.
The table follows from \eqref{eq:mixedpair} and \eqref{eq:abstractX}
with $(h,j,t)=(0,0,4),(2,0,2),(2,2,2)$.

\begin{corollary}\label{cor:ninetorsion}
For every $N\ge2$ and every sufficiently large fixed $r$, a positive
lower proportion of the ideals in $\mathscrD_r(Y)$ support $N$
cyclic cubic extensions with isomorphic $A_D$ killed by nine,
$\rk_\Z E(D)=0$, and finite $X_D$ of equal order and isomorphic
$X_D[9]$ as abelian groups, with exponents $3^3,3^5,\ldots,3^{2N+1}$.
\end{corollary}
\begin{proof}
Use the construction of Theorem~\ref{thm:primary} with $2N-1$ in
place of $N$, so $m=8N-7$ and $n=4N-2$. Take $b=N-1+\nu$, $i=2\nu$
for $0\le\nu<N$. Then $t=2N-2\nu$ and $2h-j=4(N-1)$. Consequently
\eqref{eq:abstractX} gives, independently of $\nu$,
\[
 X_D[9]\simeq(\Z/3\Z)^{2r-4(N-1)}\oplus
                   (\Z/9\Z)^{2m+4(N-1)} .
\]
The order and exponent follow from the same formula.
In the notation of Corollary~\ref{cor:ninestructure}, we have
$s=m$, $e=h$ and $u=j=4\nu$ by \eqref{eq:mixsecond}--\eqref{eq:mixthird}.
Thus the same abelian group $X_D[9]$ occurs with all $N$ ranks
$0,4,\ldots,4(N-1)$. The CM structures are distinct because
\eqref{eq:allX} gives exactly $4\nu$ summands of length three
even after truncation at length four.
\end{proof}

\begin{proof}[Proof of Theorem~\ref{thm:elementary}]
Use Corollary~\ref{cor:shortline} with $d=r-2$.
Here $\A\simeq R_1^{r-2}\oplus R_2$, so $A_D$ is elementary
abelian of rank $r$.
For $t\ge2$ apply \eqref{eq:gridX} with $s=m=1$. For $t=1$
both twist groups are isomorphic to $R_2$. The entries of
$\beta_2^+,\beta_2^-$ are $2,1$, so their sum vanishes. Thus
$H_0=H_1=V$ and $\varrho_0=\varrho_1=0$. Formula~\eqref{eq:length}
gives $\ell_R(3X)=2$ and $\tht(3X)=0$. Hence $3X\simeq R_1^2$ and
$X\simeq R_1^2\oplus R_2^{r-2}\oplus R_3^2$.
Passing to abelian groups gives the stated types.
Proposition~\ref{prop:count} gives the lower proportion.
\end{proof}

Finally fix $m,n$ and $r\ge d_{\rm red}+m+1$ with $d_{\rm red}$ as in \eqref{eq:short}.
Propositions~\ref{prop:short} and~\ref{prop:count}, with surplus
signs fixed as in Corollary~\ref{cor:shortline}, give
$\gg L_r(\sqrt Y)$ distinct twists of conductor norm at most $Y$
for each type in Theorem~\ref{thm:main}. Distinct supports give
distinct cube classes, and the conductor and discriminant norms
differ by a fixed factor. The matching upper bound for all twists
with $r$ tame bad primes follows as in Proposition~\ref{prop:count}.
The tame exponents are two, and each support gives boundedly many
cube classes since $\Cl(K)=1$ and $\OO^\times$ is finite.

\clearpage
\appendix
\section{Distribution of the pairings as ramification grows}\label{sec:growing}
We now let the number of auxiliary primes grow with the truncation.
Theorem~\ref{thm:joint} gives the distribution of the successive
pairings for either twist in the resulting family. At each step the
limiting form is uniform on the preceding radical, alternating at
odd levels and symmetric at even levels, as in the model of Smith
\cite[Remark~4.14 and Heuristic~4.16]{Smith}. We obtain a law for
each twist separately. The comparisons in Sections~\ref{sec:bridge}
and~\ref{sec:third} relate the two laws.

\subsection{Uniformity and the choice of the family}
Keep \eqref{eq:fixed} and \eqref{eq:q}.
For each $1\le k\le L$, allow $i<j$ and also $i=j$ for even $k$. Use a block of
length $k$ with $2k-1$ fresh labels
\[
 z_1,\ldots,z_k,\quad x_1,\ldots,x_{k-1}.
\]
With $x_0=\pi_j$ and $x_k=\pi_i$, prescribe
$T(z_\nu,x_{\nu-1},x_\nu)=1$ for $1\le\nu\le k$.
Include one such block for every allowed $(k,i,j)$.
Add $m$ singleton labels, one for each $i$, with
$h_{\pi_i,\tht}(\Frob_p)=1$ for its own $i$. Set these evaluations
zero on every other label, and all unspecified prime triples zero.
Call the result one collection.
It contains $s=s(m,n)$ primes, where
\begin{equation}\label{eq:s}
 s=m+\sum_{k=1}^{2n}(2k-1)
       \left(\binom m2+m\ind_{2\mid k}\right)=nm(2nm+1)+m.
\end{equation}
Take $J$ such collections with disjoint auxiliary labels. All unspecified
triple values are zero, subject to alternation. Lemma~\ref{lem:prescribe}
realizes these data for every $J\ge1$.

Lemma~\ref{lem:blocks} identifies all the terms with $2k-1$
labels at order $k$. For a given block only its indicated entry
and its transpose can occur, with the even diagonal counted twice.

\begin{proposition}\label{prop:fourier}
Fix such a configuration and $q\in\calP$. Choose the $Js$
signs independently and uniformly. For every
$b\in(\Z/3^n\Z)^{m^2}$ and $v\in\f^m$, the tuple $\Phi$ from
\eqref{eq:OD} satisfies
\begin{equation}\label{eq:uniform}
 \left|\Pr_\epsilon(\Phi=b,w=v)-3^{-nm^2-m}\right|\le \gamma_L^J,\qquad
 \gamma_L=\max_{1\le k\le L}
      (1-3/2^{2k})^{1/2^{\,2k-1}}<1 .
\end{equation}
Also $\big|\Pr_\epsilon(\Phi=b)-3^{-nm^2}\big|\le\gamma_L^J$.
\end{proposition}
\begin{proof}
Consider a character of the product target. First suppose its component
$\xi$ on the matrix target is nontrivial. Regard
$\xi\circ\Phi$ as an additive character evaluated at the upper entries
of $\mathsf{F}$ in $\tht\Rr$, using the additive projections \eqref{eq:OD} and
dropping the odd part on the diagonal. Let $k$ be the largest index
such that this character on the entry space is nontrivial on matrices
divisible by $\tht^k$. On the quotient by $\tht^{k+1}$ of this last
subgroup it acts by a nonzero linear functional over $\f$. Choose a
position $(i,j)$ with nonzero coefficient. For odd $k$ the position
must be strictly upper triangular.

Retain the signs of the $J$ blocks of length $k$ at this position, condition
on all other signs and put $D=2k-1$. Proposition~\ref{prop:top} implies
that the phase factors as a product of functions of at most $D$ of the
retained signs. This uses the additive character on the ring entries
before extracting any digits. A term on $D$ retained signs has no other
variables and is determined by \eqref{eq:path}. Such a term can only use
one full chosen block by Lemma~\ref{lem:blocks}. In variables $u_{\ell h}\in\{\pm1\}$ with
$1\le\ell\le D$ and $1\le h\le J$, the product of the factors on $D$
signs is
\[
      \zeta^{\,a\sum_{h=1}^J\prod_{\ell=1}^D u_{\ell h}},
                 \qquad a\in\f^\times .
\]
The character evaluated at $w$ is constant in these signs by \eqref{eq:variation}.
All other factors omit at least one of the $D$ groups
$u_\ell=(u_{\ell h})_{h=1}^J$.

For any function $f$ of the independent groups with
$|f|=1$, repeated Cauchy--Schwarz gives
\[
 |\mathbb E f|^{2^D}
 \le \mathbb E\prod_{\omega\in\{0,1\}^D}
    \mathcal C^{|\omega|} f(u_1^{\omega_1},\ldots,u_D^{\omega_D}),
\]
where the two copies of each group are independent and $\mathcal C$
means complex conjugation. This follows by squaring the mean and using
Cauchy--Schwarz in all groups except the one being duplicated, once
for each group. Each factor missing a group cancels with its conjugate.
The remaining product is
\[
 \zeta^{\,a\sum_h\prod_\ell(u_{\ell h}^0-u_{\ell h}^1)} .
\]
For each $h$ the product in the exponent is nonzero with probability
$2^{-D}$ and then equally likely to have either nonzero value in $\f$.
Independence in $h$ gives $(1-3/2^{D+1})^J$ for the last expectation.
Taking roots proves the character bound even after the conditioning is
removed. If only the component on $w$ is nontrivial, use the $J$
added singleton labels for a detected coordinate. The absolute mean is
$2^{-J}$, covered by $k=1$. The same matrix estimate works for the
marginal law of $\Phi$ alone. Finite Fourier inversion proves \eqref{eq:uniform}.
\end{proof}

For $J$ collections the probability of rank zero and
$\Sha_c\simeq(\Z/3^n\Z)^{2m}$ differs from $s_m3^{-nm^2}$ by at most
$s_m\gamma_L^J$. Indeed rank zero gives $m$ cyclic $R$-summands by
first descent. The indicated group has total length $2nm$ and is
killed by $\tht^{2n}$, so every summand has length $2n$. By
\eqref{eq:allforms}--\eqref{eq:targets}, whose equivalence is
independent of the numbers of blocks, the event is the disjoint union
over nonsingular $S_0$. The marginal estimate for $\Phi$ gives the bound.

Proposition~\ref{prop:fourier} also holds for the inverse twist.
For a choice $\delta\in\{+,-\}$ write $\mathsf F^\delta$ for the
matrix constructed with action $\psi\zeta^{\pm 2a}$, so that
$\mathsf F^+=\mathsf F$. For the minus sign the same construction
works as follows. The two classes $a,\alpha^-$ in \eqref{eq:planes}
have coordinates $(2,0),(2,1)$ after projection onto the last two
coordinates. Thus the inverse local Kummer plane is also complementary
to the span of $\chi_\zeta,\chi_\lambda$, and the two local equations
at $\lambda$ can again be chosen independently of the signs. At $p\in P$
replace $u_p(t)$ in \eqref{eq:p} by
\[
 u_p^-(t)=\frac{\zeta^{-2t}-1}{\zeta^{-2}-1}\equiv t\bmod\tht .
\]
The torsion cocycle still has unit inertia values at $q$ and at each
$\pi_i$, and is zero on $\phi_{\pi_i}$ through level $L+1$.
Consequently the same reduction of the linear system, the global
lifting argument and the local duality test at $q$ prove
Proposition~\ref{prop:actual} and Theorem~\ref{thm:kernel} for
$\mathsf F^-$. The scalar in the pairing comparison is unchanged
by Corollary~\ref{cor:eval}. In Lemma~\ref{lem:weight} the linear
term in the action changes sign, so \eqref{eq:firstterm} is negated.
The leading term \eqref{eq:path} is therefore multiplied by $(-1)^k$.
The character argument of Proposition~\ref{prop:fourier} applies
without change to $(\Phi(\mathsf F^-),w)$, with $w$ always defined
using $c$. These are two marginal laws, with no assertion of
independence between the two matrices.

For fixed $m$ we use these estimates to construct a family
$\mathcal F_m$ in which all finite truncations have limiting laws.
The notation suppresses the choice of the function $H$ below and
the auxiliary prime sets. The coordinates of $\f^m$ refer to the
ordered classes of the $m$ base primes, which may vary with the
truncation to satisfy \eqref{eq:fixed}.

Let $\mathcal Q$ consist of the primes of degree one away from three
with $\rho_q(\zeta)=1$ and $\rho_q(\lambda)=2$. This set has prime
density $1/9$ by Kummer theory. Fix any nondecreasing function
$H(Y)\to\infty$ with $1\le H(Y)\le\log(2+Y)$ for $Y\ge1$.
At stage $h\ge1$ use truncation $2h$ and $J=h$ collections, each of
size $s(m,h)$ given by \eqref{eq:s} with $n=h$. A choice of $I$ and
these collections will be called a configuration. For each configuration
we impose $C=0$ as at the end of Section~\ref{sec:classfour}, and all
unspecified triples vanish. The conditional density in $\mathcal Q$
of primes satisfying \eqref{eq:q} for one configuration is
$p_h=3^{-m-hs(m,h)}$.

Choose $b_h$ configurations with $(1-p_h)^{b_h}<2^{-h-1}$, using
Lemma~\ref{lem:prescribe} to make all the primes at this stage lie
over distinct rational primes. The Kummer classes for these tests
are independent together with $\zeta,\lambda$, by valuations. Hence
the density in $\mathcal Q$ of primes failing all $b_h$ tests is
$(1-p_h)^{b_h}$. Choose increasing thresholds $Y_h\to\infty$ so large
that for each $Y\ge Y_h$ the proportion of these failures among
$q\in\mathcal Q$ of norm at most $Y$ is at most $2^{-h}$, and
\begin{equation}\label{eq:retain}
 \prod_{u\in I\sqcup P}\Nm u\le H(Y_h)<Y_h
 \qquad\text{for every configuration of stage }h .
\end{equation}
Only finitely many Chebotarev conditions enter at any one stage.

For $Y_h\le\Nm q<Y_{h+1}$ use the first configuration passing
\eqref{eq:q} in a fixed ordering, omitting $q$ if none passes.
Omit also $\Nm q<Y_1$. The retained primes have relative density
one in $\mathcal Q$. Indeed, for every $J$, the number of omissions
from stages $h\ge J$ up to $Y$ is at most
$\sum_{h\ge J}2^{-h}$ times the number of primes of $\mathcal Q$
up to $Y$. Each earlier stage contributes finitely many omissions.

Include all sign vectors for the chosen configuration in
\eqref{eq:param}. This defines $\mathcal F_m$. The choices use only
prime norms and residue tests once the configurations are fixed.
By \eqref{eq:retain}, $q$ is the unique prime of largest norm in
the support away from three, and its valuation is one. Thus distinct pairs
$(q,\epsilon)$ give distinct cyclic cubic extensions of $K$.
Indeed equality of fields identifies the lines of the
cube classes, and the valuation at $q$ fixes the scalar on that line.

For any fixed $n$ and $h\ge n$, the estimate in
Proposition~\ref{prop:fourier} for truncation $L=2n$ holds on each
retained fibre with error $\gamma_L^h$ for either sign.
The selected blocks through length $L$ are present in all $h$
collections. A longer block cannot contribute a full path of length
at most $L$ by Lemma~\ref{lem:blocks}, and terms on fewer labels
disappear under the same differencing argument.

\begin{proposition}\label{thm:growing}
For each $n\ge1$ and either choice of $\delta$, the proportion in
$\mathcal F_m$ for which $E^\delta$ has rank zero and
$\Sha^\delta\simeq(\Z/3^n\Z)^{2m}$ tends to
\begin{equation}\label{eq:exactdensity}
 \delta_{m,n}=\frac{s_m}{3^{nm^2}}
    =3^{m(m+1)/2-nm^2}
       \prod_{j=1}^{\lceil m/2\rceil}(1-3^{-(2j-1)}).
\end{equation}
This applies when ordering by $\Nm q$ and counting all pairs equally,
or averaging the sign proportions with equal weight on each retained
prime. In fact the sign proportions themselves converge as $\Nm q$
tends to infinity along the retained primes.
\end{proposition}
\begin{proof}
The error on a fibre of stage $h\ge n$ is at most $s_m\gamma_{2n}^h$
by the argument following Proposition~\ref{prop:fourier}, applied
to the chosen sign. This tends to zero for every fixed $n$, and
both averages have the same limit since every bounded range of
prime norms contributes only finitely many pairs.

Finally $s_0=1$, $s_1=2$ and for $m\ge2$,
\[
 s_m=2\cdot3^{m-1}s_{m-1}
       +(3^{m-1}-1)3^{m-1}s_{m-2}.
\]
A nonzero leading entry gives the first term by taking its Schur
complement. For a zero leading entry the rest of the first row must
be nonzero. Make that row vector $(1,0,\ldots,0)$ by a change of
basis on the remaining coordinates. The entries of the
second row in columns $2,\ldots,m$ give $m-1$ free choices in $\f$, and deleting the
first two rows and columns leaves a nonsingular symmetric matrix.
The displayed product follows by substitution in the recurrence.
\end{proof}

For example, $\delta_{1,2}=2/9$ and $\delta_{2,2}=2/729$.

\begin{corollary}\label{cor:order}
The same family has the limits \eqref{eq:exactdensity} when ordered
by conductor norm or by the norm of the relative discriminant of
$D_c/K$. In either ordering the number of successes up to $X$ is
\[
 \gg_{m,n,H}\frac{\sqrt X}{H(\sqrt X)\log X}
\]
for sufficiently large $X$.
\end{corollary}
\begin{proof}
The conductor norm of either twist and the relative discriminant
norm each have the form
\[
 C_*\left(\Nm q\prod_{u\in I\sqcup P}\Nm u\right)^2
 \le C_* \big(\Nm q\,H(\Nm q)\big)^2
\]
for a fixed constant $C_*$ appropriate to the ordering. This follows
from the tame exponents two and the fixed local cube class at
$\lambda$. Thus every cutoff includes whole fibres. The convergence
of the sign proportions proves the limits. All retained primes of norm
at most $c_*\sqrt X/H(\sqrt X)$ are included for a sufficiently small
fixed $0<c_*\le1$. All but finitely many give a successful sign vector,
so the prime density gives the bound.
\end{proof}

\subsection{The joint law on successive radicals}
After a drop in dimension, lifting a vector in the radical may require a
correction in a direction outside the radical. For instance, over
$R_5$ consider the matrix
\[
 A=\tht^2\begin{pmatrix}1&\tht\\-\tht&0\end{pmatrix},\qquad
 Ae_2=\tht^3e_1,\qquad A(e_2-\tht e_1)=\tht^4e_2 .
\]
Its Smith exponents are $2,4$. Although $A_{22}=0$, the surviving
line has fourth coefficient $1$ when tested on the corrected lift.
Exactly one third of the lifts of $e_2$ lie in the kernel modulo
$\tht^4$, since the first coordinate must be $-\tht$ modulo $\tht^2$.
The calculation below counts such lifts for a general $\mathsf F$.

Fix $n\ge1$ and one of the two signs. Write $\mathsf F$ for its matrix
reduced through level $L+1$ with $L=2n$. Use the notation of Proposition~\ref{prop:signbasis}. For every fixed
$T\in\operatorname{GL}_m(\Rr)$ the conclusion of
Proposition~\ref{prop:fourier} holds for $(\Phi(T^t\mathsf{F}T),w)$.
Indeed at order $k$ the matrices of coefficients on $2k-1$ labels
from Lemma~\ref{lem:blocks} span the alternating or symmetric matrices
as appropriate. The diagonal coefficient is $2$ at even steps.
Lower orders have smaller support by Proposition~\ref{prop:top},
so congruence acts on these coefficients by $T\bmod\tht$, preserving
their span. The last nonzero restriction of the additive character
to $\tht^k/\tht^{k+1}$ still detects a block in each collection.
The same Cauchy--Schwarz estimate therefore applies uniformly in $T$,
using the $h$ collections at any stage $h\ge n$.

Write $c_k(d)=\binom d2+d\ind_{2\mid k}$ and fix a flag and forms
\[
 V=W_1\supseteq W_2\supseteq\cdots\supseteq W_{L+1},\quad
 C_k\colon W_k\times W_k\longrightarrow\f,\quad
 C_k^t=(-1)^k C_k,\quad\rad C_k=W_{k+1}.
\]
Put $r_k=\dim W_k$. The forms are specified in the common coordinates
of the first descent, with the normalization in \eqref{eq:comparison}.

\begin{theorem}\label{thm:joint}
In the single family $\mathcal F_m$, for every fixed $n\ge1$ and
either $\delta\in\{+,-\}$, the limiting probability that $w=v$ for
a prescribed $v\in\f^m$, $V_k^\delta=W_k$ for $1\le k\le L+1$ and
$\beta_k^\delta=C_k$ for $1\le k\le L$ equals
\begin{equation}\label{eq:jointlaw}
                        3^{-m-\sum_{k=1}^L c_k(r_k)} .
\end{equation}
This holds on individual fibres as $\Nm q\to\infty$, for both
weightings in Proposition~\ref{thm:growing} and for both orderings
in Corollary~\ref{cor:order}. Thus, conditional on the preceding forms, the next form in the limit
is uniform on all alternating forms at an odd step and all symmetric
forms at an even step on the current radical.
\end{theorem}

\begin{proof}
Suppress the sign $\delta$ and fix a retained prime at stage $h\ge n$. Choose an adapted basis $v_1,\ldots,v_m$
ordered by increasing $\ell_j=\max\{k:v_j\in W_k\}$, allowing $\ell_j=L+1$.
Lift its vectors independently and uniformly to columns $T_j$ over
$\Rr$, independently of the signs. The matrix $T=(T_1,\dots,T_m)$ is
invertible. Put
\[
 a=\sum_{\ell_i<\ell_j}(\ell_j-\ell_i-1).
\]
First hold $T$ fixed. On $Y=T^t\mathsf{F}T$ impose the following tests.
\begin{enumerate}
\item For $i<j$, require $Y_{ij}=0\bmod\tht^{\ell_j}$. If
$\ell_i=\ell_j=t\le L$, prescribe in addition the coefficient at order $t$
to be $C_t(v_j,v_i)$.
\item On the diagonal, require the even coefficients of $Y_{jj}$
below $\ell_j$ to vanish. If $\ell_j=t\le L$ is even, prescribe the even
coefficient at order $t$ to be $C_t(v_j,v_j)$.
\end{enumerate}
At order $t$ we read the residue after all lower digits of that
parity have been set to zero, using $\tht$ as in \eqref{eq:OD}.
Thus the tests fix exactly
\begin{align*}
 N&=\sum_{i<j}\left(\ell_j-1+\ind_{\ell_i=\ell_j\le L}\right)
             +\sum_j\left\lfloor\frac{\min(\ell_j,L)}2\right\rfloor\\
  &=a+\sum_{k=1}^L c_k(r_k)
\end{align*}
digits of $\Phi(Y)$. Indeed a pair $i<j$ contributes $\min(\ell_i,L)$
to $\sum_k c_k(r_k)$. Its excess is $\ell_j-\ell_i-1$ if $\ell_i<\ell_j$
and zero otherwise. Each diagonal contributes once at every even
step through $\min(\ell_j,L)$.

For fixed $T$ the tests together with $w=v$ therefore have
probability $3^{-N-m}+O(3^{nm^2-N}\gamma_L^h)$ over the signs, by
the congruence version of Proposition~\ref{prop:fourier}. The error
is uniform in $T$ and in the prime at this stage.

We claim that the tests on $Y$ are equivalent to the prescribed
flag and forms together with
\begin{equation}\label{eq:whole}
                  \mathsf{F}T_j\equiv0\bmod\tht^{\ell_j}\quad(1\le j\le m).
\end{equation}
Indeed, assume the tests and induct on $k$. Initially $V_1=W_1$ and
$\mathsf{F}T_j\equiv0\bmod\tht$ for every $j$. At step $k$ assume $V_k=W_k$
and $\mathsf{F}T_j\equiv0\bmod\tht^k$ for $\ell_j\ge k$. For $\ell_i,\ell_j\ge k$,
Proposition~\ref{prop:actual} identifies the coefficient of order $k$ in
$Y_{ij}$ with $\beta_k(v_j,v_i)$, since only $T_i\bmod\tht$ matters.
The upper triangle and even diagonal specify $C_k$ on these indices.
Entries with one index of length greater than $k$ must vanish by the
prescribed radical. The lower triangle and odd diagonal follow by
symmetry or alternation. Hence $V_{k+1}=W_{k+1}$. For $\ell_j>k$ the
remaining rows $\ell_i<k$ of column $j$ vanish through order $k$ by
the first test, since $i<j$. Invertibility of $T^t$ now gives the
next column congruence. Conversely, \eqref{eq:whole} gives all the
vanishings, and comparison at equal lengths gives the prescribed
terminal coefficients.

Next fix the signs. Unless the flag and forms are correct the tests
have probability zero over $T$. Otherwise, by
Theorem~\ref{thm:kernel} the Smith exponents of $\mathsf{F}$ are the $\ell_i$,
including the truncated ones. For every $j$, there exists a lift of
$v_j$ satisfying \eqref{eq:whole}, since $v_j\in V_{\ell_j}$. Subtract
one such lift. The difference is uniform in $\tht\Rr^m$, also after
the invertible change to Smith coordinates. Coordinate $i$ of the
difference must be divisible by $\tht^{\max(1,\ell_j-\ell_i)}$. The
probability over the independent columns is exactly
\[
             \prod_{i,j}3^{-\max(0,\ell_j-\ell_i-1)}=3^{-a}.
\]
Averaging in the two orders gives the probability of the specified
event, including $w=v$, as
\[
 3^{a-N-m}+O(3^{a+nm^2-N}\gamma_L^h).
\]
Since $N-a=\sum_k c_k(r_k)$ and $h$ tends to infinity with $\Nm q$,
this proves \eqref{eq:jointlaw} for the individual fibres. Averaging
over whole fibres proves the other limits, and summing over
continuations gives the conditional law.
\end{proof}

\begin{corollary}\label{cor:flags}
For the fixed sets of Proposition~\ref{thm:signed} and each admissible
$q$, every flag with forms as in Theorem~\ref{thm:joint} occurs
on the plus twist for at least
\[
                  3^{nm^2-\sum_{k=1}^{2n} c_k(r_k)}
\]
different sign vectors. With $2m$ further labels the same lower bound
holds together with any prescribed $w$.
\end{corollary}
\begin{proof}
For each fixed lift $T$ in the preceding proof the digit tests allow
$3^{nm^2-N}$ distinct targets, each attained by Proposition~\ref{prop:signbasis}.
Average the number of solutions in the signs over the lifts of $T$.
Each successful sign contributes $3^{-a}$ and every other sign
contributes zero. Substitute $N-a=\sum_k c_k(r_k)$.
For the extra assertion specialize the added signs as in
Corollary~\ref{cor:jointtarget}. This leaves every leading coefficient
in Proposition~\ref{prop:signbasis} unchanged.
\end{proof}

\subsection{Probabilities of prescribed groups}\label{sec:groupcounts}
Let $N_k(h)$ count the nonsingular forms of the indicated type on
$\f^h$, with $N_k(0)=1$. At even steps $N_k(h)=s_h$. At odd steps
$N_k(h)=0$ for odd $h$, and for $h=2b$ it is
$3^{b(2b-1)}\prod_{j=1}^b(1-3^{-(2j-1)})$.
Indeed an alternating matrix with nonzero first row can be reduced by
a basis change on the remaining coordinates to one with a single
$1$ after the leading zero. Removing the first two indices leaves
a nonsingular alternating matrix, with $h-2$ free remaining entries
in the second row. This gives the recurrence with multiplier
$(3^{h-1}-1)3^{h-2}$.

\begin{corollary}\label{cor:mixedlaw}
For $m=r_1\ge\cdots\ge r_{L+1}=0$ put $h_k=r_k-r_{k+1}$.
For either choice of $\delta$ the limiting probability that
$E^\delta$ has rank zero and
$\Sha^\delta\simeq\bigoplus_{k=1}^L R_k^{h_k}$ as an $R$-module is
\[
 \prod_{k=1}^L
       \genfrac{[}{]}{0pt}{}{r_k}{h_k}_{\!3}
                   N_k(h_k)\,3^{-c_k(r_k)},
\]
where the bracket is the Gaussian binomial coefficient.
\end{corollary}
\begin{proof}
Sum over $w$, choose the radical of codimension $h_k$ at each step and then a
nonsingular form on the quotient. Apply Theorem~\ref{thm:joint}
and Lemma~\ref{lem:tower}. Conversely this module and rank force the
indicated dimensions. To forget the $R$-action, sum the probabilities
of the compatible types, using
$R_{2b+1}\simeq\Z/3^{b+1}\Z\oplus\Z/3^b\Z$ as abelian groups.
\end{proof}

\begin{example}\label{ex:mixed}
For $m=n=2$ the two $R$-module types giving
$(\Z/3\Z)^2\oplus(\Z/9\Z)^2$ are $R_2\oplus R_4$ and $R_3^2$.
Their probabilities with rank zero are respectively
\[
    \frac13\cdot\frac8{27}\cdot1\cdot\frac23=\frac{16}{243},
    \qquad
    \frac13\cdot\frac1{27}\cdot\frac23=\frac2{243}.
\]
Thus the abelian group has limiting probability $2/27$.
For $R_4^2$ the probability is $2/729$ by Proposition~\ref{thm:growing}.
\end{example}

When $n\ge2$, rank zero and $\Sha_c\simeq R_{2n}^m$ force
$M=\beta_2^+=0$. Since $C=0$ in this family, \eqref{eq:classmain},
\eqref{eq:recipmain} and \eqref{S:d4} give
$\rk\beta_2^-=1$ and $d_3=d_4=m-1$ precisely when $w\ne0$.
The limiting conditional probability is $1-3^{-m}$. Otherwise
$\beta_2^-=0$ and $d_3=m$. For $m=1$ the entries of $\beta_2^+,\beta_2^-$ are
$b,b+2w^2$ for uniform $(b,w)\in\f^2$. Four of the nine pairs give
both entries nonzero, so both curves have rank zero and group $R_2$
with limiting probability $4/9$.

\begin{corollary}\label{cor:pairlaw}
For $m\ge1$ and $n\ge2$, let $\mathcal E_{m,n}$ be the event that both curves have rank zero and \eqref{eq:twofull} holds. In each ordering of
Theorem~\ref{thm:joint},
\[
 \Pr(\mathcal E_{m,n})=\frac{2(3^m-1)s_{m-1}}{3^{m^2+n}}.
\]
On this event \eqref{eq:pairclass} holds with $d$ the number of auxiliary primes in the selected configuration.
\end{corollary}
\begin{proof}
The proof of Theorem~\ref{thm:pair} gives the class group since $C=0$.
By Theorem~\ref{thm:joint}, we need $M=0$, followed by a
symmetric form of corank one with $\ell$ nonzero on its radical.
There are $(3^m-1)/2$ possible lines, with $s_{m-1}$ nonsingular
forms on the quotient for each line. The independent functional has
nonzero restriction with probability $2/3$. Thereafter all odd forms
on the line are zero. The $n-2$ even steps before level $2n$ must
vanish and the final scalar must be nonzero. Thus the probability is
\[
 3^{-\binom m2}\,
 \frac{(3^m-1)s_{m-1}}{2\cdot3^{\binom{m+1}2}}\,
 \frac23\,3^{-(n-2)}\frac23 ,
\]
which gives the claimed value. For $m=n=2$ this is $32/729$, compared with $2/27$ for the group on $E^+$ alone (Example~\ref{ex:mixed}).
\end{proof}

\begin{theorem}\label{thm:infinite}
In $\mathcal F_m$ both curves have rank zero and finite $3$-primary
Tate--Shafarevich groups with limiting probability one. For either
curve the limiting probabilities of the finite $R$-modules in
Corollary~\ref{cor:mixedlaw}, each type counted once, sum to one.
The convergence holds in total variation, including for the sign
distribution over each retained prime as $\Nm q\to\infty$.
More precisely, for the marginal law $\mu_h$ at any retained prime
of stage $h$ and its limit $\mu_\infty$, one has
\begin{equation}\label{eq:tv}
 \|\mu_h-\mu_\infty\|_{\rm TV}
 \le \frac{3^m-1}{2}\,3^{-n}+3^{nm^2+m}\gamma_{2n}^{h}
 \quad (1\le n\le h),
\end{equation}
where positive rank or infinite primary group is recorded as one
exceptional outcome. The bound is in terms of the stage, with no
uniform rate asserted in the prime norm.
\end{theorem}
\begin{proof}
For either sign let $\mathbb P_\infty$ be the process that chooses
$w$ uniformly and then, independently of $w$, chooses each successive
form uniformly on the current radical, with the prescribed symmetry.
Write $\mathbb P_h$ for the sign law on any retained fibre of stage
$h$. For $h\ge n$ and every event $A$ determined by $w$ and the
first $2n$ forms, the proof of Theorem~\ref{thm:joint} gives
\[
 |\mathbb P_h(A)-\mathbb P_\infty(A)|
 \le 3^{nm^2+m}\gamma_{2n}^{h}\,\mathbb P_\infty(A).
\]
Indeed the estimate for fixed lifts sums \eqref{eq:uniform} over
$3^{nm^2-N}$ targets. Multiplying by $3^a$ to remove the lifts
gives an error at most $3^{a+nm^2-N}\gamma_{2n}^{h}$ for each atom
of mass $3^{a-N-m}$. Sum over the atoms in $A$.

Fix a line in $V$. Given any history under $\mathbb P_\infty$
for which the line survives to an even step in dimension $d$, it
survives that step with probability $3^{-d}\le1/3$. Indeed in a
basis starting with a generator of the line, the first row of a
uniform symmetric matrix must vanish. The spaces are nested, so
a union bound over the initial lines gives
\[
 \mathbb P_\infty(V_{2n+1}\ne0)\le \frac{3^m-1}{2}\,3^{-n}.
\]
Thus the process terminates almost surely and the module law
$\mu_\infty$ in Corollary~\ref{cor:mixedlaw} has mass one.

Let $\mu_h$ be the actual module law, grouping outcomes of positive
rank or infinite primary group into one exceptional symbol. On
$V_{2n+1}=0$, Lemma~\ref{lem:tower} gives rank zero and a finite
module determined by the first $2n$ forms. For any set of outcomes,
counting none or all of $V_{2n+1}\ne0$ gives lower and upper bounds
determined by these forms. Applying the first estimate to both bounds
gives \eqref{eq:tv}, since total variation is the supremum of
the absolute difference over all sets of outcomes.
Let $h$ and then $n$ tend to infinity. A union bound handles both
signs, and averaging over whole fibres gives the other limits since
any fixed finite set of stages has weight tending to zero.
\end{proof}

\begin{corollary}\label{cor:elementarylaw}
Condition on $3\A=0$, an event of positive limiting probability.
If $m$ is even, both curves have rank zero and
$\Sha^\pm\simeq R_1^m$. If $m$ is odd, with conditional limiting
probability one both curves have rank zero and
\[
 \Sha^\pm\simeq R_1^{m-1}\oplus R_{2j_\pm},
 \qquad \min(j_+,j_-)=1 .
\]
For $t=\max(j_+,j_-)$ the conditional limiting law is
\[
 \Pr(t=1\mid 3\A=0)=\frac13,\qquad
 \Pr(t=b\mid 3\A=0)=\frac4{3^b}\quad(b\ge2).
\]
For each $b\ge2$ the two orientations have equal probability.
\end{corollary}
\begin{proof}
Since $\omega^2=-3\sigma$ on $\A$, the condition is $d_3=0$.
By Theorem~\ref{thm:jointfirst} and the parity of $\rk M$, this
means $W=0$ for even $m$ and $\dim W=1$ with $\ell\ne0$ for odd
$m$. Both conditions in their respective dimensions have positive
limiting probability by Theorem~\ref{thm:joint}. The first gives
the asserted modules by Lemma~\ref{lem:tower}.

In the second case choose a basis of $W$ on which $\ell$ takes
value one. The entries of $\beta_2^+,\beta_2^-$ are $b_0,b_0+2$ with $b_0$
uniform in $\f$ in the limit. They are therefore both nonzero
with probability $1/3$ and cannot vanish together. On a surviving
line every odd form vanishes, and for each sign the successive
even forms, conditional on survival and the fixed first form
and $w$, are uniform in the limit. This holds for the minus
orientation as well, since $\beta_1^-=-M$ in the common basis.
For either sign separately the conditional probability of
$j_\pm=b$ for $b\ge2$ is $3^{-(b-1)}(2/3)=2/3^b$. These two
events are disjoint. The asserted formulas follow from
Theorem~\ref{thm:infinite} and Lemma~\ref{lem:tower}.
\end{proof}

For the fixed curve write $X=X_{D_c}$ and $g=d+2m$. Condition
on $3\A=0$.
For even $m$ we have $3X=0$ by \eqref{eq:length}, hence $X$ is
elementary of rank $2g+2$. For odd $m$, outside a set of
conditional limiting probability zero,
\[
              X\simeq(\Z/3\Z)^{2g}\oplus(\Z/3^{t+1}\Z)^2
\]
with $t$ distributed as in Corollary~\ref{cor:elementarylaw}.
Indeed for $t\ge2$ this is \eqref{eq:gridX} with $s=1$, allowing
the signs to be interchanged. For $t=1$ the forms $\beta_2^\pm$
are nonzero with zero sum, so \eqref{eq:length} gives $3X\simeq R_1^2$.

\section{A diagonal entry of the second pairing}\label{sec:arithmetic}
Take one base prime and three auxiliary primes. In the table
$(a,b')$ denotes $a+b'\zeta$.
\[
\begin{array}{c|rrrrr}
 &\pi&r&s&b&q\\ \hline
 (a,b')&(1,-27)&(460,513)&(-512,-567)&(460,-189)&(79,-45)\\
 \Nm&757&238789&293329&334261&11821
\end{array}
\]
The fixed primes $\pi,r,s,b$ are $1\bmod 27\OO$. Their pairwise
cubic symbols are trivial, and $q$ satisfies \eqref{eq:q} for
$I=\{\pi\}$, $P=\{r,s,b\}$. These assertions follow by modular
exponentiation. Section~\ref{sec:triple} gives splitting through
$\tht^4$, so we may apply the local tests with $L=2$.

Put $\alpha^3=\pi$, $F_0=K(\alpha)$, $\sigma(\alpha)=\zeta\alpha$, and
\[
 X_r=1+9\zeta-3\alpha,\qquad
 X_s=-17-27\zeta+(-9-6\zeta)\alpha.
\]
The identity $\Nm_{F_0/K}(A+B\alpha)=A^3+\pi B^3$ gives norms $r,s$
respectively. For $u=r,s$ and a third fixed prime $w\ne\pi,u$,
\begin{equation}\label{eq:normT}
 T(u,\pi,w)=\rho_W(X_u/\sigma^{-1}X_u),\qquad W\mid w ,
\end{equation}
using the residue field at $W$ with the same $\zeta$.
Indeed, on $G_{F_0}$ let $H_u=\chi_{X_u/\sigma^{-1}X_u}$, and take
$\tau$ in inertia at $\pi$ with $\chi_\pi(\tau)=1$. Then
$\chi_u(\tau)=0$, $H_u(\tau^3)=0$ and
\[
 H_u(\tau g\tau^{-1})-H_u(g)=-\chi_u(g)
 \quad(g\in G_{F_0}),
\]
by $(\sigma^{-1}-1)(1-\sigma^{-1})=-(1+\sigma+\sigma^2)$ over $\f$.
The middle vanishing uses that $X_u$ is a unit above $\pi$.
On $g\tau^a$ with $0\le a\le2$, the function
$H_u(g)+a\chi_u(g)$ thus satisfies \eqref{eq:cochain} for $(u,\pi)$.
It is supported above $\lambda,u,\pi$ because $X_u$ is integral of
prime norm ideal. This proves \eqref{eq:normT}.

At $b$ the image of $\zeta$ is $93737$. The roots of $\pi$, ordered
by multiplication by this element, give the following cubic logarithms.
\[
\begin{array}{c|rrr}
 \alpha\bmod W&173144&290534&204844\\ \hline
 \rho_W(X_r)&2&0&1\\
 \rho_W(X_s)&2&1&0
\end{array}
\]
At $s$ the three logarithms of $X_r$ are all $1$. Subtracting the
preceding logarithm in each cyclic row as in \eqref{eq:normT} gives
\[
          T(r,\pi,b)=1,\qquad T(s,\pi,b)=2,\qquad T(r,\pi,s)=0.
\]
The first form vanishes on the line. In \eqref{eq:path} for $k=2$,
terms with intermediate vertex $r$ or $s$ vanish. The two orders
through $b$ give $-2T(r,\pi,b)T(s,\pi,b)=2$ in $\f$. Writing
$\beta^+_{2,\epsilon}$ for the normalized second form of $E_c$,
we obtain
\[
 2^{-3}\sum_{\epsilon\in\{\pm1\}^3}
       \epsilon_r\epsilon_s\epsilon_b\,\beta^+_{2,\epsilon}(\chi_\pi,\chi_\pi)=2\quad\text{in }\f .
\]
In particular at least one of these eight twists has rank zero and $\Sha_c\simeq R_2$,
by Lemma~\ref{lem:tower}.

\section*{Funding}
This research was supported by the National Natural Science Foundation
of China (grants 12231009 and 11971224).

\end{document}